\documentclass[11pt]{article}
\usepackage[restate]{mathpaper}[2026/12/19]
\usepackage{mysymbols}[2026/12/19]   
\renewcommand*{\ev}{\mathop{}\!\mathrm{ev}}
\renewcommand*{\id}{\mathrm{id}}
\renewcommand*{\eulK}{\EuScript{I}}
\useOriginalUrlSetting
\title{Spray Morphisms and Pointwise Sprays\texorpdfstring{\linebreak}{} on Manifolds of Mappings}
\author{Kaveh Eftekharinasab}
\date{}
\runningtitle{Spray morphisms and pointwise sprays}

\begin{document}
\maketitle

\begin{abstract}
We study spray morphisms between Fr\'echet manifolds, in particular manifolds of mappings with the pointwise spray, given by composition with a spray on the target manifold. We characterize spray morphisms as the smooth maps with vanishing Hessian and derive composition, product, descent, and lifting results and compatibility with curvature and parallel vector fields. We identify geodesics of the complete lift of a spray with Jacobi fields. For a nonempty compact manifold \(\mX\) without boundary and a finite-dimensional manifold \(\mN\) with a spray, the pointwise spray is the unique spray on \(\clC^\infty(\mX,\mN)\) for which all evaluation maps \(\ev_x\colon\clC^\infty(\mX,\mN)\to\mN\), \(g\mapsto g(x)\), \(x\in\mX\), are spray morphisms, and these maps characterize spray morphisms into \(\clC^\infty(\mX,\mN)\). For the pointwise spray, we prove existence and uniqueness of maximal geodesics and parallel transport with given initial data. Its geodesics, geodesic flow, exponential map, and parallel transport are given pointwise by those of \(\mN\). For \(\mX=\Sph^1\) and the round sphere \(\mN=\Sph^2\), holonomies at constant maps are loops in \(\SO(2)\) with even winding number. On the group of lifts of orientation-preserving circle diffeomorphisms, we introduce a one-parameter family of sprays containing the flat spray, the canonical spray of this group, and the geodesic spray of the right-invariant \(\clL^2\) metric. We prove uniqueness of geodesics, find their maximal existence intervals, and determine when translations, evaluations, and inversion are spray morphisms.
\end{abstract}

\section{Introduction}\label{sec:intro}

In this paper, we study spray morphisms
\(\pmor\colon(\mM,\spr)\to(\mM',\spr')\) between Fr\'echet manifolds,
where \(\spr\) and \(\spr'\) are sprays on \(\mM\) and \(\mM'\), respectively.
A smooth map \(\pmor\colon\mM\to\mM'\) is a spray morphism if
\[
\Tg(\Tg\pmor)\circ\spr=\spr'\circ\Tg\pmor ,
\]
that is, if \(\spr\) and \(\spr'\) are \(\Tg\pmor\)-related as vector fields
on \(\Tg\mM\) and \(\Tg\mM'\) (\cref{I:def:morphism}).
We develop a calculus for these maps,
including a Hessian chain rule, criteria for composition and cancellation,
constructions of products, descents, and lifts, and a description of how
curvature and parallel vector fields behave under spray morphisms. We then turn to mapping spaces: for a nonempty compact manifold \(\mX\) without boundary and a finite-dimensional manifold \(\mN\) with a spray, we construct, on the Fr\'echet manifold \(\clC^\infty(\mX,\mN)\), a pointwise spray compatible with all evaluation maps and compute its geodesics, parallel transport, and holonomy. Finally, we study a one-parameter family \(\spr_\lambda\) of sprays on lifts of orientation-preserving circle diffeomorphisms, containing the flat spray, the canonical spray of the Lie group, and the geodesic spray of the right-invariant \(\clL^2\) metric. Our treatment of these problems does not require solving the geodesic equation on an arbitrary Fr\'echet manifold.

Sprays are the natural objects for these problems. They avoid the difficulties arising from the general linear group of a nonnormable Fr\'echet space and from topologizing spaces of continuous linear maps between Fr\'echet spaces \cite[Section~2]{E}. A spray on \(\mM\) is a symmetric second-order vector field \(\spr\colon\Tg\mM\to\Tg\Tg\mM\), homogeneous of degree two, whose geodesics are the curves \(c\) satisfying \(c''=\spr\circ c'\). The symmetric bilinear map associated with the spray determines a covariant derivative and a connection map \(\cK\colon\Tg\Tg\mM\to\Tg\mM\) \cite[Theorem~3.2, Remark~3.3]{E}. Moreover, a spray explicitly determines the geodesic equation. This is particularly relevant for weak Riemannian and weak pseudo-Riemannian metrics on infinite-dimensional manifolds, which need not induce a covariant derivative or a geodesic equation; indeed, the geodesic distance of a weak metric can even vanish \cite[Section~8]{Mic2}. Our arguments rely on local chart formulas and, for mapping spaces, on pointwise finite-dimensional ordinary differential equations; no general existence theorem for geodesics on Fr\'echet manifolds is required.

Let \((\mM,\spr)\) and \((\mM',\spr')\) be Fr\'echet manifolds with sprays. Let \(\cK\) and \(\cK'\) be their connection maps, and let \(\B\) and \(\B'\) be the associated symmetric bilinear maps in charts. For \(v\in\Tg_x\mM\), set \(\spH_v:=\ker(\cK|_{\Tg_v(\Tg\mM)})\), and define \(\spH'\) analogously on \(\mM'\). The horizontal lift \(\hor_v\colon\Tg_x\mM\to\spH_v\) is the inverse of \(\Tg\Pi_\mM|_{\spH_v}\). The Hessian of a smooth map is introduced intrinsically in \cref{II:def:hess}; for \(\pmor\colon\mM\to\mM'\), it is
\[
\Hess(\pmor)(v,u):=\cK'\bigl(\Tg(\Tg\pmor)(\hor_v u)\bigr)\in\Tg_{\pmor(x)}\mM'
\qquad(v,u\in\Tg_x\mM).
\]
In charts \(\varphi\) of \(\mM\) and \(\varphi'\) of \(\mM'\), \(\bar\pmor=\varphi'\circ\pmor\circ\varphi^{-1}\) denotes the local representative of \(\pmor\), and \(I\subseteq\R\) denotes an open interval. Our first main result characterizes spray morphisms in terms of the Hessian, connection maps, horizontal subspaces, and formulas in local charts, and relates these criteria to the preservation of parametrized geodesics.

\begingroup
\renewcommand{\thetheorem}{\getrefnumber{II:thm:crit}}
\renewcommand{\theHtheorem}{intro.4.3}
\providecommand{\theHproposition}{}\renewcommand{\theHproposition}{intro.4.3}
\begin{restatable}[Criteria]{theorem}{introcriteria}\label[theorem]{intro:criteria}
	Let \(\pmor\colon\mM\to\mM'\) be a smooth map between manifolds with sprays \((\mM,\spr)\) and \((\mM',\spr')\). The following conditions are equivalent.
	\begin{statements}[alpha]
		\item \(\Tg(\Tg\pmor)\circ \spr=\spr'\circ\Tg\pmor\).\label{intro:criteria:a}
		\item \(\Hess(\pmor)=0\).\label{intro:criteria:b}
		\item \(\cK'\circ\Tg(\Tg\pmor)=\Tg\pmor\circ \cK\) as maps \(\Tg\Tg \mM\to\Tg \mM'\).\label{intro:criteria:c}
		\item \(\Tg(\Tg\pmor)\) maps \(\spH_v\) into \(\spH'_{\Tg\pmor(v)}\) for every \(v\in\Tg \mM\).\label{intro:criteria:d}
		\item For all charts (equivalently, for an atlas of charts),\label{intro:criteria:e}
		\[ \bar\pmor''(x)(v,w)+\bar\pmor'(x)\B(x;v,w)=\B'(\bar\pmor(x);\bar\pmor'(x)v,\bar\pmor'(x)w). \]
	\end{statements}
	If, moreover, the set of \(v\in\Tg \mM\) admitting a geodesic \(\gamma\) with \(\gamma'(0)=v\) is dense in \(\Tg \mM\), then \itemref{intro:criteria:a}--\itemref{intro:criteria:e} are equivalent to
	\begin{statements}[alpha,start=6]
		\item \(\pmor\) maps parametrized geodesics to parametrized geodesics on the same interval: if \(\gamma\colon I\to\mM\) is a geodesic of \(\spr\), then \(\pmor\circ\gamma\colon I\to\mM'\) is a geodesic of \(\spr'\).\label{intro:criteria:f}
	\end{statements}
	Without the density hypothesis, \itemref{intro:criteria:a}--\itemref{intro:criteria:e} still imply \itemref{intro:criteria:f}.
\end{restatable}
\setcounter{theorem}{0}
\endgroup

For a manifold \(\mM''\) with a given spray \(\spr''\) and a smooth map \(q\colon\mM'\to\mM''\), \cref{II:prop:calc} establishes the chain rule
\[
\Hess(q\circ \pmor)(v,u)=\Hess(q)(\Tg\pmor\,v,\Tg\pmor\,u)+\Tg q\,\Hess(\pmor)(v,u)
\]
together with cancellation criteria for compositions: under the stated surjectivity hypothesis, if \(\pmor\) and \(q\circ\pmor\) are spray morphisms, then so is \(q\); under the stated injectivity hypothesis, if \(q\) and \(q\circ\pmor\) are spray morphisms, then so is \(\pmor\). \Cref{II:prop:curv} shows that every spray morphism \(\pmor\) satisfies \(R'(\Tg\pmor\,u,\Tg\pmor\,v)\,\Tg\pmor\,w=\Tg\pmor\,R(u,v)w\), where \(R\) and \(R'\) are the curvature tensors, and maps parallel vector fields along curves to parallel vector fields. \Cref{II:thm:desc} shows that a spray descends along a surjective submersion if and only if it is projectable and that the induced spray on \(\mM'\) is unique, and \cref{II:thm:lift} lifts a spray on \(\mM'\) along a submersion when the domain \(\mM\) admits smooth partitions of unity subordinate to every open cover. In addition, \cref{II:prop:tl,II:prop:jac} construct the complete lift and identify its geodesics with Jacobi fields.

For finite-dimensional manifolds, totally geodesic maps and the second fundamental form of a map are well studied \cite{Nore86,Vilms70}, and connection-preserving spray maps are studied in \cite{Hicks66}. For Banach manifolds, a spray morphism is the case \(\varphi=\Tg\pmor\) of the \(\varphi\)-related sprays of \cite[Section~3]{KS}. In the present paper, we formulate these notions for arbitrary smooth maps between Fr\'echet manifolds via the Hessian and its chain rule; descent and lifting are compared with \cite{Blum87,KT91,Xu22} and \cite[Lemmas~3.17 and~3.18]{KS} in \cref{II:sec:fib}. The connection between complete lifts and Jacobi fields is well established; we give the relevant finite-dimensional and Banach comparisons in \cref{sec:tl}.

The new contributions are the Hessian calculus for arbitrary smooth maps between general Fr\'echet manifolds, the evaluation characterization of the pointwise spray and the pointwise Hessian criterion (\Cref{I:prop:main,II:thm:detect}), a global criterion for descent, both necessary and sufficient, together with an example, given by a covering map, which shows that the corresponding condition in charts is not sufficient (\Cref{II:thm:desc,II:ex:cover}), the one-parameter family \(\spr_\lambda\), and the explicit maximal existence intervals for general \(\lambda\) (\Cref{IV:prop:first}). The composition, curvature, and complete-lift formulas are classical in finite dimensions and are extended here by computations in charts; earlier results for metrics and for particular sprays are cited at the corresponding statements.

We next apply the spray-morphism framework to smooth mapping spaces. Compatibility of every evaluation map with the sprays determines a unique pointwise spray on the mapping space, whose geodesics, parallel transport, and holonomy we then analyse.

Let \(\mX\) be a nonempty compact manifold without boundary, and let \(\mN\) be a finite-dimensional manifold with a smooth spray \(\spr\) and connection map \(\cK_\mN\). Set
\[
\Mp:=\clC^\infty(\mX,\mN),\qquad \Mp_1:=\clC^\infty(\mX,\Tg\mN),\qquad \Mp_2:=\clC^\infty(\mX,\Tg\Tg\mN).
\]
For a finite-dimensional manifold \(\mP\), let \(\eulK_\mP\colon\Tg\clC^\infty(\mX,\mP)\to\clC^\infty(\mX,\Tg\mP)\) be the canonical isomorphism, and set \(\eulZ:=\eulK_{\Tg\mN}\circ\Tg\eulK_\mN\colon\Tg\Tg\Mp\to\Mp_2\). For a smooth map \(h\), we write \(h_*\) for the pushforward \(\zs\mapsto h\circ\zs\) on spaces of smooth maps. Thus \(\spr_*\zs=\spr\circ\zs\) for \(\zs\in\Mp_1\), and \((\cK_\mN)_*\) is the pushforward by \(\cK_\mN\). The pointwise spray is defined by
\[
\Sh:=\eulZ^{-1}\circ\spr_*\circ\eulK_\mN\colon\Tg\Mp\to\Tg\Tg\Mp;
\]
under the identifications \(\Tg\Mp=\Mp_1\) and \(\Tg\Tg\Mp=\Mp_2\), it is given by \(\zs\mapsto\spr\circ\zs\). Evaluation at \(x\in\mX\) is denoted by \(\ev_x\colon\Mp\to\mN\).

By \cref{I:lem:spray,I:prop:connection,I:prop:main}, \(\Sh\) is a smooth spray on \(\Mp\), its connection map is \(\cK_\Mp=\eulK_\mN^{-1}\circ(\cK_\mN)_*\circ\eulZ\), and for every \(x\in\mX\) the evaluation map \(\ev_x\) is a surjective split submersion and a spray morphism. Conversely, every map \(\Sh'\colon\Tg\Mp\to\Tg\Tg\Mp\) satisfying \(\Tg(\Tg\ev_x)\circ\Sh'=\spr\circ\Tg\ev_x\) for all \(x\in\mX\) coincides with \(\Sh\). \Cref{I:lem:local} also provides the local representatives of \(\Sh\) and \(\cK_\Mp\) in the charts of \(\Mp\) induced by a local addition on \(\mN\) (\cref{sec:mapfacts}), and \cref{I:lem:spray} shows that \(\Sh\) does not depend on the choice of local addition.

For a smooth map \(q\colon\mQ\to\Mp\), we write \(q^\wedge\colon\mQ\times\mX\to\mN\) for its adjoint, defined by \(q^\wedge(a,x)=q(a)(x)\).
Our second main result shows that the Hessian of a smooth map into \(\Mp\) is determined pointwise by evaluation maps, characterizing spray morphisms into \((\Mp,\Sh)\) in terms of their pointwise evaluations and, via the exponential law, their adjoints.

\begingroup
\renewcommand{\thetheorem}{\getrefnumber{II:thm:detect}}
\renewcommand{\theHtheorem}{intro.6.2}
\providecommand{\theHproposition}{}\renewcommand{\theHproposition}{intro.6.2}
\begin{restatable}[Evaluation Criterion]{theorem}{introdetect}\label[theorem]{intro:detect}
	Let \((\mQ,\spr_\mQ)\) be a manifold with a spray, let \(q\colon\mQ\to\Mp\) be smooth, and set \(q_x:=\ev_x\circ q\). For \(v,u\in\Tg_a\mQ\) and \(x\in \mX\),
	\[
	\Tg\ev_x\bigl(\Hess(q)(v,u)\bigr)=\Hess(q_x)(v,u).
	\]
	Hence \(\Hess(q)=0\) if and only if \(\Hess(q_x)=0\) for all \(x\in\mX\); that is, \(q\) is a spray morphism \((\mQ,\spr_\mQ)\to(\Mp,\Sh)\) if and only if every \(q_x\colon(\mQ,\spr_\mQ)\to(\mN,\spr)\) is a spray morphism. Equivalently, by the exponential law for mapping spaces, \(q\mapsto q^\wedge\) is a bijection from the set of spray morphisms \(\mQ\to\Mp\) onto the set of smooth maps \(\hat q\colon\mQ\times \mX\to \mN\) for which each \(\hat q(\cdot,x)\) is a spray morphism.
\end{restatable}
\setcounter{theorem}{0}
\endgroup

On a general Fr\'echet manifold with a spray, geodesics and parallel transport with given initial data need not exist (\cref{II:rem:existence}). For the pointwise spray, we prove their existence and uniqueness. \Cref{II:prop:geod} characterizes geodesics pointwise and, on the domains induced by the finite-dimensional geodesic flow \(\Fl^\spr\), yields
\[
\Fl_t^{\Sh}(\zs)=\Fl_t^\spr\circ\zs,
\qquad
\exp^{\Sh}(\zs)={\exp^\spr}\circ\zs
\]
for the flow \(\Fl^{\Sh}\) and the corresponding exponential maps. Uniqueness follows from pointwise finite-dimensional uniqueness, since evaluation maps separate points. \Cref{II:prop:conj} treats local diffeomorphisms of mapping spaces and conjugate vectors. \Cref{II:prop:pt} expresses a parallel vector field \(\eta\) along a smooth curve \(c\) by
\[
\eta(t)(x)=P^\mN_{c_x;0\to t}(\eta_0(x)),
\]
where \(c_x=\ev_x\circ c\), \(\eta_0\in\Tg_{c(0)}\Mp\), and \(P^\mN_{c_x;0\to t}\) denotes parallel transport in \(\mN\); parallel transports along loops therefore belong to a gauge group.

For \(g\in\Mp\), the bundle \(\mathrm{Aut}(g^*\Tg\mN)\) and its group of smooth sections are defined in \cref{II:def:gauge}; \cref{II:lem:gauge} proves that
\[
\Gaugegr_g:=\Gamma\bigl(\mathrm{Aut}(g^*\Tg\mN)\bigr)
\]
is a group under pointwise composition, the gauge group, acting pointwise on the sections of \(g^*\Tg\mN\). These pointwise transports compose along a piecewise-smooth loop \(c\) at \(g\) to give \(P_c\in\Gaugegr_g\), and these transports form the holonomy group \(\mathrm{Hol}_g(\Mp,\Sh)\), a subgroup of \(\Gaugegr_g\), by \cref{II:lem:holonomy-group}. Here \(\SO\) and \(\GL\) denote special orthogonal and general linear groups,
and \(\Sph^1,\Sph^2\) denote the circle and the unit round \(2\)-sphere; the
round metric and its geodesic spray are made precise in \cref{II:def:round}.
Let \(\mX=\Sph^1\) and \(\mN=\Sph^2\) with this metric and spray, fix a point
\(o\in\Sph^2\), and let \(g\) be the constant map with value \(o\). Then every
\(h\in\mathrm{Hol}_g(\Mp,\Sh)\) is a loop in \(\SO(\Tg_o\Sph^2)\cong\SO(2)\)
with even winding number. Since \(\clC^\infty(\Sph^1,\SO(2))\) contains loops
of odd winding number, \(\mathrm{Hol}_g\) is a proper subgroup of
\(\clC^\infty(\Sph^1,\SO(2))\). It is also a proper subgroup of the gauge
group \(\Gaugegr_g\): every \(h\in\mathrm{Hol}_g(\Mp,\Sh)\) satisfies
\(h(x)\in\SO(\Tg_o\Sph^2)\) for all \(x\in\Sph^1\), and the constant section
\(x\mapsto2\id\) of \(\Gaugegr_g\) does not
(\Cref{II:ex:hol}, using \cref{lem:sphere:b}).

For geodesic sprays of strong Riemannian metrics and for \(\clL^2\) mapping-space metrics, the pointwise spray, its connection map (called connector in \cite{Sch}), and its geodesics are treated in \cite[5.2--5.7, Remark~5.9(b), Example~5.10]{Sch} and \cite[Lemma~2.1, Lemma~3.1, Proposition~3.4, Proposition~3.5, Proposition~4.2]{Bru18}. The contribution here is a chart-based treatment for arbitrary sprays and arbitrary nonempty compact \(\mX\), together with the formula for the associated symmetric bilinear map in charts and the characterization by evaluation maps. \Cref{II:cor:source,II:prop:geod} extend the corresponding naturality and pointwise computations to arbitrary sprays.

Finally, we turn to lifts of orientation-preserving circle diffeomorphisms. We introduce a one-parameter family of sprays that contains the flat spray, the canonical spray of the Lie group, and the geodesic spray of the right-invariant \(\clL^2\) metric. We prove the uniqueness of the geodesics of these sprays by means of a first integral, determine their maximal existence intervals, and determine when translations, evaluation maps, and inversion are spray morphisms.

Set \(\Sph^1=\R/\Z\) and \(\spE:=\clC^\infty(\Sph^1)\), regarded as the space of smooth \(1\)-periodic functions on \(\R\). Let \(\Difl\) be the group of lifts \(f\colon\R\to\R\) of orientation-preserving circle diffeomorphisms, so that \(f(x+1)=f(x)+1\) and \(f'>0\); its quotient by the integer translations is \(\Diff^+(\Sph^1)\). The global chart \(f=\id+\psi\) identifies \(\Difl\) with \(U:=\{\psi\in\spE:1+\psi'>0\}\) and \(\Tg\Difl\) with \(U\times\spE\). For \(\lambda\in\R\), \(f\in\Difl\), and \(v,w\in\spE\), define
\[
\B_\lambda(f;v,w):=\frac{\lambda(vw'+v'w)}{2f'},
\qquad
\spr_\lambda(f,v):=\bigl(f,v;\,v,\,\lambda vv'/f'\bigr).
\]
A geodesic is a smooth curve \(g\colon I\to\Difl\) on an open interval \(I\ni0\) satisfying
\[
g_{tt}=\B_\lambda(g;g_t,g_t);
\]
subscripts denote the classical partial derivatives of \(g(t,x)\), and \(\partial_x\) denotes differentiation in \(x\). For such a geodesic, \(u(t,\cdot)\) is defined by \(u(t,g(t,y))=g_t(t,y)\). For \((f_0,v_0)\in\Tg\Difl\), set \(u_0:=v_0\circ f_0^{-1}\) and \(a:=1-\lambda\). We further put
\[
I^*:=\{t\in\R:\ 1+a\,t\,u_0'(x)>0 \text{ for every } x\in\R\}.
\]
Since \(u_0'\) is continuous and \(1\)-periodic, \(I^*\) is an open interval
containing \(0\). If \(a=0\) or \(v_0\) is constant, then \(a\,u_0'=0\) and
\(I^*=\R\). Suppose that \(a\ne0\) and that \(v_0\) is not constant. Then
\(u_0\) is not constant, and \(\int_0^1u_0'\dd x=0\) shows that \(u_0'\) takes
both signs. Hence
\[
m_\pm:=\max_x\,(\mp a\,u_0')>0
\qquad\text{and}\qquad
I^*=(-1/m_-,\,1/m_+).
\]
For a smooth \(1\)-periodic function \(c\), \(\phi^c_t\) denotes the flow of \(c\,\partial_x\) on \(\R\).
The following proposition characterizes the geodesics of \(\spr_\lambda\) via the first integral \(g_tg_x^{-\lambda}\), which does not depend on \(t\) along a geodesic, establishes their uniqueness, determines their completeness for \(\lambda=1\) and their maximal existence intervals for \(\lambda\ne1\), and records the special cases \(\lambda=0\) and \(\lambda=-2\).

\begingroup
\renewcommand{\thetheorem}{\getrefnumber{IV:prop:first}}
\renewcommand{\theHtheorem}{intro.7.6}
\providecommand{\theHproposition}{}\renewcommand{\theHproposition}{intro.7.6}
\begin{restatable}[Geodesics of \(\spr_\lambda\)]{proposition}{introfirstintegral}\label[proposition]{intro:first}
	Let \(\lambda\in\R\) and \((f_0,v_0)\in\Tg\Difl\). Then the following hold.
	\begin{statements}[alpha]
		\item A smooth curve \(g\colon I\to\Difl\) is a
		geodesic if and only if \(g_t\,g_x^{-\lambda}\) is independent of \(t\), that
		is, if and only if \(g_t=c(x)\,g_x^{\lambda}\) for some function \(c\). If
		moreover \((g(0),g_t(0))=(f_0,v_0)\), then \(c=v_0f_0'^{-\lambda}\).
		\item Two geodesics with the same initial velocity
		coincide on their common interval. Hence \(\spr_\lambda\) has property
		\textup{(U)} of \Cref{sec:sprays}.
		\item If \(\lambda=1\), then \(g(t)=f_0\circ\phi^{c}_t\) with
		\(c=v_0/f_0'\) is the geodesic with initial velocity \((f_0,v_0)\), and it is
		defined for all \(t\in\R\). In particular, \(\spr_1\) is geodesically complete.
		\item If \(\lambda\ne1\), then there is a geodesic with
		initial velocity \((f_0,v_0)\) on \(I^*\), and every geodesic with this initial
		velocity is defined on a subinterval of \(I^*\). If \(v_0\) is not constant,
		then \(I^*\) is bounded. In particular, \(\spr_\lambda\) is geodesically
		incomplete for every \(\lambda\ne1\).
		\item If \(\lambda=0\), then the geodesic with initial
		velocity \((f_0,v_0)\) is \(g=f_0+tv_0\). If \(\lambda=-2\) and \(v_0\) is not
		constant, then the right endpoint of \(I^*\) is
		\(1/\bigl(3\max_x(-u_0')\bigr)\), and this is the maximal existence time of the
		smooth \(1\)-periodic solution of \(u_t+3uu_x=0\) with \(u(0,\cdot)=u_0\).
	\end{statements}
\end{restatable}
\setcounter{theorem}{0}
\endgroup

\Cref{IV:prop:family} proves that each \(\spr_\lambda\) is a smooth spray, establishes right invariance, identifies the flat spray, the canonical spray of the Lie group, and the Burgers spray as special cases, and derives the Eulerian form \(u_t+(1-\lambda)uu_x=0\) of the geodesic equation, which is used to determine the maximal existence intervals. Right and left translations are given by \(R_hf=f\circ h\) and \(L_\vartheta f=\vartheta\circ f\) for \(h,\vartheta\in\Difl\).

\Cref{IV:prop:mor} determines, by computing Hessians, when translations, the evaluations \(\mathrm{ev}_x\colon\Difl\to\R\), \(f\mapsto f(x)\), and the inversion \(\iota(f)=f^{-1}\) are spray morphisms. Right translations are automorphisms of \(\spr_\lambda\) for every \(\lambda\). For \(\lambda=1\), every left translation is an automorphism, whereas for \(\lambda\ne1\), the automorphisms among the left translations are precisely the rotations \(L_{\id +\beta}\), \(\beta\in\R\). There exists a spray on \(\R\) for which \(\mathrm{ev}_x\) is a morphism if and only if \(\lambda=0\), and in that case it is the flat spray. The inversion \(\iota\) is a morphism \(\spr_\lambda\to\spr_\mu\) if and only if \(\lambda=\mu=1\). In particular, the additional left-translation and inversion symmetries are confined to \(\lambda=1\), apart from the rotations present for every \(\lambda\).

The Euler--Arnold framework is classical \cite[Sections~3--5 and 9--10]{Ar}, as is the fact that the inviscid Burgers equation is the geodesic equation of the right-invariant \(\clL^2\) metric on \(\Diff(\Sph^1)\) \cite[Section~3.3]{Ko04}; the failure of the exponential map to be locally surjective at the identity is given in \cite[Example~3.42]{Sch}. Here we place the pointwise spray, the canonical spray of the Lie group, and the Burgers spray in a single family in the global chart \(f=\id+\psi\), and derive uniqueness from the first integral and the maximal existence intervals from the Eulerian form of the geodesic equation.

The paper is organized as follows. \Cref{sec:prelim} states the conventions, recalls sprays, connection maps, and manifolds of mappings, and compares our notion of a spray with the usual one in finite dimensions. \Cref{sec:pointwise} constructs the pointwise spray, \cref{sec:morph} develops the calculus of spray morphisms, and \cref{sec:tl} treats the complete lift and Jacobi fields. \Cref{sec:map} studies evaluation criteria, geodesics, flows, parallel transport, and holonomy on mapping spaces. Finally, \cref{sec:diff} introduces the one-parameter family \(\spr_\lambda\), proves the results on first integrals and maximal existence intervals, and determines when translations, evaluations, and inversion are spray morphisms.

\section{Preliminaries}\label{sec:prelim}

Throughout, we assume that all manifolds are smooth, Hausdorff, and modelled on Fr\'echet spaces (including finite-dimensional spaces), and that finite-dimensional manifolds are additionally second countable (as in \cref{sec:mapfacts}). Smoothness is understood in the sense of Michal and Bastiani, that is, for Keller's \(\clC^\infty_c\)-maps, which we now recall.

\begin{definition}[Michal--Bastiani Differentiability]\label[definition]{def:bastiani}
Let \(\spE,\spF\) be Fr\'echet spaces, let \(U\subseteq\spE\) be open, and let \(f\colon U\to\spF\) be continuous. Put \(\Df^0f:=f\). For \(k\ge1\), suppose recursively that \(\Df^{k-1}f\colon U\times\spE^{k-1}\to\spF\) has been defined and set
\begin{equation}\label{I:eq:bastiani}
\Df^kf(x;v_1,\dots,v_k)
:=\lim_{t\to0}\frac{\Df^{k-1}f(x+tv_k;v_1,\dots,v_{k-1})-\Df^{k-1}f(x;v_1,\dots,v_{k-1})}{t},
\end{equation}
whenever the limit exists, with \(x+tv_k\in U\). We say that \(f\) is of class \(\clC^\infty_c\), or \emph{Michal--Bastiani smooth}, if all iterated directional derivatives \(\Df^kf\) exist and the maps
\[
\Df^kf\colon U\times\spE^k\longrightarrow\spF,
\qquad k\ge0,
\]
are continuous. A map between manifolds is smooth when all its local representatives have this property.
\end{definition}

\subsection{Sprays and connection maps}\phantomsection\label{sec:sprays}
Let \(\mM\) be a manifold modelled on a Fr\'echet space. A \emph{manifold with a spray} is a pair \((\mM,\spr)\) consisting of such a manifold and a spray \(\spr\) on it, in the sense defined next. We write
\(\Pi_\mM\colon\Tg \mM\to \mM\) and \(\Pi_{\Tg \mM}\colon\Tg(\Tg \mM)\to\Tg \mM\) for the bundle projections and
\(\symsfup{L}^\mM_s\colon\Tg \mM\to\Tg \mM\), \(v\mapsto sv\). Following \cite[Section~2]{E}, a \emph{second-order vector
field} is a smooth map \(\spr\colon\Tg \mM\to\Tg\Tg \mM\) with \(\Tg\Pi_\mM\circ \spr=\id_{\Tg \mM}\); we call it
\emph{symmetric} if \(\Pi_{\Tg \mM}\circ \spr=\id_{\Tg \mM}\); a symmetric second-order vector field is
a \emph{spray} if
\begin{equation}\label{SP1}
\spr(sv)=\Tg \symsfup{L}^\mM_s\bigl(s\,\spr(v)\bigr)\qquad(s\in\R,\ v\in\Tg \mM),
\end{equation}
where \(s\spr(v)\) is scalar multiplication in the vector space \(\Tg_v(\Tg \mM)\). Throughout, \(s\) denotes a real scalar.

\emph{Derivative conventions.} For a curve \(c\colon I\to\mM\), \(c'\colon I\to\Tg\mM\) denotes its velocity and \(c''\colon I\to\Tg\Tg\mM\) the velocity of the curve \(c'\). Dots denote derivatives of local representatives with respect to the curve parameter: for a local representative \(x\colon I\to\spE\),
\[
\dot x(t)=\frac{\dd x}{\dd t}(t),
\qquad
\ddot x(t)=\frac{\dd^2x}{\dd t^2}(t).
\]
For a map \(\omega\) between model spaces of charts, \(\omega'\), \(\omega''\), and \(\omega'''\) denote its successive derivatives.

Let \((W,\varphi)\) be a chart of \(\mM\) with values in a Fr\'echet space \(\spE\).
Then \(\Tg W\cong\varphi(W)\times \spE\), \(\Tg\Tg W\cong(\varphi(W)\times \spE)\times(\spE\times \spE)\), and
a spray has the local representative
\[
\spr_\varphi(x,v)=\bigl(x,v;\,v,\,\B_\varphi(x;v,v)\bigr),
\]
where \((x,v,w)\mapsto \B_\varphi(x;v,w)\) is jointly smooth and symmetric bilinear in \((v,w)\). We call \(\B_\varphi\) the \emph{symmetric bilinear map associated with} \(\spr\) in the chart \(\varphi\) \cite[(2.2)]{E}. In a chart, \cref{SP1} says exactly that
\(
\B_\varphi(x;sv,sv)=s^2\B_\varphi(x;v,v).
\)
A \emph{geodesic} of \(\spr\) is a smooth curve \(g\colon I\to\mM\) on an open interval \(I\) with \(g''=\spr\circ g'\); in a chart, \(\ddot x=\B_\varphi(x;\dot x,\dot x)\).
Thus for the geodesic spray of a connection with Christoffel symbols \(\Gamma\) one has
\(\B_\varphi=-\Gamma\). For a change of charts \(\omega=\psi\circ\varphi^{-1}\) one has \cite[(3.2), (3.4)]{E}
\begin{align}
	&\Tg\Tg\omega(x,v;u,w)
	=\bigl(\omega(x),\omega'(x)v;\ \omega'(x)u,\ 
	\omega''(x)(u,v)+\omega'(x)w\bigr),
	\label{I:eq:TT}\\
	&\B_\psi\bigl(\omega(x);\omega'(x)v,\omega'(x)w\bigr)
	=\omega''(x)(v,w)+\omega'(x)\B_\varphi(x;v,w).
	\label{I:eq:Btrans}
\end{align}
Both are consequences of the chain rule. Conversely, a family of jointly smooth symmetric bilinear maps \(\B_\varphi\) on the charts of an atlas covering \(\mM\), satisfying \cref{I:eq:Btrans} on overlaps, defines a spray. The \emph{connection map} of \(\spr\) is the
unique bundle morphism \(\cK\colon\Tg\Tg \mM\to\Tg \mM\) whose local representatives are
\(\cK_\varphi(x,v;u,w)=(x,\,w-\B_\varphi(x;v,u))\) \cite[Lemma~3.1, Theorem~3.2]{E}; the covariant derivative
is \(\nabla_YX=\cK\circ\Tg X\circ Y\). In particular, two bundle morphisms with the same local
representatives in an atlas coincide.

Let \(c\colon I\to\mM\) be a smooth curve. A \emph{vector field along} \(c\) is a
smooth curve \(\eta\colon I\to\Tg\mM\) with \(\Pi_\mM\circ\eta=c\). Its
\emph{covariant derivative along} \(c\) is the vector field
\(\nabla_t\eta:=\cK\circ\eta'\) along \(c\); in a chart,
\(\nabla_t\eta=\dot\eta-\B(c;\dot c,\eta)\). We call \(\eta\) \emph{parallel
along} \(c\) if \(\nabla_t\eta=0\), that is, if \(\dot\eta=\B(c;\dot c,\eta)\) in
every chart.

We say that \(\spr\) has \emph{property} (U) if any two geodesics
\(\gamma_1\colon I_1\to\mM\) and \(\gamma_2\colon I_2\to\mM\) of \(\spr\),
defined on open intervals containing \(0\) and with
\(\gamma_1'(0)=\gamma_2'(0)\), coincide on \(I_1\cap I_2\). A spray \(\spr\) on \(\mM\) is called \emph{geodesically complete} if for every
\(v\in\Tg\mM\) there is a geodesic \(\gamma\colon\R\to\mM\) of \(\spr\) with
\(\gamma'(0)=v\); otherwise it is called \emph{geodesically incomplete}.

\begin{definition}[Spray Morphism]\label[definition]{I:def:morphism}
Let \((\mM,\spr)\) and \((\mM',\spr')\) be manifolds with sprays. A smooth map
\(\pmor\colon\mM\to\mM'\) is called a \emph{spray morphism}, written
\(\pmor\colon(\mM,\spr)\to(\mM',\spr')\), if
\[
\Tg(\Tg\pmor)\circ \spr=\spr'\circ\Tg\pmor .
\]
\end{definition}
A spray morphism \(\pmor\) maps geodesics to geodesics:
\[
(\pmor\circ g)''=\Tg(\Tg\pmor)\,g''=\Tg(\Tg\pmor)\,\spr(g')=\spr'\bigl((\pmor\circ g)'\bigr).
\]
For a diffeomorphism \(\pmor\) of \(\mM\) onto itself with \(\spr'=\spr\), \cref{I:def:morphism} is exactly the notion of an
automorphism of the spray \(\spr\) in \cite[Section~2.1]{E2}. The calculus of spray morphisms is developed in \cref{sec:morph}.

A smooth map \(\pmor\colon\mM\to \mM'\) is a \emph{split submersion} if every point has charts \(\varphi\colon W\to \spE_1\times \spE_2\), \(\varphi'\colon W'\to \spE_1\) in which its local representative is the projection \(\pr_1\). Throughout, \emph{submersion} means split submersion.

\subsection{Local additions and manifolds of mappings}\label{sec:mapfacts}
Throughout, \(\mX\) is a nonempty compact smooth manifold without boundary and \(\mP\) is a finite-dimensional smooth manifold (Hausdorff and second countable, hence paracompact, so that Riemannian metrics and local additions exist). A \emph{local addition} on \(\mP\) is a pair \((U,\Sigma)\), where \(U\subseteq\Tg \mP\)
is an open neighbourhood of the zero section and \(\Sigma\colon U\to \mP\) is smooth with
\(\Sigma(0_y)=y\), such that \(\theta:=(\Pi_\mP,\Sigma)\colon U\to \mP\times \mP\) is a diffeomorphism onto
an open subset \cite[Definition~2.20]{Sch}. Local additions exist (restrict the exponential map of a
Riemannian metric to a suitable neighbourhood of the zero section). Put \(U_y:=U\cap\Tg_y\mP\) and
\(\Sigma_y:=\Sigma|_{U_y}\).

\begin{lemma}[Restriction of a Local Addition to a Fibre]\label[lemma]{I:lem:fibre}
For every \(y\in \mP\), \(\Sigma_y\) is a diffeomorphism of \(U_y\) onto the open set
\(\mP_y:=\Sigma(U_y)\subseteq \mP\).
\end{lemma}
\begin{proof}
First, \(U_y=\theta^{-1}(\{y\}\times \mP)\) is a closed submanifold of \(U\), and \(\theta\) maps it
diffeomorphically onto
\[
\theta(U)\cap(\{y\}\times \mP)=\{y\}\times \mP_y,
\]
which is open in \(\{y\}\times \mP\). Since \(\Sigma_y=\pr_2\circ\theta|_{U_y}\), the claim follows.
\end{proof}
We write \(\psi_y:=\Sigma_y^{-1}\colon\mP_y\to U_y\subseteq\Tg_y\mP\); this is a chart of \(\mP\) whose
model space is the vector space \(\Tg_y\mP\). We use the following facts on the mapping space \(\clC^\infty(\mX,\mP)\), endowed with the compact-open \(\clC^\infty\)-topology. Each fact has its own label for later reference.

\begin{mappingfacts}
\item\label{fact:charts} \emph{Charts} \cite[Definition~2.14, Proposition~2.21, C.10--C.11]{Sch}. For \(f\in \clC^\infty(\mX,\mP)\) let
\[
\spF_f:=\{\tau\in \clC^\infty(\mX,\Tg \mP):\Pi_\mP\circ\tau=f\}.
\]
This is the space of sections of \(f^*\Tg \mP\) \cite[C.8]{Sch}; it is a Fr\'echet space, being a closed subspace of a finite product of spaces \(\clC^\infty(U_i,\R^d)\), \(d=\dim \mP\), for finitely many chart domains \(U_i\) of \(\mX\) over which \(f^*\Tg \mP\) is trivial. Define also
\[
O_f:=\{\tau\in \spF_f:\tau(\mX)\subseteq U\},
\qquad
O'_f:=\{g\in\clC^\infty(\mX,\mP):(f,g)(\mX)\subseteq\theta(U)\},
\]
which are open in \(\spF_f\) and \(\clC^\infty(\mX,\mP)\), respectively. Then
\[
\phi_f\colon O_f\to O'_f,\qquad \tau\mapsto\Sigma\circ\tau
\]
is a bijection with inverse \(g\mapsto\theta^{-1}\circ(f,g)\), and the maps \(\phi_f^{-1}\) are the charts of
the canonical Fr\'echet manifold structure on \(\clC^\infty(\mX,\mP)\) \cite[Definition~2.14, Proposition~2.21]{Sch}, which does not depend on \((U,\Sigma)\) \cite[Lemma~2.16(b), C.10--C.11]{Sch}.
\item\label{fact:tangent} \emph{Tangent bundle} \cite[Proposition~2.21, C.12]{Sch}; see also \cite[Theorem~A.12]{AGS20} and \cite[Theorem~5.14]{GS}. The map
\(\eulK_\mP\colon\Tg \clC^\infty(\mX,\mP)\to \clC^\infty(\mX,\Tg \mP)\), \(v\mapsto(\Tg\ev_x(v))_{x\in \mX}\), is an isomorphism of smooth vector
bundles over the identity of \(\clC^\infty(\mX,\mP)\).
For \(v=[\gamma]\) represented by a curve \(\gamma\) in \(\clC^\infty(\mX,\mP)\),
\[
\eulK_\mP(v)(x)=\frac{\dd}{\dd t}\bigg|_{t=0}\gamma(t)(x).
\]
\item\label{fact:push} \emph{Pushforward} \cite[Corollary~2.19]{Sch}. If \(h\colon\mP\to \mQ\) is a smooth map between
finite-dimensional manifolds, then \(h_*\colon\clC^\infty(\mX,\mP)\to \clC^\infty(\mX,\mQ)\), \(g\mapsto h\circ g\), is smooth.
Under the identifications of \Cref{fact:tangent}, \(\Tg(h_*)\) corresponds to \((\Tg h)_*\) \cite[2.22, diagram (2.6), left as Exercise~2.3.6]{Sch}; this is \cref{I:lem:nat:i} below.
\item\label{fact:superposition} \emph{Superposition operators on sections} \cite[Lemma~5.2(1)]{Mic2}. Let \(\bund{E}_1,\bund{E}_2\to \mX\) be vector bundles over the compact manifold \(\mX\), \(\Omega\subseteq \bund{E}_1\)
an open neighbourhood of the image of a smooth section and \(H\colon\Omega\to \bund{E}_2\) a smooth map with
\(\pi_{\bund{E}_2}\circ H=\pi_{\bund{E}_1}|_\Omega\). Then \(\Gamma(\Omega):=\{\sigma\in\Gamma(\bund{E}_1):\sigma(\mX)\subseteq\Omega\}\) is open in \(\Gamma(\bund{E}_1)\) and \(\sigma\mapsto H\circ\sigma\) is
smooth \(\Gamma(\Omega)\to\Gamma(\bund{E}_2)\). Moreover, by the exponential law for sections \cite[Lemmas~A.2 and~A.4]{AGS20}, for every vector bundle \(\bund E\to\mX\) and every smooth manifold \(\mfd L\),
\(h\colon\mfd{L}\to\Gamma(\bund{E})\) is smooth if and only if \(h^\wedge\colon\mfd{L}\times \mX\to \bund{E}\) is smooth, and \(\ev\colon\Gamma(\bund{E})\times \mX\to \bund{E}\) is smooth;
so smoothness of \(\sigma\mapsto H\circ\sigma\) reduces to smoothness of \((\sigma,x)\mapsto H(\sigma(x))\).
\item\label{fact:evaluation} \emph{Evaluation} \cite[Lemma~2.16(a), Exercise~2.3.3(a)]{Sch}. The map \(\ev\colon\clC^\infty(\mX,\mP)\times \mX\to \mP\) is smooth; for fixed \(x\), \(\ev_x\) is a
submersion. The latter assertion is proved directly for our charts in the submersion part of the proof of \cref{I:prop:main}.
\end{mappingfacts}

We write \(\Mp_\mP:=\clC^\infty(\mX,\mP)\) and \(\Pi_{\Mp_\mP}\colon\Tg\Mp_\mP\to\Mp_\mP\) for its tangent bundle projection.
For \(x\in \mX\) let \(\ev_x\colon\Mp_\mP\to \mP\) be evaluation; it is smooth  by \Cref{fact:evaluation}.

\begin{lemma}[Naturality]\label[lemma]{I:lem:nat}
The identifications \(\eulK_\mP\) have the following properties.
\begin{statements}
\item\label{I:lem:nat:i} If \(h\colon\mP\to \mQ\) is smooth, then \(\eulK_\mQ\circ\Tg(h_*)=(\Tg h)_*\circ\eulK_\mP\).
\item\label{I:lem:nat:ii} \(\Pi_{\Mp_\mP}=(\Pi_\mP)_*\circ\eulK_\mP\).
\item\label{I:lem:nat:iii} \(\eulK_\mP(sv)=s\,\eulK_\mP(v)\) pointwise, for \(s\in\R\); hence \(\eulK_\mP\circ\symsfup{L}^{\Mp_\mP}_s=(\symsfup{L}^\mP_s)_*\circ\eulK_\mP\).
\item\label{I:lem:nat:iv} \(\Tg(\ev_x)=\ev_x^{\Tg \mP}\circ\eulK_\mP\), where \(\ev_x^{\Tg \mP}\colon\clC^\infty(\mX,\Tg \mP)\to\Tg \mP\) is evaluation at \(x\).
\end{statements}
\end{lemma}
\begin{proof}
	Let \(v\in\Tg_g\Mp_\mP\). 
	\noindent
	\itemref{I:lem:nat:i}\enspace
	Since \(\ev_x\circ h_*=h\circ\ev_x\), the chain rule gives
	\begin{align*}
		\eulK_\mQ(\Tg(h_*)v)(x)
		&=\Tg\ev_x(\Tg(h_*)v)
		=\Tg h(\Tg\ev_x(v))\\
		&=\Tg h\bigl(\eulK_\mP(v)(x)\bigr)
		=\bigl((\Tg h)_*\eulK_\mP(v)\bigr)(x).
	\end{align*}
	As \(x\) is arbitrary, the identity follows.
	
	\medskip\noindent
	\itemref{I:lem:nat:ii}\enspace
	Because \(\Tg\ev_x\) covers \(\ev_x\),
	\[
	\Pi_\mP\bigl(\eulK_\mP(v)(x)\bigr)
	=\Pi_\mP(\Tg\ev_x(v))
	=\ev_x(\Pi_{\Mp_\mP}(v))
	=g(x)
	=\Pi_{\Mp_\mP}(v)(x).
	\]
	Since \(x\) is arbitrary, the identity follows.
	
	\medskip\noindent
	\itemref{I:lem:nat:iii}\enspace
	The pointwise formula is the fibrewise linearity in \Cref{fact:tangent}.
	Applying it to \(\symsfup{L}^{\Mp_\mP}_sv=sv\) gives
	\[
	\bigl(\eulK_\mP\circ \symsfup{L}^{\Mp_\mP}_s\bigr)(v)
	=s\,\eulK_\mP(v)
	=\bigl((\symsfup{L}^\mP_s)_*\circ\eulK_\mP\bigr)(v),
	\]
	which is the stated relation with \((\symsfup{L}^\mP_s)_*\).
	
	\medskip\noindent
	\itemref{I:lem:nat:iv}\enspace
	By the definition of \(\eulK_\mP\) in \Cref{fact:tangent}, both sides map \(v\) to
	\(\Tg\ev_x(v)\).
\end{proof}

\subsection{Sprays in finite dimensions}\label{sec:finite-sprays}
The sprays of \cref{sec:sprays} are defined on the whole tangent bundle and are homogeneous for all \(s\in\R\), as in \cite{APS60} and \cite[Chapter~IV]{Lang99}. In finite-dimensional spray geometry, a spray is usually defined only outside the zero section. We now show how the two notions are related. That a spray of class \(\clC^2\) on the whole tangent bundle is automatically smooth is known \cite[Section~2]{Szi09}; we include a complete proof and relate the result to the definition in \cref{sec:sprays}.                                                             

In this subsection, \(\mN\) is a manifold of finite positive dimension, \((x,y)\) are the coordinates on \(\Tg\mN\) induced by a chart of \(\mN\), and repeated indices are summed. In finite dimensions, smoothness in the sense of \cref{def:bastiani} is the usual \(\clC^\infty\)-smoothness.

\begin{definition}[Spray on the Slashed Tangent Bundle]\label[definition]{def:slashed}
A \emph{spray on the slashed tangent bundle} \(\Tg\mN\setminus0\) is a smooth vector field \(\spr^\circ\) on \(\Tg\mN\setminus0\) that, in the coordinates \((x,y)\) induced by any chart of \(\mN\), has the form
\[
y^i\frac{\partial}{\partial x^i}-2G^i(x,y)\frac{\partial}{\partial y^i},
\qquad G^i(x,sy)=s^2G^i(x,y)\quad(s>0);
\]
see \cite[Definitions~4.1 and~5.3]{BD}. The functions \(G^i\) are called the \emph{coefficients} of \(\spr^\circ\).
\end{definition}

\begin{proposition}[Comparison of the Two Notions]\label[proposition]{prop:finite-sprays}
The following hold.
\begin{statements}[alpha]
\item\label{prop:finite-sprays:a} Let \(\spr\) be a spray on \(\mN\) in the sense of \cref{sec:sprays}, with associated symmetric bilinear map \(\B\). Then the restriction of \(\spr\) to \(\Tg\mN\setminus0\) is a spray on the slashed tangent bundle, with coefficients \(G^i(x,y)=-\tfrac12\B^i(x;y,y)\).
\item\label{prop:finite-sprays:b} Let \(\spr^\circ\) be a spray on the slashed tangent bundle with coefficients \(G^i\). The following are equivalent:
\begin{enumerate}[label=\textup{(\roman*)}, ref=\textup{(\roman*)}, leftmargin=2.2em]
	\item\label{prop:finite-sprays:b:i} \(\spr^\circ\) extends to a vector field of class \(\clC^2\) on \(\Tg\mN\);
	\item\label{prop:finite-sprays:b:ii} in the coordinates induced by any chart of \(\mN\), there are smooth functions \(G^i_{jk}=G^i_{kj}\) of \(x\) such that \(G^i(x,y)=\tfrac12G^i_{jk}(x)y^jy^k\);
	\item\label{prop:finite-sprays:b:iii} \(\spr^\circ\) is the restriction of a spray on \(\mN\) in the sense of \cref{sec:sprays}.
\end{enumerate}
In this case, the extension in \itemref{prop:finite-sprays:b:i} is unique. It is smooth on all of \(\Tg\mN\), including the zero section, and it is the spray in \itemref{prop:finite-sprays:b:iii}.
\end{statements}
Consequently, restriction to \(\Tg\mN\setminus0\) is a bijection from the set of sprays on \(\mN\) in the sense of \cref{sec:sprays} onto the set of sprays on the slashed tangent bundle that extend to a vector field of class \(\clC^2\) on \(\Tg\mN\).
\end{proposition}
\begin{proof}
We begin with \itemref{prop:finite-sprays:a}. In a chart, \(\spr\) has the local representative \((x,y)\mapsto(x,y;\,y,\,\B(x;y,y))\), that is,
\[
\spr=y^i\frac{\partial}{\partial x^i}+\B^i(x;y,y)\frac{\partial}{\partial y^i}.
\]
Since \(\B(x;\cdot,\cdot)\) is bilinear, \(\B^i(x;sy,sy)=s^2\B^i(x;y,y)\). This proves \itemref{prop:finite-sprays:a}.

We now prove \itemref{prop:finite-sprays:b}. Since \(\mN\) has positive dimension, \(\Tg\mN\setminus0\) is dense in \(\Tg\mN\). Hence a continuous vector field on \(\Tg\mN\) is determined by its restriction to \(\Tg\mN\setminus0\), and extensions are unique.

First, we show that \itemref{prop:finite-sprays:b:i} implies \itemref{prop:finite-sprays:b:ii}. In the coordinates \((x,y)\), the components of the extension are \(y^i\) and functions of class \(\clC^2\) that extend \(-2G^i\) across the zero section \(y=0\). We denote the extensions of the functions \(G^i\) by the same letters. Differentiating the homogeneity relation twice in \(y\) and dividing by \(s^2\) gives
\[
\frac{\partial^2G^i}{\partial y^j\partial y^k}(x,sy)
=\frac{\partial^2G^i}{\partial y^j\partial y^k}(x,y)\qquad(s>0,\ y\ne0).
\]
These derivatives are continuous at \(y=0\). Letting \(s\to0\), we see that they do not depend on \(y\):
\[
\frac{\partial^2G^i}{\partial y^j\partial y^k}(x,y)
=\frac{\partial^2G^i}{\partial y^j\partial y^k}(x,0)=:G^i_{jk}(x)
\qquad\text{for all } y.
\]
Similarly, letting \(s\to0\) in \(G^i(x,sy)=s^2G^i(x,y)\) and in its first derivative \((\partial G^i/\partial y^j)(x,sy)=s\,(\partial G^i/\partial y^j)(x,y)\) gives \(G^i(x,0)=0\) and \((\partial G^i/\partial y^j)(x,0)=0\). By Taylor's formula in \(y\),
\[
G^i(x,y)=\tfrac12\,G^i_{jk}(x)\,y^jy^k
\qquad\text{for all } y.
\]
The functions \(G^i_{jk}\) are symmetric in \(j,k\). They are also smooth: for a fixed \(y_0\ne0\) we have \(G^i_{jk}(x)=(\partial^2G^i/\partial y^j\partial y^k)(x,y_0)\), and \(G^i\) is smooth outside the zero section. This proves \itemref{prop:finite-sprays:b:ii}.

Next, we show that \itemref{prop:finite-sprays:b:ii} implies \itemref{prop:finite-sprays:b:iii}. In each chart, put
\[
\B^i(x;v,w):=-G^i_{jk}(x)\,v^jw^k .
\]
This map is jointly smooth, and it is symmetric and bilinear in \((v,w)\). Since \(\B^i(x;y,y)=-2G^i(x,y)\) for \(y\ne0\), the map
\[
(x,y)\longmapsto\bigl(x,y;\,y,\,\B(x;y,y)\bigr)
\]
is a smooth extension of \(\spr^\circ\) to the domain of the chart of \(\Tg\mN\), including the points with \(y=0\). The extensions obtained in two charts coincide outside the zero section, and hence, by density and continuity, on the whole overlap. They therefore define a smooth vector field \(\spr\) on \(\Tg\mN\) whose local representatives are those of a spray in \cref{sec:sprays}. In particular, \cref{SP1} holds for all \(s\in\R\), because \(\B(x;sv,sv)=s^2\B(x;v,v)\) for all \(s\in\R\). Thus \(\spr\) is a spray in the sense of \cref{sec:sprays} whose restriction to \(\Tg\mN\setminus0\) is \(\spr^\circ\).

Finally, \itemref{prop:finite-sprays:b:iii} implies \itemref{prop:finite-sprays:b:i}, because a spray in the sense of \cref{sec:sprays} is a smooth vector field on \(\Tg\mN\). By uniqueness, the extension in \itemref{prop:finite-sprays:b:i} is this spray, so it is smooth. This proves \itemref{prop:finite-sprays:b}. The last assertion follows from \itemref{prop:finite-sprays:a}, \itemref{prop:finite-sprays:b}, and the uniqueness of extensions.
\end{proof}

\begin{remark}\label[remark]{rem:affine-sprays}
The sprays in \cref{prop:finite-sprays:b} are also called \emph{affine sprays} \cite{BD,Szi09}, and they correspond to torsion-free linear connections on \(\mN\) \cite{APS60}. The spray of a general Finsler metric is not of this type.

The class \(\clC^2\) in \cref{prop:finite-sprays:b} cannot be replaced by \(\clC^1\). For example, let \(\mN=\R^n\) with \(n\ge1\), and let \(\lvert\cdot\rvert\) be the Euclidean norm. The functions \(G^i(x,y)=\lvert y\rvert y^i\) are the coefficients of a spray on \(\Tg\R^n\setminus0\) and extend by \(0\) to functions of class \(\clC^1\) on \(\Tg\R^n\). They are not quadratic forms in \(y\), because \(G^i(x,-y)=-G^i(x,y)\) and \(G^i\ne0\).
\end{remark}

\section{The pointwise spray on a mapping space}\label{sec:pointwise}

In this section, \(\mX\) is as in \cref{sec:mapfacts}, \(\mN\) is a finite-dimensional manifold, and \(\spr\) is a smooth spray on \(\mN\) in the sense of \cref{sec:sprays}; \cref{sec:finite-sprays} compares this notion with the one that is usual in finite dimensions. The identifications of \cref{sec:mapfacts} turn \(\Tg\Mp\) and \(\Tg\Tg\Mp\) into mapping spaces, on which the pushforward \(\spr_*\) defines a spray \(\Sh\) on \(\Mp=\clC^\infty(\mX,\mN)\). We establish smoothness and the local formula in \cref{I:lem:spray,I:lem:local}, identify the connection map in \cref{I:prop:connection}, and prove the evaluation characterization in \cref{I:prop:main}. The proofs are pointwise and use only \Cref{fact:charts,fact:tangent,fact:push,fact:superposition,fact:evaluation} of \cref{sec:mapfacts}.

\begin{remark}[Values in the Zero Section]\label[remark]{rem:zero-section}
We need \(\spr\) on all of \(\Tg\mN\), and not only on \(\Tg\mN\setminus0\), because a map
\(\zs\in\clC^\infty(\mX,\Tg\mN)\) may take values in the zero section, and then
\(\spr\circ\zs\) is defined only if \(\spr\) is defined there. By \cref{prop:finite-sprays}, the results below apply to every spray on the slashed tangent bundle that extends to a vector field of class \(\clC^2\) on \(\Tg\mN\).
\end{remark}

Fix a local
addition \((U,\Sigma)\) on \(\mN\) (it is used only to describe charts; it need not be related to \(\spr\)).
Put
\[
\Mp:=\Mp_\mN=\clC^\infty(\mX,\mN),\qquad \Mp_1:=\Mp_{\Tg \mN}=\clC^\infty(\mX,\Tg \mN),\qquad \Mp_2:=\Mp_{\Tg\Tg \mN}=\clC^\infty(\mX,\Tg\Tg \mN),
\]
and \(\eulZ:=\eulK_{\Tg \mN}\circ\Tg\eulK_\mN\colon\Tg\Tg\Mp\to\Mp_2\). By \Cref{fact:tangent}, \(\eulK_\mN\colon\Tg\Mp\to\Mp_1\) and \(\eulZ\) are diffeomorphisms. Define
\begin{equation}\label{I:eq:defS}
\Sh:=\eulZ^{-1}\circ \spr_*\circ\eulK_\mN\colon\Tg\Mp\to\Tg\Tg\Mp,
\end{equation}
where \(\spr_*\colon\Mp_1\to\Mp_2\), \(\zs\mapsto \spr\circ\zs\). In words: under the identifications
\(\Tg\Mp=\clC^\infty(\mX,\Tg \mN)\) and \(\Tg\Tg\Mp=\clC^\infty(\mX,\Tg\Tg \mN)\) the spray \(\Sh\) is \(\zs\mapsto \spr\circ\zs\). For \(u\in U\) with \(y=\Pi_\mN(u)\) let
\[
\beta(u):=\B^{\spr}_{\psi_y}(u)\in\Bilsym(\Tg_y\mN\times\Tg_y\mN;\Tg_y\mN)
\]
be the local representative at \(u\in U_y\) of the symmetric bilinear map of \(\spr\) in the chart
\(\psi_y=\Sigma_y^{-1}\) of \cref{I:lem:fibre}. For \(f\in\Mp\), \(\tau\in O_f\), and \(\sigma,\rho\in \spF_f\) set
\begin{equation}\label{I:eq:Bf}
\B_f(\tau;\sigma,\rho)(x):=\beta\bigl(\tau(x)\bigr)\bigl(\sigma(x),\rho(x)\bigr)\in\Tg_{f(x)}\mN,\qquad x\in \mX.
\end{equation}
This is well defined because \(\Pi_\mN(\tau(x))=f(x)\).
\begin{lemma}[Identification of the Double Tangent Bundle]\label[lemma]{I:lem:Z}
The map \(\eulZ\) satisfies
\begin{align}
	&\eulK_\mN\circ\Tg\Pi_\Mp=(\Tg\Pi_\mN)_*\circ\eulZ,
	\label{I:eq:Th1}\\
	&\eulK_\mN\circ\Pi_{\Tg\Mp}=(\Pi_{\Tg \mN})_*\circ\eulZ,
	\label{I:eq:Th2}\\
	&\eulZ\circ\Tg\symsfup{L}^\Mp_s=(\Tg\symsfup{L}^\mN_s)_*\circ\eulZ,
	\label{I:eq:Th3}\\
	&\eulZ(sw)=s\,\eulZ(w)\quad
	\text{pointwise, for }w\in\Tg(\Tg\Mp),
	\label{I:eq:Th4}\\
	&\Tg(\Tg\ev_x)=\ev_x^{\Tg\Tg \mN}\circ\eulZ.
	\label{I:eq:Th5}
\end{align}
\end{lemma}
\begin{proof}
\noindent
\cref{I:eq:Th1}\enspace
By \cref{I:lem:nat:ii}, \(\Pi_\Mp=(\Pi_\mN)_*\circ\eulK_\mN\), so
\(\Tg\Pi_\Mp=\Tg((\Pi_\mN)_*)\circ\Tg\eulK_\mN\). Applying
\cref{I:lem:nat:i} with \(h=\Pi_\mN\colon\Tg \mN\to \mN\) yields
\[
\eulK_\mN\circ\Tg((\Pi_\mN)_*)=(\Tg\Pi_\mN)_*\circ\eulK_{\Tg \mN}.
\]
Consequently,
\[
\eulK_\mN\circ\Tg\Pi_\Mp
=(\Tg\Pi_\mN)_*\circ\eulK_{\Tg \mN}\circ\Tg\eulK_\mN
=(\Tg\Pi_\mN)_*\circ\eulZ .
\]

\medskip\noindent
\cref{I:eq:Th2}\enspace
Since \(\eulK_\mN\) is a diffeomorphism,
\(\eulK_\mN\circ\Pi_{\Tg\Mp}=\Pi_{\Mp_1}\circ\Tg\eulK_\mN\).
Moreover, \cref{I:lem:nat:ii} with \(\mP=\Tg \mN\) gives
\(\Pi_{\Mp_1}=(\Pi_{\Tg \mN})_*\circ\eulK_{\Tg \mN}\), which proves the
identity.

\medskip\noindent
\cref{I:eq:Th3}\enspace
By \cref{I:lem:nat:iii}, \(\eulK_\mN\circ \symsfup{L}^\Mp_s=(\symsfup{L}^\mN_s)_*\circ\eulK_\mN\).
Taking tangents gives
\[
\Tg\eulK_\mN\circ\Tg \symsfup{L}^\Mp_s=\Tg((\symsfup{L}^\mN_s)_*)\circ\Tg\eulK_\mN .
\]
Next, \cref{I:lem:nat:i} with \(h=\symsfup{L}^\mN_s\) on \(\mP=\mQ=\Tg \mN\) gives
\[
\eulK_{\Tg \mN}\circ\Tg((\symsfup{L}^\mN_s)_*)=(\Tg \symsfup{L}^\mN_s)_*\circ\eulK_{\Tg \mN},
\]
and composition yields the identity.

\medskip\noindent
\cref{I:eq:Th4}\enspace
The map \(\Tg\eulK_\mN\) is linear on tangent spaces, and \(\eulK_{\Tg \mN}\)
is pointwise linear by \Cref{fact:tangent}.

\medskip\noindent
\cref{I:eq:Th5}\enspace
By \cref{I:lem:nat:iv},
\[
\Tg\ev_x=\ev_x^{\Tg \mN}\circ\eulK_\mN,
\qquad
\Tg(\ev_x^{\Tg \mN})=\ev_x^{\Tg\Tg \mN}\circ\eulK_{\Tg \mN}.
\]
Hence
\[
\Tg(\Tg\ev_x)=\Tg(\ev_x^{\Tg \mN})\circ\Tg\eulK_\mN=\ev_x^{\Tg\Tg \mN}\circ\eulZ .
\qedhere
\]
\end{proof}

\begin{lemma}[Smoothness of the Pointwise Spray]\phantomsection
\label[lemma]{I:lem:spray}
The map \(\Sh\) in \cref{I:eq:defS} is a smooth spray on \(\Mp\). It does not depend on the local addition \((U,\Sigma)\).
\end{lemma}
\begin{proof}
\emph{Smoothness and independence of the local addition.} The map \(\spr_*\) is smooth by \Cref{fact:push} (with \(\mP=\Tg \mN\), \(\mQ=\Tg\Tg \mN\)), and \(\eulK_\mN\), \(\eulZ\) are diffeomorphisms
by \Cref{fact:tangent}. Hence \(\Sh\) in \cref{I:eq:defS} is smooth. It is independent of \((U,\Sigma)\) because
\(\eulK_\mN\), \(\eulZ\), and \(\spr_*\) do not involve \(\Sigma\) and, by \Cref{fact:charts}, neither does the manifold structure of \(\Mp\).

We now verify the spray axioms. By \cref{I:eq:Th1} and the definition of \(\Sh\),
\[
\eulK_\mN\circ\Tg\Pi_\Mp\circ\Sh=(\Tg\Pi_\mN)_*\circ\eulZ\circ\Sh=(\Tg\Pi_\mN)_*\circ \spr_*\circ\eulK_\mN=(\Tg\Pi_\mN\circ \spr)_*\circ\eulK_\mN=\eulK_\mN,
\]
because \(\Tg\Pi_\mN\circ \spr=\id_{\Tg \mN}\). Since \(\eulK_\mN\) is injective, \(\Tg\Pi_\Mp\circ\Sh=\id_{\Tg\Mp}\). This proves the second-order condition. By \cref{I:eq:Th2},
\[
\eulK_\mN\circ\Pi_{\Tg\Mp}\circ\Sh
=(\Pi_{\Tg \mN})_*\circ\eulZ\circ\Sh
=(\Pi_{\Tg \mN}\circ \spr)_*\circ\eulK_\mN
=\eulK_\mN ,
\]
so \(\Pi_{\Tg\Mp}\circ\Sh=\id_{\Tg\Mp}\). This proves the symmetry condition. Let \(v\in\Tg\Mp\), \(s\in\R\), \(\zs:=\eulK_\mN(v)\). Then \(\eulK_\mN(sv)=s\zs\) and
\begin{align*}
	\eulZ(\Sh(sv))&=\spr\circ(s\zs)=\bigl(x\mapsto \Tg \symsfup{L}^\mN_s\bigl(s\,\spr(\zs(x))\bigr)\bigr)\quad\text{by \cref{SP1} for }\spr\\
	&=(\Tg \symsfup{L}^\mN_s)_*\bigl(s\,\eulZ(\Sh(v))\bigr)=(\Tg \symsfup{L}^\mN_s)_*\bigl(\eulZ(s\Sh(v))\bigr)
	=\eulZ\bigl(\Tg \symsfup{L}^\Mp_s(s\Sh(v))\bigr),
\end{align*}
using \cref{I:eq:Th4} and \cref{I:eq:Th3}. Since \(\eulZ\) is injective, \(\Sh(sv)=\Tg \symsfup{L}^\Mp_s(s\Sh(v))\). This proves homogeneity.
\end{proof}

\needspace{3\baselineskip}
\begin{lemma}[Local Form of the Pointwise Spray]\phantomsection
\label[lemma]{I:lem:local}
The map \(\B_f\colon O_f\times \spF_f\times \spF_f\to \spF_f\) of \cref{I:eq:Bf} is smooth and symmetric bilinear in \((\sigma,\rho)\), and the local representative of \(\Sh\) in the chart \(\phi_f^{-1}\) is
\[
\Sh_f(\tau,\sigma)=\bigl(\tau,\sigma;\ \sigma,\ \B_f(\tau;\sigma,\sigma)\bigr).
\]

\medskip\noindent Thus \(\B_f\) is the symmetric bilinear map associated with \(\Sh\) in this chart, and
\[
\B_f(\tau;\sigma,\rho)(x)=\B^{\spr}_{\psi_{f(x)}}\bigl(\tau(x);\sigma(x),\rho(x)\bigr).
\]
\end{lemma}
\begin{proof}
Fix \(f\in\Mp\) and write \(\phi=\phi_f\). Let
\(\aset{Y}:=U\times_\mN\Tg \mN=\{(a,b)\in U\times\Tg \mN:\Pi_\mN(a)=\Pi_\mN(b)\}\),
a smooth manifold (a vector bundle over \(U\)), and
\[
G\colon\aset{Y}\to\Tg \mN,\qquad G(a,b):=\tfrac{\dd}{\dd r}\big|_{r=0}\Sigma(a+rb)=\Tg_a\Sigma_y(b),\quad y=\Pi_\mN(a).
\]
The map \(G\) is smooth, since \(G(a,b)=\Tg\Sigma(\xi)\) for the tangent vector \(\xi\) of the curve \(r\mapsto a+rb\) at \(r=0\). For \((\tau,\sigma)\in O_f\times \spF_f\), \(\Tg\phi(\tau,\sigma)\) is represented by the curve
\(r\mapsto\Sigma\circ(\tau+r\sigma)\) in \(\Mp\); hence
\begin{equation}\label{I:eq:kappaTphi}
\eulK_\mN(\Tg\phi(\tau,\sigma))=\bigl(x\mapsto G(\tau(x),\sigma(x))\bigr).
\end{equation}
 A tangent vector to \(O_f\times \spF_f\) at \((\tau,\sigma)\) is
\(\zeta=(\tau,\sigma;\dot\tau,\dot\sigma)\), represented by the line \(c(r)=(\tau+r\dot\tau,\sigma+r\dot\sigma)\). Then
\(\Tg(\Tg\phi)\zeta\) is represented by \(r\mapsto\Tg\phi(c(r))\); applying \(\Tg\eulK_\mN\) and \(\eulK_{\Tg \mN}\) and using
\cref{I:eq:kappaTphi},
\begin{equation}\label{I:eq:XiTTphi}
\eulZ\bigl(\Tg(\Tg\phi)\zeta\bigr)(x)=\frac{\dd}{\dd r}\Big|_{r=0}G\bigl(\tau(x)+r\dot\tau(x),\ \sigma(x)+r\dot\sigma(x)\bigr)=:\ \Tg G_{(\tau(x),\sigma(x))}\bigl(\dot\tau(x),\dot\sigma(x)\bigr).
\end{equation}
This is the derivative of \(G\) at \((a,b)=(\tau(x),\sigma(x))\) in the direction \((u,w)=(\dot\tau(x),\dot\sigma(x))\in\Tg_y\mN\times\Tg_y\mN\), \(y=f(x)\), which is tangent to the fibre \(U_y\times\Tg_y\mN\) of \(\aset{Y}\to\mN\).
 By definition of \(\Sh\) and \cref{I:eq:kappaTphi},
\begin{equation}\label{I:eq:XiS}
\eulZ\bigl(\Sh(\Tg\phi(\tau,\sigma))\bigr)(x)=\spr\bigl(G(\tau(x),\sigma(x))\bigr).
\end{equation}
Since \(\Tg\phi\) and \(\Tg(\Tg\phi)\) are diffeomorphisms onto open sets, the local representative
\(\Sh_f:=\Tg(\Tg\phi)^{-1}\circ\Sh\circ\Tg\phi\) exists; write \(\Sh_f(\tau,\sigma)=(\tau,\sigma;\,\spr_1(\tau,\sigma),\spr_2(\tau,\sigma))\)
with \(\spr_1,\spr_2\colon O_f\times \spF_f\to \spF_f\). Comparing \cref{I:eq:XiTTphi} (with \((\dot\tau,\dot\sigma)=(\spr_1,\spr_2)\)) and
\cref{I:eq:XiS}, we get for every \(x\in \mX\)
\begin{equation}\label{I:eq:star}
\Tg G_{(a,b)}\bigl(\spr_1(\tau,\sigma)(x),\,\spr_2(\tau,\sigma)(x)\bigr)=\spr\bigl(G(a,b)\bigr),\qquad a=\tau(x),\ b=\sigma(x).
\end{equation}
 Fix \(x\), put \(y=f(x)\), and choose a chart \((W,\chi)\) of \(\mN\) with values
in \(\R^n\), \(n=\dim\mN\), around \(z=\Sigma(a)\). Let \(\Lambda:=\chi\circ\Sigma_y\) near \(a\), a smooth map from an open subset of \(\Tg_y\mN\) to
\(\R^n\); \(\Lambda'(a)\colon\Tg_y\mN\to\R^n\) is invertible by \Cref{I:lem:fibre}. In the chart \(\Tg\chi\),
\(G(a',b')=(\Lambda(a'),\Lambda'(a')b')\), so for such a direction \((u,w)\),
\[
\Tg G_{(a,b)}(u,w)=\bigl(\Lambda(a),\Lambda'(a)b;\ \Lambda'(a)u,\ \Lambda''(a)(u,b)+\Lambda'(a)w\bigr).
\]
By the local form of a spray,
\[
\spr(G(a,b))=\bigl(\Lambda(a),\Lambda'(a)b;\ \Lambda'(a)b,\ \B^\spr_\chi(\Lambda(a);\Lambda'(a)b,\Lambda'(a)b)\bigr).
\]
Equation \cref{I:eq:star} therefore reads
\[
\Lambda'(a)u=\Lambda'(a)b,\qquad \Lambda''(a)(u,b)+\Lambda'(a)w=\B^\spr_\chi\bigl(\Lambda(a);\Lambda'(a)b,\Lambda'(a)b\bigr),
\]
with \((u,w)=(\spr_1(\tau,\sigma)(x),\spr_2(\tau,\sigma)(x))\). The first equation gives \(u=b\). The second then gives
\[
w=\Lambda'(a)^{-1}\Bigl[\B^\spr_\chi\bigl(\Lambda(a);\Lambda'(a)b,\Lambda'(a)b\bigr)-\Lambda''(a)(b,b)\Bigr]=\B^\spr_{\psi_y}(a;b,b),
\]
where the last equality is \cref{I:eq:Btrans} applied to the change of charts \(\omega=\chi\circ\psi_y^{-1}=\Lambda\) from \(\psi_y\) to \(\chi\).
Hence \(\spr_1(\tau,\sigma)=\sigma\) and \(\spr_2(\tau,\sigma)(x)=\beta(\tau(x))(\sigma(x),\sigma(x))=\B_f(\tau;\sigma,\sigma)(x)\),
which is the claimed local form. Since \(\B_f(\tau;\cdot,\cdot)\) is symmetric bilinear and \(\spr_2(\tau,\cdot)\) is its quadratic form,
\(\B_f\) is the symmetric bilinear map associated with \(\Sh\) \cite[(2.2)]{E}.

Now smoothness of \(\B_f\) follows directly from \Cref{I:lem:spray}. The local representative \(\Sh_f\) of \(\Sh\) is smooth, so \(Q_f(\tau,\sigma):=\B_f(\tau;\sigma,\sigma)\) is smooth on \(O_f\times\spF_f\). Polarization gives
\[
\B_f(\tau;\sigma,\rho)
=\tfrac14\bigl(Q_f(\tau,\sigma+\rho)-Q_f(\tau,\sigma-\rho)\bigr),
\]
and hence \(\B_f\) is smooth.
\end{proof}

\begin{proposition}[Connection Map]\label[proposition]{I:prop:connection}
The connection map \(\cK_\Mp\) of \(\Sh\) is
\(\cK_\Mp=\eulK_\mN^{-1}\circ(\cK_\mN)_*\circ\eulZ\), where \(\cK_\mN\) is the connection map of \(\spr\); its
local representative is \(\cK_{\Mp,f}(\tau,\sigma;\rho,\eta)=(\tau,\ \eta-\B_f(\tau;\sigma,\rho))\).

\medskip\noindent Consequently, for vector fields \(X_0,Y_0\) on \(\mN\) and the vector fields \(X_0^\Mp(f):=\eulK_\mN^{-1}(X_0\circ f)\),
\(Y_0^\Mp(f):=\eulK_\mN^{-1}(Y_0\circ f)\) on \(\Mp\),
\[
\nabla^\Mp_{X_0^\Mp}Y_0^\Mp=(\nabla^\mN_{X_0}Y_0)^\Mp .
\]
\end{proposition}
\begin{proof}
The right-hand side \(R:=\eulK_\mN^{-1}\circ(\cK_\mN)_*\circ\eulZ\colon\Tg\Tg\Mp\to\Tg\Mp\) is smooth by \Cref{fact:push}. Let \((\tau,\sigma;\rho,\eta)\in(O_f\times \spF_f)\times(\spF_f\times \spF_f)\),
\(x\in \mX\), \(a=\tau(x)\), \(b=\sigma(x)\). By \cref{I:eq:XiTTphi}, in the chart \(\chi\) used in the proof of \cref{I:lem:local},
\[
\eulZ\bigl(\Tg(\Tg\phi)(\tau,\sigma;\rho,\eta)\bigr)(x)=\bigl(\Lambda(a),\Lambda'(a)b;\ \Lambda'(a)\rho(x),\ \Lambda''(a)(\rho(x),b)+\Lambda'(a)\eta(x)\bigr),
\]
and applying \(\cK_\mN\) (local form \((z,v;u,w)\mapsto(z,w-\B^\spr_\chi(z;v,u))\)) gives
\[
\begin{aligned}[t]
&\bigl(\Lambda(a),\ \Lambda''(a)(\rho(x),b)+\Lambda'(a)\eta(x)-\B^\spr_\chi(\Lambda(a);\Lambda'(a)b,\Lambda'(a)\rho(x))\bigr)\\
&\qquad=\bigl(\Lambda(a),\ \Lambda'(a)[\eta(x)-\beta(a)(b,\rho(x))]\bigr),
\end{aligned}
\]
by the pointwise computation in \cref{I:lem:local} and the symmetry of \(\Lambda''(a)\). On the other hand, \cref{I:eq:kappaTphi} in the same chart gives
\begin{align*}
\eulK_\mN\bigl(\Tg\phi(\tau,\eta-\B_f(\tau;\sigma,\rho))\bigr)(x)
&=G\bigl(a,\eta(x)-\beta(a)(b,\rho(x))\bigr)\\
&=\bigl(\Lambda(a),\Lambda'(a)[\eta(x)-\beta(a)(b,\rho(x))]\bigr).
\end{align*}
Consequently,
\[
R\circ\Tg(\Tg\phi)=\Tg\phi\circ\cK_{\Mp,f},
\qquad
\cK_{\Mp,f}(\tau,\sigma;\rho,\eta)=\bigl(\tau,\eta-\B_f(\tau;\sigma,\rho)\bigr).
\]
Thus \(R\) has the local representatives that characterize the connection map of \(\Sh\) (\cref{sec:sprays}, with \(\B_\varphi\) replaced by \(\B_f\) from \cref{I:lem:local}). This formula for \(\cK_{\Mp,f}\) also shows that \(\Pi_\Mp\circ R=\Pi_\Mp\circ\Pi_{\Tg\Mp}\), so \(R\) covers \(\Pi_\Mp\), and that \(R\) is linear on each fibre of \(\Tg\Tg\Mp\to\Tg\Mp\). Since a bundle morphism is determined by its local representatives, \(\cK_\Mp=R\).

For the covariant derivative, let \(X_0,Y_0\) be vector fields on \(\mN\) and \(X_0^\Mp,Y_0^\Mp\) as in the statement; these are smooth sections of \(\Pi_\Mp\) by \Cref{fact:push}, and
\(\eulK_\mN\circ Y_0^\Mp=(Y_0)_*\). By \Cref{I:lem:nat:i} with \(h=Y_0\colon\mN\to\Tg \mN\),
\(\eulZ\circ\Tg(Y_0^\Mp)=\eulK_{\Tg \mN}\circ\Tg((Y_0)_*)=(\Tg Y_0)_*\circ\eulK_\mN\), so \(\eulZ\bigl(\Tg(Y_0^\Mp)(X_0^\Mp(f))\bigr)=\Tg Y_0\circ X_0\circ f\). Therefore
\begin{align*}
\nabla^\Mp_{X_0^\Mp}Y_0^\Mp(f)
&=\cK_\Mp\bigl(\Tg(Y_0^\Mp)(X_0^\Mp(f))\bigr)\\
&=\eulK_\mN^{-1}\bigl(\cK_\mN\circ\Tg Y_0\circ X_0\circ f\bigr)\\
&=\eulK_\mN^{-1}\bigl((\nabla^\mN_{X_0}Y_0)\circ f\bigr)
=(\nabla^\mN_{X_0}Y_0)^\Mp(f).\qedhere
\end{align*}
\end{proof}

\begin{theorem}[Evaluation Characterization]\label[theorem]{I:prop:main}
	For every \(x\in\mX\), the evaluation map \(\ev_x\colon\Mp\to\mN\) is a
	surjective split submersion  and a spray
	morphism, that is,
	\[
	\Tg(\Tg\ev_x)\circ\Sh=\spr\circ\Tg\ev_x .
	\]
	Moreover, \(\Sh\) is the only map \(\Sh'\colon\Tg\Mp\to\Tg\Tg\Mp\) such that
	\(\Tg(\Tg\ev_x)\circ\Sh'=\spr\circ\Tg\ev_x\) for all \(x\in\mX\).
\end{theorem}
\begin{proof}
	By \cref{I:eq:Th5}, \Cref{I:lem:nat:iv}, and the definition of \(\Sh\),
	\[
	\Tg(\Tg\ev_x)\circ\Sh
	=\ev_x^{\Tg\Tg\mN}\circ\eulZ\circ\Sh
	=\ev_x^{\Tg\Tg\mN}\circ\spr_*\circ\eulK_\mN
	=\spr\circ\ev_x^{\Tg\mN}\circ\eulK_\mN
	=\spr\circ\Tg\ev_x .
	\]
	Hence \(\ev_x\) is a spray morphism.
	
	We now prove uniqueness. Suppose that
	\(\Tg(\Tg\ev_x)\circ\Sh'=\spr\circ\Tg\ev_x\) for all \(x\in\mX\), and let
	\(v\in\Tg\Mp\). Repeating the computation above with \(\Sh'\) in place of
	\(\Sh\), we obtain
	\[
	\eulZ(\Sh'(v))(x)=\spr(\eulK_\mN(v)(x))=\eulZ(\Sh(v))(x)
	\qquad\text{for all } x\in\mX .
	\]
	Therefore \(\eulZ(\Sh'(v))=\eulZ(\Sh(v))\). Since \(\eulZ\) is injective,
	\(\Sh'(v)=\Sh(v)\), and as \(v\) is arbitrary, \(\Sh'=\Sh\).
	
	It remains to show that \(\ev_x\) is a surjective split submersion. This is
	\cite[Exercise~2.3.3(a)]{Sch}; we include the argument for our charts.
	The map \(\ev_x\) is surjective, since every point of \(\mN\) is the value at
	\(x\) of a constant map. Next, take a chart \(\phi_f^{-1}\) of \(\Mp\) and the
	chart \(\psi_y\) of \(\mN\), where \(y=f(x)\). For \(\tau\in O_f\) we have
	\(\Sigma(\tau(x))=\Sigma_y(\tau(x))\in\mP_y\), and hence
	\(\psi_y(\ev_x(\phi_f(\tau)))=\tau(x)\). Consequently, the local representative
	of \(\ev_x\) is \(e_x|_{O_f}\), the restriction to the chart domain of the
	continuous linear map
	\[
	e_x\colon\spF_f\to\Tg_y\mN,\qquad \tau\mapsto\tau(x).
	\]
	We next show that \(e_x\) is onto and that its kernel is complemented. Let
	\(v\in\Tg_y\mN\), let \(\tilde v\) be the local section of \(f^*\Tg\mN\)
	obtained from a local frame near \(x\) with \(\tilde v(x)=v\), and let
	\(\lambda\in\clC^\infty(\mX)\) be a bump function with \(\lambda(x)=1\)
	supported in the domain of the frame. Then
	\[
	\iota_x(v):=\lambda\cdot\tilde v
	\]
	defines a continuous linear right inverse
	\(\iota_x\colon\Tg_y\mN\to\spF_f\) of \(e_x\); in particular, \(e_x\) is onto.
	The map \(\iota_x\) takes values in \(\spF_f\), but not necessarily in
	\(O_f\). It follows that \(\spF_f=\ker e_x\oplus\iota_x(\Tg_y\mN)\), so after
	restriction to \(O_f\) the local representative of \(\ev_x\) has complemented
	kernel. Under the linear isomorphism
	\[
	\spF_f\to\Tg_y\mN\times\ker e_x,\qquad
	\tau\mapsto\bigl(e_x(\tau),\,\tau-\iota_x(e_x(\tau))\bigr),
	\]
	the map \(e_x\) becomes the projection \(\pr_1\). Hence \(\ev_x\) is a split
	submersion.
\end{proof}
\begin{remark}\phantomsection
\label[remark]{I:rem:prior}
For a strong Riemannian manifold \((\mM,g)\) with geodesic spray \(\spr\) (called metric spray in \cite{Sch}) and connection map \(\cK\), it is shown in \cite[5.2--5.7, Remark~5.9(b)]{Sch} (for \(\mX=\Sph^1\), and for every compact \(\mX\) by the remark cited) that \(\spr_*\) is a spray on \(\clC^\infty(\mX,\mM)\), that \(\cK_*\) is its connection map, and that the associated covariant derivative is \(\nabla_XY=\cK_*\circ\Tg Y\circ X\), with the pointwise formula
\[
\nabla_{c'}\alpha(\cdot)(x)=\nabla^g_{\partial_tc^\wedge(\cdot,x)}\alpha^\wedge(\cdot,x)
\]
for a vector field \(\alpha\) along a curve \(t\mapsto c(t)\) \cite[(5.5)]{Sch}. On the diffeomorphism group \(\Diff(\mX)\), the spray and the exponential map of the \(\clL^2\) metric were already computed by Ebin and Marsden \cite[Section~9]{EM70}, as reviewed by Bruveris \cite[Section~1.4]{Bru18}. The version for arbitrary sprays is posed as an exercise by Schmeding \cite[Exercise~5.1.1]{Sch}; the same pointwise proof covers any spray and any compact domain.

For the \(\clL^2\) metric on the maps from a compact orientable manifold without boundary, with a volume form, to a finite-dimensional Riemannian manifold, \cite[Lemma~2.1, Lemma~3.1, Proposition~3.4, Proposition~3.5, Proposition~4.2]{Bru18} gives the pointwise connection map, geodesic spray, exponential map, and curvature, and their \(\Diff(\mX)\)-equivariance, and the identification with the geodesic spray of the metric is given in \cite[Theorem~4.1]{Bru18}; the construction is credited to \cite{Bru18} in \cite[introduction of Section~5.1, Remark~5.9(c)]{Sch}. Consequently, the smoothness of the spray in \cref{I:lem:spray} and the formula for the connection map in \cref{I:prop:connection} are not new for geodesic sprays of metrics; they are restated here in the notation of \cite{E}, with a proof that does not use the metric. 
\end{remark}

\begin{remark}\label[remark]{I:rem:notclaimed}
	The proofs of \cite[Lemma~3.1 and Theorem~3.2]{E} are carried out in charts, and
	consequently \cref{I:lem:spray,I:lem:local,I:prop:connection,I:prop:main} do
	not use partitions of unity. In \cite[Remark~3.3]{E}, such partitions appear
	only as a sufficient hypothesis for the correspondence between sprays and
	covariant derivatives. The connection map \(\cK_\Mp\) also induces, by
	\cite[Theorem~3.4]{E}, a vector bundle structure on the second-order tangent
	bundle of \cite{E}; whether it coincides with the pointwise vector bundle
	structure is not addressed here. For noncompact \(\mX\), one possible framework
	would replace \(\spF_f\) by spaces of sections with compact support.
\end{remark}

\section{Spray morphisms and their calculus}\label{sec:morph}

In this section we develop the calculus of the spray morphisms of \cref{I:def:morphism}.

\subsection{The \keepcase{Hessian} of a map}\label{II:sec:hess}
Let \((\mM,\spr)\) be a manifold with a spray, and let \(\cK\) be its connection map. The kernel of \(\cK\) on the fibre \(\Tg_v(\Tg \mM)\),
\[
\spH_v:=\ker\bigl(\cK|_{\Tg_v(\Tg \mM)}\bigr)=\{(x,v;u,\B(x;v,u))\},
\]
is a complement of the vertical subspace \(\{(x,v;0,w)\}\), and \(\Tg\Pi_\mM|_{\spH_v}\colon\spH_v\to\Tg_x\mM\) is an isomorphism. Its inverse is the \emph{horizontal lift}
\[
\hor_v\colon\Tg_x\mM\to\Tg_v(\Tg \mM),\qquad \hor_v(u)=(x,v;u,\B(x;v,u)),
\]
characterized intrinsically as the unique element of \(\ker \cK\) over \(v\) with \(\Tg\Pi_\mM\)-component \(u\). For a smooth map \(\pmor\) with local representative \(\bar \pmor=\varphi'\circ \pmor\circ\varphi^{-1}\) the chain rule gives
\begin{equation}\label{II:eq:TTp}
\Tg(\Tg \pmor)(x,v;u,w)=\bigl(\bar \pmor(x),\bar \pmor'(x)v;\ \bar \pmor'(x)u,\ \bar \pmor''(x)(u,v)+\bar \pmor'(x)w\bigr)
\end{equation}
(for a change of charts this is \cref{I:eq:TT}).

\begin{definition}[Hessian]\label[definition]{II:def:hess}
Let \((\mM,\spr)\), \((\mM',\spr')\) be manifolds with sprays and connection maps \(\cK,\cK'\), and let \(\pmor\colon\mM\to \mM'\) be smooth. For \(v,u\in\Tg_x\mM\) put
\[
\Hess(\pmor)(v,u):=\cK'\bigl(\Tg(\Tg \pmor)(\hor_v u)\bigr)\in\Tg_{\pmor(x)}\mM'.
\]
When the base point has to be shown, we write \(\Hess(\pmor)(x)(v,u)\). The Hessian is also called the \emph{second fundamental form} of \(\pmor\) and denoted \(\nabla\Tg\pmor\). The condition \(\Hess(\pmor)=0\) characterizes spray morphisms by \Cref{II:thm:crit}; maps with this property are also called \emph{affine} or \emph{totally geodesic}.
\end{definition}

\needspace{3\baselineskip}
\begin{lemma}[Local Form of the Hessian]\phantomsection
\label[lemma]{II:lem:hess}
In charts as above,
\begin{equation}\label{II:eq:Hess}
\Hess(\pmor)(v,u)=\bar \pmor''(x)(v,u)+\bar \pmor'(x)\B(x;v,u)-\B'\bigl(\bar \pmor(x);\bar \pmor'(x)v,\bar \pmor'(x)u\bigr).
\end{equation}
Hence \((x,v,u)\mapsto\Hess(\pmor)(v,u)\) is smooth and symmetric bilinear in \((v,u)\) on each \(\Tg_x\mM\times\Tg_x\mM\), so \(\Hess(\pmor)\) is a smooth symmetric bilinear field valued in \(\pmor^*\Tg \mM'\).
For \(\mM'=\R\) with \(\B'=0\) one recovers \(\Hess(f)(v,u)=f''(v,u)-\Df f\,(\Gamma(v,u))\), the usual Hessian.
\end{lemma}
\begin{proof}
By \cref{II:eq:TTp},
\[
\Tg(\Tg \pmor)(x,v;u,\B(x;v,u))
=\bigl(\bar \pmor(x),\bar \pmor'v;\ \bar \pmor'u,\ \bar \pmor''(u,v)+\bar \pmor'\B(x;v,u)\bigr).
\]
The connection map \(\cK'\) subtracts \(\B'(\bar \pmor;\bar \pmor'v,\bar \pmor'u)\) from the last entry, which proves \cref{II:eq:Hess}. Smoothness follows from this formula, and symmetry follows from the symmetry of \(\bar \pmor''\) and \(\B\). Since \(\cK,\cK',\Tg(\Tg \pmor)\), and \(\hor\) are defined without charts, \(\Hess(\pmor)\) is chart independent.
\end{proof}

\begin{theorem}[Criteria]\label[theorem]{II:thm:crit}
Let \(\pmor\colon\mM\to\mM'\) be a smooth map between manifolds with sprays \((\mM,\spr)\) and \((\mM',\spr')\). The following conditions are equivalent.
\begin{statements}[alpha]
\item\label{II:thm:crit:a} \(\Tg(\Tg \pmor)\circ \spr=\spr'\circ\Tg \pmor\).
\item\label{II:thm:crit:b} \(\Hess(\pmor)=0\).
\item\label{II:thm:crit:c} \(\cK'\circ\Tg(\Tg \pmor)=\Tg \pmor\circ \cK\) as maps \(\Tg\Tg \mM\to\Tg \mM'\).
\item\label{II:thm:crit:d} \(\Tg(\Tg \pmor)\) maps \(\spH_v\) into \(\spH'_{\Tg \pmor(v)}\) for every \(v\in\Tg \mM\).
\item\label{II:thm:crit:e} For all charts (equivalently, for an atlas of charts),
\[ \bar \pmor''(x)(v,w)+\bar \pmor'(x)\B(x;v,w)=\B'(\bar \pmor(x);\bar \pmor'(x)v,\bar \pmor'(x)w). \]
\end{statements}
\medskip\noindent If, moreover, the set of \(v\in\Tg \mM\) admitting a geodesic \(\gamma\) with \(\gamma'(0)=v\) is dense in \(\Tg \mM\), then \itemref{II:thm:crit:a}--\itemref{II:thm:crit:e} are equivalent to
\begin{statements}[alpha,start=6]
\item\label{II:thm:crit:f} \(\pmor\) maps parametrized geodesics to parametrized geodesics on the same interval: if \(\gamma\colon I\to\mM\) is a geodesic of \(\spr\), then \(\pmor\circ\gamma\colon I\to\mM'\) is a geodesic of \(\spr'\).
\end{statements}
Without the density hypothesis, \itemref{II:thm:crit:a}--\itemref{II:thm:crit:e} still imply \itemref{II:thm:crit:f}.
\end{theorem}
\begin{proof}
	By \cref{II:lem:hess}, the right-hand side of \cref{II:eq:Hess} vanishes
	identically if and only if the equation in \itemref{II:thm:crit:e} holds.
	This proves \itemref{II:thm:crit:b}\(\Leftrightarrow\)\itemref{II:thm:crit:e}. By \cref{II:eq:TTp}, the two sides of \itemref{II:thm:crit:a} at \((x,v)\) are
	respectively
	\[
	\bigl(\bar \pmor,\bar \pmor'v;\ \bar \pmor'v,\ \bar \pmor''(v,v)+\bar \pmor'\B(x;v,v)\bigr)
	\]
	and
	\[
	\bigl(\bar \pmor,\bar \pmor'v;\ \bar \pmor'v,\ \B'(\bar \pmor;\bar \pmor'v,\bar \pmor'v)\bigr).
	\]
	They agree for every \(v\) exactly when the quadratic forms associated with
	the two sides of \itemref{II:thm:crit:e} agree. By symmetry and polarization, this
	proves \itemref{II:thm:crit:a}\(\Leftrightarrow\)\itemref{II:thm:crit:e}.
	
	For \(z=(x,v;u,w)\), \cref{II:eq:TTp} and the local formula for the connection
	map give
	\begin{align*}
		\cK'\Tg(\Tg \pmor)z
		&=\bar \pmor''(u,v)+\bar \pmor'w-\B'(\bar \pmor;\bar \pmor'v,\bar \pmor'u),\\
		\Tg \pmor\,\cK z
		&=\bar \pmor'\bigl(w-\B(x;v,u)\bigr).
	\end{align*}
	The terms involving \(w\) cancel, so equality for all \((v,u,w)\) is equivalent
	to \itemref{II:thm:crit:e}. This proves
	\itemref{II:thm:crit:c}\(\Leftrightarrow\)\itemref{II:thm:crit:e}.
	
	By definition,
	\[
	\cK'\circ\Tg(\Tg \pmor)\circ\hor_v=\Hess(\pmor)(v,\cdot),
	\qquad
	\spH'_{\Tg \pmor(v)}=\ker\bigl(\cK'|_{\Tg_{\Tg\pmor(v)}(\Tg\mM')}\bigr) .
	\]
	Consequently, \(\Tg(\Tg\pmor)\) preserves horizontal subspaces exactly when the
	Hessian vanishes. This proves
	\itemref{II:thm:crit:d}\(\Leftrightarrow\)\itemref{II:thm:crit:b}, and together with
	the previous equivalences, that
	\itemref{II:thm:crit:a}--\itemref{II:thm:crit:e}
	are equivalent.
	
	Next, let \(\gamma\) be a geodesic of \(\spr\), that is,
	\(\gamma''=\spr\circ\gamma'\). Then \itemref{II:thm:crit:a} gives
	\[
	(\pmor\circ\gamma)''
	=\Tg(\Tg \pmor)\circ\gamma''
	=\Tg(\Tg \pmor)\circ\spr\circ\gamma'
	=\spr'\circ\Tg \pmor\circ\gamma'
	=\spr'\circ(\pmor\circ\gamma)'.
	\]
	This proves that \itemref{II:thm:crit:a} implies \itemref{II:thm:crit:f}, without any
	density hypothesis.
	
	Finally, assume the density hypothesis. Condition \itemref{II:thm:crit:f} gives
	\(\Tg(\Tg \pmor)\spr(v)=\spr'(\Tg \pmor\,v)\) whenever \(v\) is the initial
	velocity of a geodesic. Both sides are continuous in \(v\), so equality on the
	assumed dense set implies equality on all of \(\Tg\mM\), which is
	\itemref{II:thm:crit:a}. This proves that \itemref{II:thm:crit:f} implies
	\itemref{II:thm:crit:a} under the density hypothesis.
\end{proof}

\begin{remark}
We use the terms \emph{affine map} and \emph{totally geodesic map} interchangeably for a map with vanishing Hessian (\Cref{II:def:hess}). Totally geodesic maps and the second fundamental form of a map are classical notions in finite dimensions: Vilms studied totally geodesic maps \cite{Vilms70}; Nore studied the second fundamental form of a map \cite{Nore86}; and Hicks studied connection-preserving spray maps \cite{Hicks66}. \Cref{II:thm:crit} is the formulation of these criteria for arbitrary smooth maps between Fr\'echet manifolds. In \cite[(3.11)--(3.12)]{E} the conjugacy of the connection maps of two sprays by a diffeomorphism \(\mu\) is defined and written in charts; these are conditions \itemref{II:thm:crit:c} and \itemref{II:thm:crit:e} of \Cref{II:thm:crit} for a diffeomorphism. Relative to this diffeomorphism case, \Cref{II:thm:crit,II:prop:calc} add the case of an arbitrary smooth map, the spray form \itemref{II:thm:crit:a}, the Hessian, and its chain rule. For Banach manifolds, \cite[Section~3]{KS} calls two sprays \(\varphi\)-related if \(\Tg\varphi\circ\spr_1=\spr_2\circ\varphi\) (as vector fields); a spray morphism is the case \(\varphi=\Tg \pmor\), so the notion itself is not new.
\end{remark}
Let \((\mM,\spr)\), \((\mM',\spr')\), and \((\mM'',\spr'')\) be manifolds with
sprays. The identity \(\id_\mM\) is a spray morphism. If
\(\pmor\colon\mM\to\mM'\) and \(q\colon\mM'\to\mM''\) are spray morphisms, then
so is \(q\circ\pmor\), since
\[
\Tg(\Tg(q\circ\pmor))\circ\spr
=\Tg(\Tg q)\circ\Tg(\Tg\pmor)\circ\spr
=\Tg(\Tg q)\circ\spr'\circ\Tg\pmor
=\spr''\circ\Tg(q\circ\pmor).
\]
If a spray morphism \(\pmor\) is a diffeomorphism, then composing
\(\Tg(\Tg\pmor)\circ\spr=\spr'\circ\Tg\pmor\) with \(\Tg(\Tg\pmor^{-1})\) on the
left and with \(\Tg\pmor^{-1}\) on the right shows that \(\pmor^{-1}\) is also a
spray morphism. Hence manifolds with sprays and spray morphisms form a category,
denoted by \(\Spr\), whose isomorphisms are precisely the diffeomorphisms that
are spray morphisms.

\begin{proposition}[Chain Rule and Cancellation]\label[proposition]{II:prop:calc}
	Let \(\mM\), \(\mM'\), and \(\mM''\) be manifolds with sprays, and let
	\(\pmor\colon\mM\to\mM'\) and \(q\colon\mM'\to\mM''\) be smooth maps.
	\begin{statements}[alpha]
	\item\label{II:prop:calc:a} For all \(x\in\mM\) and \(v,u\in\Tg_x\mM\),
	\begin{equation}\label{II:eq:chain}
		\Hess(q\circ\pmor)(v,u)
		=\Hess(q)(\Tg\pmor\,v,\Tg\pmor\,u)+\Tg q\,\Hess(\pmor)(v,u).
	\end{equation}
	\item\label{II:prop:calc:b} Let \(\pmor\) and \(q\circ\pmor\) be spray
	morphisms. If \(\pmor\) is surjective and \(\Tg_x\pmor\) is surjective for every
	\(x\in\mM\), then \(q\) is a spray morphism.
	\item\label{II:prop:calc:c} Let \(q\) and \(q\circ\pmor\) be spray morphisms. If
	\(\Tg_yq\) is injective for every \(y\in\mM'\), then \(\pmor\) is a spray
	morphism.
	\end{statements}
\end{proposition}

\begin{proof}
	In this and later chart computations, we omit the base point of the maps \(\B\), \(\B'\),
	\(\B''\) and of their derivatives when it is clear. We first prove \itemref{II:prop:calc:a}. By \cref{II:eq:Hess} and the second-derivative formula
	\[
	(\bar q\bar\pmor)''(v,u)=\bar q''(\bar\pmor'v,\bar\pmor'u)+\bar q'\bar\pmor''(v,u),
	\]
	we have
	\begin{align*}
		\Hess(q)(\Tg\pmor\,v,\Tg\pmor\,u)
		&=\bar q''(\bar\pmor'v,\bar\pmor'u)+\bar q'\B'(\bar\pmor'v,\bar\pmor'u)
		-\B''(\bar q\bar\pmor;\bar q'\bar\pmor'v,\bar q'\bar\pmor'u),\\
		\Tg q\,\Hess(\pmor)(v,u)
		&=\bar q'\bar\pmor''(v,u)+\bar q'\bar\pmor'\B(v,u)-\bar q'\B'(\bar\pmor'v,\bar\pmor'u).
	\end{align*}
	When these two identities are added, the two \(\B'\)-terms cancel, and the
	remaining terms are exactly
	\[
	(\bar q\bar\pmor)''(v,u)+(\bar q\bar\pmor)'\B(v,u)
	-\B''(\bar q\bar\pmor;(\bar q\bar\pmor)'v,(\bar q\bar\pmor)'u).
	\]
	By \cref{II:eq:Hess}, this expression is \(\Hess(q\circ\pmor)(v,u)\), which
	proves \itemref{II:prop:calc:a}.
	
	It remains to prove the cancellation criteria. Under the hypotheses of
	\itemref{II:prop:calc:b}, \cref{II:thm:crit} gives \(\Hess(\pmor)=0\) and \(\Hess(q\circ\pmor)=0\), so
	\cref{II:eq:chain} reduces to
	\[
	\Hess(q)(\Tg\pmor\,v,\Tg\pmor\,u)=0.
	\]
	Since every \(\Tg_x\pmor\) is surjective, the Hessian of \(q\) vanishes at
	every point of \(\pmor(\mM)\), and since \(\pmor\) is surjective,
	\(\pmor(\mM)=\mM'\). Thus \(q\) is a spray morphism. This proves
	\itemref{II:prop:calc:b}. Under the hypotheses of
	\itemref{II:prop:calc:c}, \cref{II:eq:chain} gives \(\Tg q\,\Hess(\pmor)=0\), and
	the injectivity of every \(\Tg_yq\) yields \(\Hess(\pmor)=0\). This proves
	\itemref{II:prop:calc:c}.
\end{proof}
\begin{remark}
In finite dimensions, the chain rule in \Cref{II:prop:calc} is the classical composition formula for the second fundamental form of a map, going back to Eells and Sampson \cite{ES64} and treated in the report of Eells and Lemaire \cite{EL78}. The proposition is its formulation for arbitrary smooth maps between Fr\'echet manifolds with sprays.
\end{remark}

\subsection{Curvature and parallel vector fields}
Write \(\Df_u\B(x)(v,w)\) for the derivative of \(x\mapsto \B(x;v,w)\) in the direction \(u\) (smooth in all arguments, symmetric bilinear in \((v,w)\)).
The covariant derivative of \(\spr\) is \(\nabla_YX=\cK\circ\Tg X\circ Y\); in a chart, \(\nabla_YX=\Df X\cdot Y-\B(x;Y,X)\).
For vector fields \(U,V,W\), put
\[
R(U,V)W:=\nabla_U\nabla_VW-\nabla_V\nabla_UW-\nabla_{[U,V]}W ,
\]
where \([U,V]=\Df V\cdot U-\Df U\cdot V\) in a chart.
\begin{lemma}[Curvature]\label[lemma]{II:lem:curv}
For vector fields \(U,V,W\) on a chart domain, \(R(U,V)W\) is given at \(x\) by
\[
R(x)(u,v)w=-\Df_u\B(x)(v,w)+\Df_v\B(x)(u,w)+\B(x;u,\B(x;v,w))-\B(x;v,\B(x;u,w)),
\]
where \(u=U(x)\), \(v=V(x)\), and \(w=W(x)\). In particular, \(R\) is a tensor field.
\end{lemma}
\begin{proof}
With \(\nabla_YX=\Df X\cdot Y-\B(Y,X)\), direct expansion gives
\begin{multline*}
\nabla_U\nabla_VW=\Df^2W(V,U)+\Df W\cdot(\Df V\cdot U)-\Df_U\B(V,W)-\B(\Df V\cdot U,W)\\
-\B(V,\Df W\cdot U)-\B(U,\Df W\cdot V)+\B(U,\B(V,W)).
\end{multline*}
Next subtract the same expression with \(U,V\) exchanged. The terms \(\Df^2W(V,U)\) and
\[
\B(V,\Df W\cdot U)+\B(U,\Df W\cdot V)
\]
are symmetric in \((U,V)\) and cancel. The remaining expression is
\[
\Df W\cdot[U,V]-\B([U,V],W)-\Df_U\B(V,W)+\Df_V\B(U,W)
+\B(U,\B(V,W))-\B(V,\B(U,W)).
\]
Finally, subtracting
\[
\nabla_{[U,V]}W=\Df W\cdot[U,V]-\B([U,V],W)
\]
leaves the stated formula. Since \(R\) was defined from \(\nabla\), the result is chart independent and depends only on \(U(x),V(x),W(x)\).
\end{proof}

\needspace{3\baselineskip}
\begin{proposition}[Curvature and Parallel Vector Fields]\phantomsection
\label[proposition]{II:prop:curv}
Let \(\pmor\colon(\mM,\spr)\to(\mM',\spr')\) be a spray morphism. Then
\[
R'(\Tg \pmor\,u,\Tg \pmor\,v)\,\Tg \pmor\,w=\Tg \pmor\,R(u,v)w\qquad(u,v,w\in\Tg_x\mM).
\]
If \(\eta\) is a parallel vector field along a smooth curve \(c\) in \(\mM\), then \(\Tg \pmor\circ\eta\) is a parallel vector field along \(\pmor\circ c\).
\end{proposition}
\begin{proof}
We first consider parallel vector fields. Let \(\eta\) be parallel along \(c\).
Since \(\Pi_{\mM'}\circ\Tg\pmor=\pmor\circ\Pi_\mM\), the curve
\(\Tg\pmor\circ\eta\) is a vector field along \(\pmor\circ c\). By condition
\itemref{II:thm:crit:c} of \cref{II:thm:crit},
\[
\nabla_t(\Tg\pmor\circ\eta)=\cK'\circ\Tg(\Tg\pmor)\circ\eta'
=\Tg\pmor\circ\cK\circ\eta'=\Tg\pmor\circ\nabla_t\eta=0.
\]
Hence \(\Tg\pmor\circ\eta\) is parallel along \(\pmor\circ c\).

For curvature, differentiate the identity
\[
\bar \pmor''(v,w)+\bar \pmor'\B(v,w)=\B'(\bar \pmor'v,\bar \pmor'w)
\]
in the direction \(u\), keeping \(v,w\) fixed:
\begin{multline*}
\bar \pmor'''(v,w,u)+\bar \pmor''(\B(v,w),u)+\bar \pmor'\Df_u\B(v,w)\\
=\Df_{\bar \pmor'u}\B'(\bar \pmor'v,\bar \pmor'w)+\B'(\bar \pmor''(v,u),\bar \pmor'w)+\B'(\bar \pmor'v,\bar \pmor''(w,u)).
\end{multline*}
Subtract the same identity with \(u,v\) exchanged; \(\bar \pmor'''\) and \(\B'(\bar \pmor''(v,u),\bar \pmor'w)\) cancel by symmetry. In what remains replace the four terms
\(\bar \pmor''(\B(v,w),u)\), \(\bar \pmor''(\B(u,w),v)\), \(\bar \pmor''(w,u)\), \(\bar \pmor''(w,v)\) by means of \cref{II:thm:crit:e}. The mixed terms \(\B'(\bar \pmor'\B(v,w),\bar \pmor'u)\), \(\B'(\bar \pmor'\B(u,w),\bar \pmor'v)\), \(\B'(\bar \pmor'v,\bar \pmor'\B(w,u))\), \(\B'(\bar \pmor'u,\bar \pmor'\B(w,v))\) cancel in pairs, and the result is
\begin{multline*}
\bar \pmor'\bigl[\Df_u\B(v,w)-\Df_v\B(u,w)-\B(u,\B(v,w))+\B(v,\B(u,w))\bigr]\\
=\Df_{\bar \pmor'u}\B'(\bar \pmor'v,\bar \pmor'w)-\Df_{\bar \pmor'v}\B'(\bar \pmor'u,\bar \pmor'w)-\B'(\bar \pmor'u,\B'(\bar \pmor'v,\bar \pmor'w))+\B'(\bar \pmor'v,\B'(\bar \pmor'u,\bar \pmor'w)),
\end{multline*}
that is, \(-\bar \pmor'R(u,v)w=-R'(\bar \pmor'u,\bar \pmor'v)\bar \pmor'w\) by \Cref{II:lem:curv}.
\end{proof}
\begin{remark}
For affine maps in finite dimensions, the compatibility with curvature and with parallel vector fields is classical \cite[Chapter~VI, Section~1]{KN63}; for Banach manifolds, the compatibility of affine maps with torsion and curvature is treated by Klotz \cite{Klotz09}. \Cref{II:prop:curv} concerns parallel vector fields that exist; it does not assert the existence of parallel transport.
\end{remark}

\subsection{Products}
For manifolds with sprays \((\mM_1,\spr_1)\) and \((\mM_2,\spr_2)\), the product spray on \(\mM_1\times \mM_2\) has \(\B=(\B_1,\B_2)\) in product charts (\(\Tg(\mM_1\times \mM_2)=\Tg \mM_1\times\Tg \mM_2\), \(\spr=\spr_1\times\spr_2\)).
\begin{proposition}[Finite Products]\label[proposition]{II:prop:prod}
The product spray has the following properties.
\begin{statements}
\item\label{II:prop:prod:a} The projections \(\pr_i\) are spray morphisms, and \((f_1,f_2)\colon\mM\to \mM_1\times \mM_2\) is a spray morphism if and only if \(f_1\) and \(f_2\) are spray morphisms. Consequently, the category \(\Spr\) of manifolds with sprays and spray morphisms, introduced before \cref{II:prop:calc}, has finite products. Moreover, a one-point manifold with its unique spray is a terminal object of \(\Spr\), that is, every manifold with a spray admits exactly one spray morphism to it.
\item\label{II:prop:prod:b} The diagonal map \(\Delta\colon\mM\to\mM\times\mM\), \(\Delta(x):=(x,x)\), is a spray morphism from \((\mM,\spr)\) to \((\mM\times\mM,\spr\times\spr)\). For every \(y_0\in\mM_2\), the inclusion \(i_{y_0}\colon\mM_1\to\mM_1\times\mM_2\), \(i_{y_0}(x):=(x,y_0)\), is a spray morphism.
\end{statements}
\end{proposition}
\begin{proof}
For the pair \(f=(f_1,f_2)\), the terms on the left-hand side of \cref{II:thm:crit:e} have components
\[
\bigl(\bar f_i''(v,w)+\bar f_i'\B(x;v,w)\bigr)_{i=1,2},
\]
whereas the right-hand side is
\[
\B'\bigl(\bar f'v,\bar f'w\bigr)
=\bigl(\B_1(\bar f_1'v,\bar f_1'w),\,\B_2(\bar f_2'v,\bar f_2'w)\bigr).
\]
Thus the criterion holds for \(f\) exactly when it holds for both components. Taking \(f=\id_{\mM_1\times\mM_2}\) proves the assertion for the projections; the universal property of products follows, and the assertion about the terminal object is immediate. This proves \itemref{II:prop:prod:a}.

The diagonal map is \(\Delta=(\id_\mM,\id_\mM)\), so it is a spray morphism by
\itemref{II:prop:prod:a}. Next, let \(k\colon\mM_1\to\mM_2\) be the constant map
with value \(y_0\). Then \(\Tg k(v)=0_{y_0}\) for every \(v\in\Tg\mM_1\), and
hence \(\Tg(\Tg k)\circ\spr_1=0\). Homogeneity of \(\spr_2\) with \(s=0\) gives
\(\spr_2(0_{y_0})=0\). Thus \(k\) is a spray morphism, and so is
\(i_{y_0}=(\id_{\mM_1},k)\) by \itemref{II:prop:prod:a}. This proves
\itemref{II:prop:prod:b}.
\end{proof}

\subsection{Totally geodesic fibres, descent, and lifting}\phantomsection\label{II:sec:fib}
Submersions are split submersions, as in \cref{sec:sprays}. Charts \(\varphi\colon W\to \spE_1\times \spE_2\), \(\varphi'\colon W'\to \spE_1\) with \(\bar \pmor=\pr_1\) are called \emph{adapted}. If \(\pmor\colon\mM\to\mM'\) is a submersion, then so is \(\Tg \pmor\colon\Tg \mM\to\Tg \mM'\).
\begin{proposition}[Fibres]\label[proposition]{II:prop:fib}
Let \(\pmor\colon(\mM,\spr)\to(\mM',\spr')\) be a submersion and a spray morphism, let \(y\in \pmor(\mM)\), and put \(F:=\pmor^{-1}(y)\), so that \(\Tg F=\ker\Tg \pmor\cap\Tg \mM|_F\). Then \(\spr(v)\) is tangent to \(\Tg F\) for every \(v\in\Tg F\). Hence \(\spr\) restricts to a spray on \(F\) for which the inclusion \(F\hookrightarrow\mM\) is a spray morphism, that is, a totally geodesic map in the sense of \cref{II:def:hess}.
\end{proposition}
\begin{proof}
The adapted charts in the definition of a split submersion show that \(F\) is a split submanifold, modelled on \(\spE_2\), with \(\Tg F=\ker\Tg\pmor\cap\Tg\mM|_F\); let \(i\colon F\hookrightarrow\mM\) be the inclusion. Then \(\Tg i\colon\Tg F\to\Tg\mM\) and \(\Tg(\Tg i)\colon\Tg\Tg F\to\Tg\Tg\mM\) are smooth split embeddings.

Let \(v\in\Tg F\), with base point \(x\in F\). Then \(\Tg\pmor\,v=0_y\), and \cref{SP1} for \(\spr'\) with \(s=0\) gives \(\spr'(0_y)=0\). Since \(\pmor\) is a spray morphism,
\[
\Tg(\Tg\pmor)\bigl(\spr(v)\bigr)=\spr'(\Tg\pmor\,v)=\spr'(0_y)=0.
\]
In adapted chart coordinates \((x_1,x_2;v_1,v_2)\) on \(\Tg\mM\), with \(\bar\pmor=\pr_1\) and \(x_1=c:=\varphi'(y)\) on \(F\), one has \(v_1=0\), and
\[
\ker\Tg(\Tg\pmor)_{(x,v)}
=\{(x,v;u,w):u_1=0,\ w_1=0\}
=\Tg_v(\Tg F).
\]
Thus \(\spr(v)\in\Tg_v(\Tg F)\). Consequently \(\spr\circ\Tg i\) takes values in \(\Tg(\Tg F)\), and since \(\Tg(\Tg i)\) is a split embedding there is a unique map \(\spr_F\colon\Tg F\to\Tg\Tg F\) with
\begin{equation*}
\Tg(\Tg i)\circ\spr_F=\spr\circ\Tg i .
\end{equation*}
We next identify the symmetric bilinear map associated with \(\spr_F\) and verify the spray axioms. In an adapted chart with \(\bar\pmor=\pr_1\), write \(x=(x_1,x_2)\), \(v=(v_1,v_2)\), \(w=(w_1,w_2)\), and \(\B=(\B^1,\B^2)\). The chart criterion \itemref{II:thm:crit:e} of \cref{II:thm:crit} gives
\[
\B^1(x;v,w)=\B'\bigl(x_1;v_1,w_1\bigr).
\]
For \(v,w\in\Tg F\) one has \(x_1=c=\varphi'(y)\) and \(v_1=w_1=0\), so \(\B^1(x;v,w)=0\). The symmetric bilinear map associated with the restricted spray is the remaining component
\[
\B_F(x_2;v_2,w_2)
:=\B^2\bigl(c,x_2;(0,v_2),(0,w_2)\bigr).
\]
It is smooth in \((x_2,v_2,w_2)\) and symmetric bilinear in \((v_2,w_2)\), because \(\B\) is. In these coordinates
\[
\Tg(\Tg i)(x_2,v_2;u_2,w_2)
=\bigl((c,x_2),(0,v_2);\ (0,u_2),(0,w_2)\bigr),
\]
while
\[
\spr\bigl((c,x_2),(0,v_2)\bigr)
=\bigl((c,x_2),(0,v_2);\ (0,v_2),\bigl(0,\B^2(c,x_2;(0,v_2),(0,v_2))\bigr)\bigr).
\]
Since \(\bar\pmor=\pr_1\), we have
\(\varphi(W\cap F)=\varphi(W)\cap(\{c\}\times\spE_2)\), and therefore
\(\varphi_F:=\pr_2\circ\varphi|_{W\cap F}\colon W\cap F\to\spE_2\) is a chart of
the submanifold \(F\). In this chart, the identity
\(\Tg(\Tg i)\circ\spr_F=\spr\circ\Tg i\) gives
\[
(\spr_F)_{\varphi_F}(x_2,v_2)
=\bigl(x_2,v_2;\ v_2,\ \B_F(x_2;v_2,v_2)\bigr).
\]
Hence \(\spr_F\) is smooth as a map into \(\Tg(\Tg F)\). The second-order and symmetry conditions for \(\spr_F\) are inherited from \(\spr\). Indeed, \(\Pi_\mM\circ\Tg i=i\circ\Pi_F\) and \(\Pi_{\Tg\mM}\circ\Tg(\Tg i)=\Tg i\circ\Pi_{\Tg F}\), so from \(\Tg\Pi_\mM\circ\spr=\id_{\Tg\mM}\) and \(\Pi_{\Tg\mM}\circ\spr=\id_{\Tg\mM}\) we obtain
\[
\Tg i\circ\Tg\Pi_F\circ\spr_F
=\Tg\Pi_\mM\circ\Tg(\Tg i)\circ\spr_F
=\Tg\Pi_\mM\circ\spr\circ\Tg i
=\Tg i,
\]
and similarly \(\Tg i\circ\Pi_{\Tg F}\circ\spr_F=\Tg i\). Since \(\Tg i\) is injective, \(\Tg\Pi_F\circ\spr_F=\id_{\Tg F}\) and \(\Pi_{\Tg F}\circ\spr_F=\id_{\Tg F}\).

Finally, \(\Tg F\) is stable under fibrewise scalar multiplication, because \(\Tg\pmor(sv)=s\,\Tg\pmor(v)=0\) for \(v\in\Tg F\). Hence \(\Tg(\symsfup{L}^{\mM}_s)\circ\Tg(\Tg i)=\Tg(\Tg i)\circ\Tg(\symsfup{L}^{F}_s)\). Applying \(\Tg(\Tg i)\) to \(\spr_F(sv)\) and using \cref{SP1} for \(\spr\) gives
\[
\Tg(\Tg i)\bigl(\spr_F(sv)\bigr)
=\spr\bigl(\Tg i(sv)\bigr)
=\spr\bigl(s\,\Tg i(v)\bigr)
=\Tg(\symsfup{L}^{\mM}_s)\bigl(s\,\spr(\Tg i(v))\bigr)
=\Tg(\Tg i)\Bigl(\Tg(\symsfup{L}^{F}_s)\bigl(s\,\spr_F(v)\bigr)\Bigr),
\]
where the last step uses that \(\Tg(\Tg i)\) is fibrewise linear. Injectivity of \(\Tg(\Tg i)\) yields
\[
\spr_F(sv)=\Tg(\symsfup{L}^{F}_s)\bigl(s\,\spr_F(v)\bigr).
\]
Thus \(\spr_F\) is a spray on \(F\). By construction, \(\Tg(\Tg i)\circ\spr_F=\spr\circ\Tg i\); this is condition \itemref{II:thm:crit:a} of \cref{II:thm:crit} for the inclusion \(i\), so \(i\) is a spray morphism.
\end{proof}

\begin{definition}[Projectable Spray]\label[definition]{II:def:proj}
	Let \(\pmor\colon\mM\to \mM'\) be a surjective submersion. A spray \(\spr\) on
	\(\mM\) is called \emph{\(\pmor\)-projectable} if
	\[
	\Tg(\Tg \pmor)\,\spr(v)=\Tg(\Tg \pmor)\,\spr(\tilde v)
	\quad\text{for all } v,\tilde v\in\Tg\mM \text{ with }
	\Tg \pmor\,v=\Tg \pmor\,\tilde v .
	\]
\end{definition}

\begin{theorem}[Descent]\phantomsection
\label[theorem]{II:thm:desc}
	Let \(\pmor\colon\mM\to \mM'\) be a surjective submersion and \(\spr\) a spray
	on \(\mM\). There is a spray \(\spr'\) on \(\mM'\) making \(\pmor\) a spray
	morphism if and only if \(\spr\) is \(\pmor\)-projectable in the sense of
	\cref{II:def:proj}. In that case \(\spr'\) is unique. Moreover, if \(\spr\)
	is \(\pmor\)-projectable, then in every adapted chart the
	\(\spE_1\)-component \(\B^1\) of \(\B\) is independent of \(x_2\), \(v_2\), and
	\(w_2\), and the symmetric bilinear map associated with \(\spr'\) is
	\(\B'(x_1;v_1,w_1)=\B^1(x;v,w)\). In particular, the maps \(\B'\) obtained
	from different adapted charts over the same chart of \(\mM'\) agree.
\end{theorem}
\begin{proof}
	We first prove necessity and uniqueness, then construct \(\spr'\) from local
	sections, verify that it is a spray, and finally derive the formula for
	\(\B'\). Suppose that \(\spr'\) makes \(\pmor\) a spray morphism. Then
	\[
	\Tg(\Tg \pmor)\circ\spr=\spr'\circ\Tg \pmor,
	\]
	so \(\pmor\)-projectability is immediate. Uniqueness follows because
	\(\Tg \pmor\) is surjective: its values determine \(\spr'\) uniquely on
	\(\Tg\mM'\). This proves necessity and uniqueness.
	
	Conversely, suppose that \(\spr\) is \(\pmor\)-projectable, and let us
	construct \(\spr'\). Since \(\Tg \pmor\colon\Tg\mM\to\Tg\mM'\) is a surjective
	split submersion, every point of \(\Tg\mM'\) has a neighbourhood on which
	\(\Tg \pmor\) admits a smooth local section \(\sigma\). On that neighbourhood
	we define
	\[
	\spr'_\sigma:=\Tg(\Tg \pmor)\circ\spr\circ\sigma .
	\]
	If \(\sigma_1,\sigma_2\) are two such sections of \(\Tg \pmor\), then
	\(\Tg \pmor(\sigma_i(v'))=v'\) for every \(v'\) in their common domain.
	Projectability therefore gives
	\[
	\Tg(\Tg \pmor)\spr(\sigma_1(v'))=\Tg(\Tg \pmor)\spr(\sigma_2(v')),
	\]
	so \(\spr'_{\sigma_1}=\spr'_{\sigma_2}\). The maps \(\spr'_\sigma\) are smooth and agree wherever two of their domains
	intersect. Hence there is a unique smooth map
	\(\spr'\colon\Tg\mM'\to\Tg\Tg\mM'\) that coincides with \(\spr'_\sigma\) on the
	domain of every local section \(\sigma\). The same
	argument, with \(\sigma\) replaced by \(\sigma\circ\Tg \pmor\) locally, proves
	\[
	\spr'\circ\Tg \pmor=\Tg(\Tg \pmor)\circ\spr .
	\]
	It remains to show that \(\spr'\) is a spray. The second-order condition
	follows from
	\[
	\Tg\Pi_{\mM'}\circ\Tg(\Tg \pmor)=\Tg(\pmor\circ\Pi_\mM),
	\qquad
	\Tg\Pi_{\mM'}\circ\spr'=\Tg \pmor\circ\Tg\Pi_\mM\circ\spr\circ\sigma=\Tg \pmor\circ\sigma=\id .
	\]
	Similarly, symmetry follows from
	\[
	\Pi_{\Tg\mM'}\circ\Tg(\Tg \pmor)=\Tg \pmor\circ\Pi_{\Tg\mM},
	\qquad
	\Pi_{\Tg\mM'}\circ\spr'=\Tg \pmor\circ\Pi_{\Tg\mM}\circ\spr\circ\sigma=\id .
	\]
	For homogeneity, let \(v\) be any lift of \(v'\). Using
	\(\Tg \pmor\circ\symsfup{L}^\mM_s=\symsfup{L}^{\mM'}_s\circ\Tg \pmor\), fibrewise linearity of
	\(\Tg(\Tg \pmor)\), and \cref{SP1} for \(\spr\), we obtain
	\begin{align*}
		\spr'(sv')
		&=\Tg(\Tg \pmor)\spr(sv)
		=\Tg(\Tg \pmor)\Tg \symsfup{L}^\mM_s\bigl(s\,\spr(v)\bigr)\\
		&=\Tg \symsfup{L}^{\mM'}_s\bigl(s\,\spr'(v')\bigr).
	\end{align*}
	Thus \(\spr'\) is a spray, and \(\pmor\) is a spray morphism by construction.
	This proves the existence part of the theorem. Finally, we turn to the local description. Let \(\spr\) be
	\(\pmor\)-projectable, and let \(\B'\) be the symmetric bilinear map associated with the induced
	spray \(\spr'\) in a chart of \(\mM'\). Since \(\pmor\) is a spray morphism,
	condition \itemref{II:thm:crit:e} of \cref{II:thm:crit} reads, in every adapted
	chart over this chart of \(\mM'\),
	\[
	\B'(x_1;v_1,w_1)=\B^1(x;v,w).
	\]
	Hence \(\B^1\) is independent of \(x_2,v_2,w_2\), and the map \(\B'\) does not
	depend on the choice of the adapted chart over the given chart of \(\mM'\).
	Within one adapted chart, the converse also holds: if \(\B^1\) is independent
	of \(x_2,v_2,w_2\), then \(\Tg(\Tg\pmor)\spr(v)=(x_1,v_1;v_1,\B^1(x;v,v))\)
	depends only on \((x_1,v_1)\), that is, on \(\Tg\pmor\,v\). \Cref{II:ex:cover}
	shows that this condition in each adapted chart does not suffice for
	projectability.
\end{proof}
\begin{example}\phantomsection
\label[example]{II:ex:cover}
The independence of \(\B^1\) from \(x_2,v_2,w_2\) in every adapted chart does not imply projectability, because it does not compare points of one fibre that lie in different adapted charts. Let \(\mM=\R\) with \(\B(x;v,w)=x\,vw\) and let \(\pmor\colon\R\to \Sph^1=\R/\Z\) be the covering map; \(\pmor\) is a surjective submersion with \(\spE_2=\{0\}\). Hence the variables \(x_2\), \(v_2\), \(w_2\) take only the value \(0\), and the independence condition holds trivially in every adapted chart. For \(v_1=(0,1)\in\Tg_0\R\) and \(v_2=(1,1)\in\Tg_1\R\) one has \(\Tg \pmor\,v_1=\Tg \pmor\,v_2\), but in the chart of \(\Sph^1\) at \(\bar 0\) the values of \(\Tg(\Tg \pmor)\spr\) are \((0,1;1,0)\) and \((0,1;1,1)\); so \(\spr\) is not \(\pmor\)-projectable and does not descend. For \(\B=\sin(2\cpi x)\,vw\), the spray is \(\pmor\)-projectable and descends to \(\Sph^1\).
\end{example}

\begin{theorem}[Lifting]\label[theorem]{II:thm:lift}
Let \(\pmor\colon\mM\to \mM'\) be a submersion, \(\spr'\) a spray on \(\mM'\), and suppose \(\mM\) admits smooth partitions of unity subordinate to every open cover. Then there is a spray \(\spr\) on \(\mM\) such that \(\pmor\) is a spray morphism.
\end{theorem}
\begin{proof}
Choose an open cover by adapted charts \(U_i\) with \(\bar \pmor=\pr_1\), and let \(\B'_i\) be the local representative of \(\spr'\) over \(\pmor(U_i)\). On \(U_i\) define
\[
\B_i\bigl((x_1,x_2);(v_1,v_2),(w_1,w_2)\bigr)
:=\bigl(\B'_i(x_1;v_1,w_1),\,0\bigr).
\]
This gives a local spray \(\spr_i\) on \(U_i\), and \(\pmor\) satisfies condition \itemref{II:thm:crit:e} of \cref{II:thm:crit} for the sprays \(\spr_i\) and \(\spr'\).

Next, let \((\chi_i)\) be a smooth partition of unity subordinate to \((U_i)\) and set
\[
\spr(v):=\sum_i\chi_i(\Pi_\mM v)\,\spr_i(v)\in\Tg_v(\Tg\mM).
\]
The sum is locally finite in the vector space \(\Tg_v(\Tg\mM)\), so \(\spr\) is smooth. Each \(\spr_i\) satisfies the second-order and symmetry conditions, and the weights depend only on \(\Pi_\mM v\). Consequently, convex combinations preserve these two conditions and the homogeneity condition \cref{SP1}. Finally, by the fibrewise linearity of \(\Tg(\Tg \pmor)\),
\[
\Tg(\Tg \pmor)\spr(v)
=\sum_i\chi_i(\Pi_\mM v)\,\Tg(\Tg \pmor)\spr_i(v)
=\sum_i\chi_i(\Pi_\mM v)\,\spr'(\Tg \pmor\,v)
=\spr'(\Tg \pmor\,v),
\]
because \(\sum_i\chi_i=1\). Hence \(\pmor\) is a spray morphism.
\end{proof}
\begin{remark}
Existence of sprays on \(\mM\) itself under partition-of-unity hypotheses is discussed in \cite[Section~2]{E}; Remark~3.3 there concerns the correspondence with covariant derivatives. \Cref{II:thm:lift} lifts a given spray on \(\mM'\) without solving an ordinary differential equation (ODE) or invoking an inverse function theorem.
\end{remark}

\begin{remark}
Kossowski and Thompson study submersive second-order ordinary differential equations, characterized in tangent-bundle terms by a foliation defined with the canonical vertical endomorphism \cite{KT91}; this is a different formulation from the global projectability criterion of \Cref{II:thm:desc}. Likewise, Xu \cite[Section~3.1]{Xu22} defines a submersion between spray structures as a pair \((\pi,L)\) with \(L\) a complement to \(\ker\Tg\pi\) such that the spray is tangent to \(L\setminus\{0\}\) and geodesics tangent to \(L\) project to geodesics; this is not the condition \(\Tg(\Tg \pmor)\circ\spr=\spr'\circ\Tg \pmor\) of a spray morphism. For a surjective submersion of Banach manifolds, \cite[Lemma~3.17(a)]{KS} shows that a spray on the vertical bundle induces a spray on each fibre (\Cref{II:prop:fib} is the analogous statement for a spray on \(\mM\) for which \(\pmor\) is a spray morphism), and \cite[Lemma~3.18]{KS} constructs a spray related to a given spray on the base, but on the horizontal bundle of an Ehresmann connection rather than on \(\mM\) itself; \Cref{II:thm:lift} instead produces a spray on \(\mM\) itself. The last two results concern different total spaces. For Cartan submersions and Cartan foliations, see \cite{Blum87}.
\end{remark}

\section{The complete lift and \keepcase{Jacobi} fields}\label{sec:tl}
The tangent bundle \(\Tg \mM\) of a manifold with a spray carries a spray of its own, whose geodesics are the Jacobi fields. In finite dimensions this is the complete lift of a spray: \cite[Theorem~4.4(ii), (iv)]{BD} identifies its geodesics with Jacobi fields and realizes every Jacobi field on a compact interval by a geodesic variation, and \cite[Proposition~5.4]{BD} shows that the complete lift of a spray is a spray on the slashed tangent bundle (for affine complete lifts see also \cite[Section~4.3]{BD}). Here the complete lift is obtained directly from the chart formula, so no ODE theory is needed, and the key computation is the same one that proves that \(\Tg \pmor\) is a spray morphism.

For partitionable Banach manifolds (those admitting smooth partitions of unity subordinate to every open cover), the complete-lift results are in \cite[Proposition~2.5, Proposition~3.10, Proposition~3.13]{SR}. For the classical complete lifts of connections and metrics, and for Jacobi fields as their geodesics, see Yano--Ishihara \cite{YI73}.

The identification of the geodesics with Jacobi fields is not new; what we add is a formulation in charts on Fr\'echet manifolds that needs no hypothesis on ordinary differential equations or flows.

\begin{lemma}[Transformation Law for the Complete Lift]\label[lemma]{II:lem:key}
Let \(U\subseteq \spE\), \(U'\subseteq \spE'\) be open subsets of Fr\'echet spaces. Let \((x,v,w)\mapsto \B(x;v,w)\) and \((x',v',w')\mapsto \B'(x';v',w')\) be smooth in all arguments and symmetric bilinear in \((v,w)\), respectively \((v',w')\), on \(U\times\spE\times\spE\), respectively \(U'\times\spE'\times\spE'\), and let \(\omega\colon U\to U'\) be smooth with
\begin{equation}\label{II:eq:e}
\omega''(x)(v,w)+\omega'(x)\B(x;v,w)=\B'(\omega(x);\omega'(x)v,\omega'(x)w).
\end{equation}
Put \(\Omega(x,y):=(\omega(x),\omega'(x)y)\) on \(U\times \spE\) and
\begin{equation}\label{II:eq:BT}
\B^{\Tg}\bigl((x,y);(v,u),(v',u')\bigr):=\Bigl(\B(x;v,v'),\ \B(x;v,u')+\B(x;v',u)+\Df_y\B(x)(v,v')\Bigr),
\end{equation}
where \(\Df_y\B(x)(v,v')\) is the derivative of \(z\mapsto \B(z;v,v')\) at \(x\) in the direction \(y\); define \(\B'^{\Tg}\) in the same way. Then \(\B^{\Tg}\) is smooth and symmetric bilinear in \(((v,u),(v',u'))\), and
\begin{multline*}
	\Omega''(x,y)\bigl((v,u),(v',u')\bigr)
	+\Omega'(x,y)\,\B^{\Tg}\bigl((x,y);(v,u),(v',u')\bigr)\\
	=\B'^{\Tg}\bigl(\Omega(x,y);\Omega'(x,y)(v,u),\Omega'(x,y)(v',u')\bigr).
\end{multline*}
\end{lemma}
\begin{proof}
The symmetry and smoothness assertions follow from the defining formula \cref{II:eq:BT}. First,
\[
\Omega'(x,y)(v,u)=\bigl(\omega'v,\ \omega''(v,y)+\omega'u\bigr),
\]
and
\[
\Omega''(x,y)((v,u),(v',u'))
=\bigl(\omega''(v,v'),\ \omega'''(v,v',y)+\omega''(v,u')+\omega''(v',u)\bigr).
\]
The first components of the two sides agree by \cref{II:eq:e}. For the second components, differentiate \cref{II:eq:e} in \(x\) in the direction \(y\) (with \(v,v'\) fixed):
\begin{multline}\label{II:eq:de}
\Df_{\omega'y}\B'(\omega)(\omega'v,\omega'v')+\B'(\omega;\omega''(v,y),\omega'v')+\B'(\omega;\omega'v,\omega''(v',y))\\
=\omega'''(v,v',y)+\omega''(\B(v,v'),y)+\omega'\,\Df_y\B(v,v').
\end{multline}
The second component of the right-hand side of the asserted identity is
\[
\B'(\omega'v,\omega''(v',y)+\omega'u')
+\B'(\omega'v',\omega''(v,y)+\omega'u)
+\Df_{\omega'y}\B'(\omega'v,\omega'v').
\]
By \cref{II:eq:de} (and symmetry of \(\B'\)), the three terms
\[
\B'(\omega'v,\omega''(v',y))
+\B'(\omega'v',\omega''(v,y))
+\Df_{\omega'y}\B'(\omega'v,\omega'v')
\]
equal the right-hand side of \cref{II:eq:de}. Moreover, \cref{II:eq:e} applied to \((v,u')\) and \((v',u)\) expresses the remaining two terms as \(\omega''(v,u')+\omega'\B(v,u')\) and \(\omega''(v',u)+\omega'\B(v',u)\). Altogether, the second component equals
\begin{multline*}
\omega''(v,u')+\omega''(v',u)+\omega'\B(v,u')+\omega'\B(v',u)\\
+\omega'''(v,v',y)+\omega''(\B(v,v'),y)+\omega'\Df_y\B(v,v').
\end{multline*}
The left-hand side has the same value: \(\Omega''\) contributes \(\omega'''(v,v',y)+\omega''(v,u')+\omega''(v',u)\), while \(\Omega'\B^{\Tg}\) contributes
\[
\omega''(\B(v,v'),y)+\omega'\bigl(\B(v,u')+\B(v',u)+\Df_y\B(v,v')\bigr).
\qedhere
\]
\end{proof}

\begin{proposition}[Complete Lift]\phantomsection
\label[proposition]{II:prop:tl}
Let \((\mM,\spr)\) be a manifold with a spray. The local maps \(\B^{\Tg}_{\varphi}\) of \cref{II:eq:BT}, computed in the charts \(\Tg\varphi\) of \(\Tg \mM\), define a spray \(\spr^{\Tg}\) on \(\Tg \mM\), the \emph{complete lift} of \(\spr\).
If \(\pmor\colon(\mM,\spr)\to(\mM',\spr')\) is a spray morphism, then \(\Tg \pmor\colon(\Tg \mM,\spr^{\Tg})\to(\Tg \mM',\spr'^{\Tg})\) is a spray morphism. Hence \(\Tg\colon\Spr\to\Spr\) is a functor.
\end{proposition}
\begin{proof}
	Let \(\omega=\psi\circ\varphi^{-1}\) be a change of charts. The transformation law \cref{I:eq:Btrans} for \(\B_\varphi,\B_\psi\) is precisely hypothesis \cref{II:eq:e} of \cref{II:lem:key}. The induced change of charts on \(\Tg\mM\) is
	\[
	\Omega(x,y)=\bigl(\omega(x),\omega'(x)y\bigr).
	\]
	Therefore \cref{II:lem:key} says that the maps \(\B^{\Tg}_\varphi\) satisfy exactly the transformation law required by \cref{I:eq:Btrans}, now in the charts \(\Tg\varphi\) of \(\Tg\mM\). This shows that these maps are compatible with changes of charts.
	
	Next, we construct the lifted spray. Each map \(\B^{\Tg}_\varphi\) is jointly smooth and symmetric bilinear by \cref{II:lem:key}. Consequently, the local formula
	\[
	\spr^{\Tg}_\varphi\bigl((x,y),(v,u)\bigr)
	:=\Bigl((x,y),(v,u);\ (v,u),
	\B^{\Tg}_\varphi\bigl((x,y);(v,u),(v,u)\bigr)\Bigr)
	\]
	satisfies the second-order and symmetry conditions by construction. Moreover, \cref{I:eq:TT}, applied to the change of charts \(\Omega\) of
	\(\Tg\mM\), and the transformation law for the maps \(\B^{\Tg}_\varphi\) and
	\(\B^{\Tg}_\psi\) give
	\[
	\Tg(\Tg\Omega)\circ\spr^{\Tg}_\varphi=\spr^{\Tg}_\psi\circ\Tg\Omega .
	\]
	Hence the maps \((\Tg\Tg\Tg\varphi)^{-1}\circ\spr^{\Tg}_\varphi\circ\Tg\Tg\varphi\)
	agree wherever two of their domains intersect. They therefore define a unique
	smooth map \(\spr^{\Tg}\colon\Tg\Tg\mM\to\Tg\Tg\Tg\mM\) whose local
	representative in each chart \(\Tg\varphi\) is \(\spr^{\Tg}_\varphi\), and
	\(\spr^{\Tg}\) is a symmetric second-order vector field on \(\Tg\mM\). Finally, bilinearity gives
	\[
	\B^{\Tg}_\varphi\bigl((x,y);(sv,su),(sv,su)\bigr)
	=s^2\B^{\Tg}_\varphi\bigl((x,y);(v,u),(v,u)\bigr),
	\]
	which is \cref{SP1} in chart form. Hence \(\spr^{\Tg}\) is a spray.
	
	It remains to prove functoriality. If \(\pmor\) is a spray morphism, \cref{II:thm:crit:e} is hypothesis \cref{II:eq:e} with \(\omega=\bar \pmor\), and the local representative of \(\Tg \pmor\) is the map \(\Omega\) above. Applying \cref{II:lem:key} once more proves \cref{II:thm:crit:e} for \(\Tg \pmor\), so \(\Tg \pmor\) is a spray morphism. Since the tangent functor preserves identities and compositions, \(\Tg\colon\Spr\to\Spr\) is a functor.
\end{proof}
\begin{remark}\label[remark]{II:rem:intr}
	With the canonical involution \(\kappa_\mM\) of \(\Tg\Tg \mM\) one has \(\spr^{\Tg}=\Tg\kappa_\mM\circ\kappa_{\Tg \mM}\circ\Tg\spr\circ\kappa_\mM\). This is the formula by which the complete lift is defined in \cite{BD,SR}. In chart coordinates write a point of \(\Tg\Tg \mM\) as \(P=(x,y;p,q)\) (base point \((x,y)\), tangent vector \((p,q)\)), so \(\kappa_\mM(x,v;u,w)=(x,u;v,w)\); write \(\B(p,p)\) for \(\B(x;p,p)\), and separate the base point from the tangent vector of a point of \(\Tg\Tg\Tg \mM\) by a bar. Then
	\begin{equation*}
		\begin{aligned}
			&\kappa_\mM(P)=(x,p;\,y,q),\\[3pt]
			&\Tg\spr(\kappa_\mM P)
			=\bigl(x,p;\,p,\B(p,p)\ \big|\ y,q;\,q,\,
			\Df_y\B(p,p)+2\B(p,q)\bigr),\\[6pt]
			&\kappa_{\Tg \mM}\Tg\spr(\kappa_\mM P)
			=\bigl(x,p;\,y,q\ \big|\ p,\B(p,p);\,q,\,
			\Df_y\B(p,p)+2\B(p,q)\bigr),\\[6pt]
			&\Tg\kappa_\mM\,\kappa_{\Tg \mM}\Tg\spr(\kappa_\mM P)
			=\bigl(x,y;\,p,q\ \big|\ p,q;\,\B(p,p),\,
			\Df_y\B(p,p)+2\B(p,q)\bigr).
		\end{aligned}
	\end{equation*}
	Here \(\kappa_{\Tg \mM}\) exchanges the two middle pairs and \(\Tg\kappa_\mM\) exchanges the second and third entries of both four-tuples. The last line is the point \(P\) with the tangent vector \((p,q;\,\B(p,p),\,2\B(p,q)+\Df_y\B(p,p))\), which is the vector field of \(\B^{\Tg}\) from \Cref{II:lem:key} with \(v=v'=p\), \(u=u'=q\). The formula is not used below.
\end{remark}

\begin{proposition}[The Structure Maps of \(\Tg \mM\)]\label[proposition]{II:prop:vb}
For the complete lift, \(\Pi_\mM\colon\Tg \mM\to \mM\), the zero section \(0_\mM\colon\mM\to\Tg \mM\), and the fibrewise scalar multiplication \(\symsfup{L}_s\colon\Tg \mM\to\Tg \mM\), \(s\in\R\), are spray morphisms. The spray \(\spr^{\Tg}\times \spr^{\Tg}\) restricts to the fibre product \(\Tg \mM\times_\mM\Tg \mM\), and the inclusion of the fibre product in \(\Tg \mM\times\Tg \mM\) is a spray morphism. The fibrewise addition \(\Tg \mM\times_\mM\Tg \mM\to\Tg \mM\) is a spray morphism for the restricted spray.
\end{proposition}
\begin{proof}
All maps are linear in the chart coordinates \((x,y)\), so \(\bar \pmor''=0\) and \cref{II:thm:crit:e} reads \(\bar \pmor'\B^{\Tg}=\B'^{\Tg}(\bar \pmor'\cdot,\bar \pmor'\cdot)\); each case follows from \cref{II:eq:BT}.
For \(\Pi_\mM(x,y)=x\) this is the first component of \cref{II:eq:BT}. For \(0_\mM(x)=(x,0)\) the second component of \(\B^{\Tg}((x,0);(v,0),(v',0))\) vanishes.
For \(\symsfup{L}_s(x,y)=(x,sy)\) both sides have the second component \(s\bigl(\B(v,u')+\B(v',u)\bigr)+s\,\Df_y\B(v,v')\), using that \(\Df_{sy}\B=s\,\Df_y\B\).
On \(\Tg \mM\times_\mM\Tg \mM\), with coordinates \((x,y_1,y_2)\), the first components of \(\spr^{\Tg}\times \spr^{\Tg}\) coincide (\(\B(x;v,v')\) twice), so \(\spr^{\Tg}\times \spr^{\Tg}\) is tangent to the submanifold \(\{x_1=x_2\}\) in the coordinates \((x_1,y_1,x_2,y_2)\) of \(\Tg \mM\times\Tg \mM\), and the induced bilinear map is
\((\B(v,v'),\ \B(v,u_i')+\B(v',u_i)+\Df_{y_i}\B(v,v'))_{i=1,2}\); the addition \((x,y_1,y_2)\mapsto(x,y_1+y_2)\) is linear and the second component of \(\B^{\Tg}\) is additive in \((y,u,u')\).
\end{proof}

\begin{proposition}[Jacobi Fields]\label[proposition]{II:prop:jac}
A smooth curve \((\gamma,J)\) in \(\Tg \mM\), with
\(J(t)\in\Tg_{\gamma(t)}\mM\), is a geodesic of \(\spr^{\Tg}\) if and only if
\(\gamma\) is a geodesic of \(\spr\) and, in a chart,
\[
\ddot J=2\B(\gamma;\dot\gamma,\dot J)+\Df_J\B(\gamma)(\dot\gamma,\dot\gamma),
\]
equivalently
\[
\nabla_t^2J+R(J,\gamma')\gamma'=0,
\]
where \(\nabla_t\) is the covariant derivative along \(\gamma\), as in \cref{sec:sprays}, and \(R\) is as in \Cref{II:lem:curv}. Such a \(J\) is called a \emph{Jacobi field}.

\medskip\noindent If \((s,t)\mapsto\gamma_s(t)\) is a geodesic variation, that is, a smooth family of geodesics on a common \(t\)-interval, then \(J(t):=\left.\partial_s\gamma_s(t)\right|_{s=0}\) is a Jacobi field along \(\gamma_0\). Sums and scalar multiples of Jacobi fields along a geodesic \(\gamma\) are Jacobi fields along \(\gamma\).
If \(\pmor\) is a spray morphism and \(J\) a Jacobi field along \(\gamma\), then \(\Tg \pmor\circ J\) is a Jacobi field along \(\pmor\circ\gamma\).
\end{proposition}
\begin{proof}
	The first equation is \(c''=\spr^{\Tg}\circ c'\) for \(c=(\gamma,J)\), written with \cref{II:eq:BT}. Its equivalence with the covariant form follows by adding
	\[
	\nabla_t^2J
	=\ddot J-2\B(\dot\gamma,\dot J)-\Df_{\dot\gamma}\B(\dot\gamma,J)
	-\B(\B(\dot\gamma,\dot\gamma),J)+\B(\dot\gamma,\B(\dot\gamma,J))
	\]
	to \(R(J,\dot\gamma)\dot\gamma\) from \Cref{II:lem:curv}. The identity above follows from the local form \(\nabla_tJ=\dot J-\B(\dot\gamma,J)\) and \(\ddot\gamma=\B(\dot\gamma,\dot\gamma)\); the terms in \(\Df_{\dot\gamma}\B\) and the quadratic terms in \(\B\) cancel by symmetry of \(\B\).
	Differentiating \(\ddot\gamma_s=\B(\gamma_s;\dot\gamma_s,\dot\gamma_s)\) in \(s\) and evaluating at \(s=0\) gives the equation for \(J=\left.\partial_s\gamma_s\right|_{s=0}\). Linearity of the equation in \(J\) shows that sums and scalar multiples of Jacobi fields are Jacobi fields. By \Cref{II:prop:tl}, \(\Tg\pmor\) is a spray morphism, so it maps the geodesic \((\gamma,J)\) to the geodesic \((\pmor\circ\gamma,\Tg\pmor\circ J)\).
\end{proof}
\begin{remark}
\Cref{II:prop:jac} is the Fr\'echet chart formulation of the classical complete-lift/Jacobi-field correspondence \cite{YI73}; it holds on an arbitrary Fr\'echet manifold. No general existence theorem for Jacobi fields with prescribed initial data, and no general theorem realizing every Jacobi field by a geodesic variation, is proved here; a smooth local geodesic flow, with smooth dependence on its initial data, is a possible sufficient hypothesis for such results. In this form the linearity of the Jacobi equation is the statement that the structure maps of \(\Tg \mM\) are spray morphisms (\Cref{II:prop:vb}).
\end{remark}

\section{Pointwise geometry of mapping spaces}\label{sec:map}
Throughout this section, \(\mX\) and \((\mN,\spr)\) are as in \cref{sec:pointwise}, and \(\Sh\) is the pointwise spray on \(\Mp=\clC^\infty(\mX,\mN)\) constructed in \cref{I:lem:spray}: under \(\Tg\Mp=\clC^\infty(\mX,\Tg \mN)\) and \(\Tg\Tg\Mp=\clC^\infty(\mX,\Tg\Tg \mN)\) it is \(\zs\mapsto\spr\circ\zs\). We use that each \(\ev_x\colon\Mp\to \mN\) is a spray morphism (\cref{I:prop:main}), that
\[
\Tg\ev_x=\ev_x^{\Tg \mN}\circ\eulK_\mN,
\qquad
\Tg(\Tg\ev_x)=\ev_x^{\Tg\Tg \mN}\circ\eulZ
\]
by \cref{I:lem:nat:iv,I:eq:Th5}, and that \(\eulK_\mN\) and \(\eulZ\) are diffeomorphisms. By \cite[Definition~2.14, Proposition~2.21]{Sch}, a map \(q\colon\mQ\to\clC^\infty(\mX,\mN)\) from a manifold \(\mQ\) is smooth if and only if \(q^\wedge\colon\mQ\times \mX\to \mN\) is smooth.

\subsection{Evaluation criteria for spray morphisms}\phantomsection\label{II:sec:eval}
\begin{lemma}[Separation of Points by Evaluation Maps]\label[lemma]{II:lem:inj}
The family \((\Tg\ev_x)_{x\in\mX}\) separates the points of \(\Tg\Mp\), and the family \((\Tg(\Tg\ev_x))_{x\in\mX}\) separates the points of \(\Tg\Tg\Mp\).
\end{lemma}
\begin{proof}
By the two formulas above, \(\Tg\ev_x\) and \(\Tg(\Tg\ev_x)\) are evaluation at \(x\) composed with the bijections \(\eulK_\mN\), \(\eulZ\); two maps \(\mX\to\Tg \mN\) (resp.\ \(\Tg\Tg \mN\)) with the same value at every \(x\) coincide.
\end{proof}

\begin{theorem}[Evaluation Criterion]\label[theorem]{II:thm:detect}
Let \((\mQ,\spr_\mQ)\) be a manifold with a spray, let \(q\colon\mQ\to\Mp\) be smooth, and set \(q_x:=\ev_x\circ q\). For \(v,u\in\Tg_a\mQ\) and \(x\in \mX\),
\[
\Tg\ev_x\bigl(\Hess(q)(v,u)\bigr)=\Hess(q_x)(v,u).
\]
Hence \(\Hess(q)=0\) if and only if \(\Hess(q_x)=0\) for all \(x\in\mX\); that is, \(q\) is a spray morphism \((\mQ,\spr_\mQ)\to(\Mp,\Sh)\) if and only if every \(q_x\colon(\mQ,\spr_\mQ)\to(\mN,\spr)\) is a spray morphism. Equivalently, by the exponential law for mapping spaces, \(q\mapsto q^\wedge\) is a bijection from the set of spray morphisms \(\mQ\to\Mp\) onto the set of smooth maps \(\hat q\colon\mQ\times \mX\to \mN\) for which each \(\hat q(\cdot,x)\) is a spray morphism.
\end{theorem}
\begin{proof}
Apply the chain rule in \Cref{II:prop:calc} to \(\ev_x\circ q\). Since \(\Hess(\ev_x)=0\) by \cref{I:prop:main}, it gives
\[
\Hess(q_x)(v,u)
=\Hess(\ev_x)(\Tg q\,v,\Tg q\,u)+\Tg\ev_x\Hess(q)(v,u)
=\Tg\ev_x\Hess(q)(v,u).
\]
The remaining equivalences follow from \cref{II:lem:inj} and the smoothness criterion for \(q^\wedge\).
\end{proof}
\begin{corollary}[Pushforward by a Smooth Map]\phantomsection
\label[corollary]{II:cor:target}
Let \(h\colon\mN\to\mN'\) be a smooth map between finite-dimensional manifolds with sprays \((\mN,\spr)\) and \((\mN',\spr')\). Then \(\Hess(h_*)(v,u)(x)=\Hess(h)(v(x),u(x))\) for \(v,u\in\Tg_g\Mp=\Gamma(g^*\Tg \mN)\), where \(h_*\colon\clC^\infty(\mX,\mN)\to \clC^\infty(\mX,\mN')\). In particular \(h_*\) is a spray morphism if and only if \(h\) is.
\end{corollary}
\begin{proof}
Since \((h_*)_x=h\circ\ev_x\), we have \(\Hess((h_*)_x)(v,u)=\Hess(h)(\Tg\ev_xv,\Tg\ev_xu)\) by the chain rule and \(\Hess(\ev_x)=0\); apply \Cref{II:thm:detect} and \(\Tg\ev_x(v)=v(x)\). Conversely, if \(\Hess(h_*)=0\) and \(a,b\in\Tg_y\mN\), take the constant map \(g\equiv y\) and the constant sections \(v\equiv a\), \(u\equiv b\).
\end{proof}

Let \(\Mfd_{\mathrm{cpt}}\) denote the category of nonempty compact manifolds without boundary and smooth maps, and let \(\Spr_{\mathrm{fin}}\) denote the full subcategory of \(\Spr\) consisting of finite-dimensional manifolds with sprays.

\begin{corollary}[Pullback by a Smooth Map]\label[corollary]{II:cor:source}
	Let \(\iota\colon\mX'\to \mX\) be smooth, \(\mX'\) nonempty, compact, and without boundary. Then \(\iota^*\colon\clC^\infty(\mX,\mN)\to \clC^\infty(\mX',\mN)\), \(g\mapsto g\circ\iota\), is a spray morphism for the pointwise sprays.
	Hence \((\mX,\mN,\spr)\mapsto(\clC^\infty(\mX,\mN),\Sh)\) is a functor \(\Mfd^{\mathrm{op}}_{\mathrm{cpt}}\times\Spr_{\mathrm{fin}}\to\Spr\). In particular, \(\Diff(\mX)\) acts from the right on \(\Mp\) by spray automorphisms, \(f\cdot\varphi=f\circ\varphi\) (reparametrization), the group of automorphisms of \((\mN,\spr)\) acts by \(h\cdot f=h\circ f\), restriction to a compact submanifold \(\mX'\subseteq \mX\) without boundary is a spray morphism, and \(\clC^\infty(\mX,\mN_1\times \mN_2)\cong\clC^\infty(\mX,\mN_1)\times \clC^\infty(\mX,\mN_2)\) in \(\Spr\) via \(g\mapsto(\pr_1\circ g,\pr_2\circ g)\).
\end{corollary}
\begin{proof}
The map \(\iota^*\) is smooth because its adjoint \((g,x')\mapsto\ev(g,\iota(x'))\) is smooth by \Cref{fact:evaluation} of \cref{sec:mapfacts}; \(\ev_{x'}\circ\iota^*=\ev_{\iota(x')}\) is a spray morphism, so \Cref{II:thm:detect} applies. The remaining statements follow from this, \Cref{II:cor:target}, and \Cref{II:prop:prod}.
\end{proof}

Let \(\Fl^\spr\colon\aset{D}\to\Tg \mN\) be the maximal geodesic flow of \(\spr\), where \(\aset{D}\subseteq\R\times\Tg \mN\) is open. For \(v\in\Tg\mN\) with \((1,v)\in\aset{D}\), we put \(\exp^\spr(v):=\Pi_\mN\bigl(\Fl^\spr_1(v)\bigr)\). The exponential map \(\exp^{\Sh}\) of \(\Sh\) is defined in the same way from the maximal geodesic flow \(\Fl^{\Sh}\) of \(\Sh\), which is constructed in \cref{II:prop:geod:c} below.

\begin{proposition}[Geodesics, Flow, and Exponential Map]\label[proposition]{II:prop:geod}
The pointwise spray \(\Sh\) has the following properties.
\begin{statements}[alpha]
\item\label{II:prop:geod:a} A smooth curve \(c\colon I\to\Mp\) is a geodesic of \(\Sh\) if and only if \(c_x:=\ev_x\circ c\) is a geodesic of \(\spr\) for every \(x\in \mX\).
\item\label{II:prop:geod:b} Two geodesics of \(\Sh\) on an interval \(I\ni0\) with the same initial velocity coincide. Hence \(\Sh\) has property \textup{(U)} of \cref{sec:sprays}.
\item\label{II:prop:geod:c} The set
\[
\widehat{\aset{D}}:=\{(t,\zs)\in\R\times\Tg\Mp:(t,\zs(x))\in\aset{D}\ \forall x\in\mX\}
\]
is the maximal flow domain of \(\Sh\). It is open, and \(\Fl^{\Sh}\colon\widehat{\aset{D}}\to\Tg\Mp\), \(\Fl^{\Sh}_t(\zs)=\Fl^\spr_t\circ\zs\), is smooth. For each \(\zs\in\Tg\Mp\), the curve \(t\mapsto\Pi_\mN\circ\Fl^\spr_t\circ\zs\), defined on \(I_\zs:=\{t\in\R:(t,\zs)\in\widehat{\aset{D}}\}\), is the geodesic of \(\Sh\) with initial velocity \(\zs\), and every geodesic of \(\Sh\) defined on an open interval containing \(0\) is a restriction of one of these.
\item\label{II:prop:geod:d} The exponential map of \(\Sh\) is \(\exp^{\Sh}(\zs)={\exp^\spr}\circ\zs\), defined and smooth on the open set \(\{\zs:\zs(\mX)\subseteq\aset{O}\}\), \(\aset{O}\subseteq\Tg \mN\) the domain of \(\exp^\spr\).
\end{statements}
\end{proposition}
\begin{proof}
	We first characterize geodesics of \(\Sh\) pointwise, deduce uniqueness from this, then construct the geodesic flow, and finally obtain the exponential map by evaluating this flow at time \(1\) and projecting to the base.
	
	We begin with \itemref{II:prop:geod:a}. The chain rule gives \(\Tg\ev_x(c')=c_x'\) and \(\Tg(\Tg\ev_x)(c'')=c_x''\). Moreover, \cref{I:prop:main} gives \(\Tg(\Tg\ev_x)\Sh(c')=\spr(c_x')\). Since the maps \(\Tg(\Tg\ev_x)\) separate points (\cref{II:lem:inj}), \(c''=\Sh(c')\) holds if and only if \(c_x''=\spr(c_x')\) holds for every \(x\in\mX\). This proves \itemref{II:prop:geod:a}. Next, we deduce \itemref{II:prop:geod:b} from \itemref{II:prop:geod:a}. Let \(c,\tilde c\) be geodesics of \(\Sh\) on \(I\ni0\) with the same initial velocity. By \itemref{II:prop:geod:a}, \(c_x,\tilde c_x\) are geodesics of \(\spr\) with the same initial velocity for every \(x\). Finite-dimensional ODE uniqueness then gives \(c_x=\tilde c_x\) for every \(x\). Since evaluation maps separate points of \(\Mp\), it follows that \(c=\tilde c\). This proves \itemref{II:prop:geod:b}.
	
	We now turn to the flow. Recall that the maximal flow domain of a spray consists of the pairs \((t,v)\) for which the geodesic with initial velocity \(v\) is defined on some open interval containing \(0\) and \(t\); by \itemref{II:prop:geod:b} this is well defined for \(\Sh\), and by finite-dimensional ODE theory for \(\spr\). Put \(I_v:=\{t\in\R:(t,v)\in\aset{D}\}\) for \(v\in\Tg \mN\). By maximality of the finite-dimensional geodesic flow, \(I_v\) is an open interval containing \(0\), and for every geodesic \(\gamma\colon J\to\mN\) of \(\spr\) with \(\gamma'(0)=v\) one has \(J\subseteq I_v\) and \(\gamma(t)=\Pi_\mN\circ\Fl^\spr_t(v)\) for all \(t\in J\). First we show that \(\widehat{\aset{D}}\) is open. Its complement is the projection along the compact factor \(\mX\) of the closed set
	\[
	\{(t,\zs,x):(t,\zs(x))\notin\aset{D}\}\subseteq\R\times\Tg\Mp\times \mX,
	\]
	so \(\widehat{\aset{D}}\) is open. Hence, for every \(\zs\in\Tg\Mp\),
	\[
	I_\zs=\{t\in\R:(t,\zs)\in\widehat{\aset{D}}\}=\bigcap_{x\in\mX}I_{\zs(x)}
	\]
	is an open interval containing \(0\). Having established the domain, we next show that \(\Fl^{\Sh}\) is smooth. The adjoint of \(\Fl^{\Sh}\) is
	\[
	(t,\zs,x)\longmapsto\Fl^\spr(t,\ev(\zs,x)),
	\]
	which is smooth on \(\widehat{\aset{D}}\times\mX\) by \cite[Lemma~2.16(a)]{Sch}. The exponential law therefore gives smoothness of \(\Fl^{\Sh}\).

	We show that, for each \(\zs\in\Tg\Mp\), the curve \(t\mapsto\Fl^{\Sh}_t(\zs)=\Fl^\spr_t\circ\zs\) is an integral curve of \(\Sh\) on \(I_\zs\). Let \(t\in I_\zs\). Using \(\Tg\ev_x(\Fl^{\Sh}_t(\zs))=\Fl^\spr_t(\zs(x))\) and \cref{I:prop:main}, we have, for every \(x\in\mX\),
	\[
	\Tg(\Tg\ev_x)\Bigl(\frac{\dd}{\dd t}\Fl^{\Sh}_t(\zs)\Bigr)
	=\frac{\dd}{\dd t}\Fl^\spr_t(\zs(x))
	=\spr\bigl(\Fl^\spr_t(\zs(x))\bigr)
	=\spr\bigl(\Tg\ev_x(\Fl^{\Sh}_t(\zs))\bigr)
	=\Tg(\Tg\ev_x)\bigl(\Sh(\Fl^{\Sh}_t(\zs))\bigr).
	\]
	Since the maps \(\Tg(\Tg\ev_x)\) separate points (\cref{II:lem:inj}), we obtain
	\[
	\frac{\dd}{\dd t}\Fl^{\Sh}_t(\zs)=\Sh\bigl(\Fl^{\Sh}_t(\zs)\bigr),
	\]
	so \(t\mapsto\Fl^{\Sh}_t(\zs)\) is an integral curve of \(\Sh\) on \(I_\zs\). Since \(\Tg\Pi_\Mp\circ\Sh=\id_{\Tg\Mp}\), the curve
	\[
	c_\zs(t):=\Pi_\Mp\bigl(\Fl^{\Sh}_t(\zs)\bigr)=\Pi_\mN\circ\Fl^\spr_t\circ\zs
	\]
	has velocity \(c_\zs'(t)=\Fl^{\Sh}_t(\zs)\) and satisfies \(c_\zs''=\Sh\circ c_\zs'\); thus \(c_\zs\) is a geodesic of \(\Sh\) on \(I_\zs\) with initial velocity \(c_\zs'(0)=\Fl^{\Sh}_0(\zs)=\zs\).

	It remains to prove maximality of \(I_\zs\). Let \(c\colon I\to\Mp\), on an open interval \(I\ni0\), be a geodesic of \(\Sh\) with \(c'(0)=\zs\). By \itemref{II:prop:geod:a}, for every \(x\in\mX\) the curve \(c_x=\ev_x\circ c\) is a geodesic of \(\spr\) with
	\[
	c_x'(0)=\Tg\ev_x(c'(0))=\Tg\ev_x(\zs)=\zs(x).
	\]
	By maximality of the finite-dimensional geodesic flow, \(I\subseteq I_{\zs(x)}\) and \(c_x(t)=\Pi_\mN\circ\Fl^\spr_t(\zs(x))\) for all \(t\in I\). Since this holds for every \(x\in\mX\),
	\[
	I\subseteq\bigcap_{x\in\mX}I_{\zs(x)}
	=\{t\in\R:(t,\zs)\in\widehat{\aset{D}}\}=I_\zs,
	\]
	and evaluation at all \(x\in\mX\) separates points of \(\Mp\), so \(c(t)=\Pi_\mN\circ\Fl^\spr_t\circ\zs\) for all \(t\in I\). Thus every geodesic of \(\Sh\) with initial velocity \(\zs\) is a restriction of \(c_\zs\) to an interval contained in \(I_\zs\). Combining this with the existence of \(c_\zs\) on \(I_\zs\) proved above, \(I_\zs\) is the maximal existence interval of the geodesic with initial velocity \(\zs\), and \(\widehat{\aset{D}}\) is the maximal flow domain of \(\Sh\). Together with the smoothness of \(\Fl^{\Sh}\), this proves \itemref{II:prop:geod:c}.
	Finally, the formula in \itemref{II:prop:geod:d} is the case \(t=1\) of the flow formula in \itemref{II:prop:geod:c}. Its domain is open by the same compactness argument, and smoothness follows from the exponential law.
\end{proof}
\begin{remark}\label[remark]{II:rem:existence}
Vector fields on a Fr\'echet manifold need not have flows, and geodesics with given initial velocity and parallel transport need not exist for a general spray. For example, let \(\spE=\clC^\infty(\Sph^1)\) be the space of smooth \(1\)-periodic functions on \(\R\). The continuous symmetric bilinear map
\[
\B\bigl((a,u),(b,w)\bigr):=\bigl(0,\,-\tfrac12(a\,w_{xx}+b\,u_{xx})\bigr),
\qquad (a,u),(b,w)\in\R\times\spE,
\]
which does not depend on the base point, defines a spray on \(\R\times\spE\). Put \(u_0(x):=\sum_{n\in\Z}e^{-\lvert n\rvert}e^{2\cpi inx}\), so that \(u_0\in\spE\). If \((r,f)\) is a geodesic of this spray with initial velocity \((1,u_0)\), then \(r'=1\), and \(u:=f_t\) satisfies the backward heat equation \(u_t=-u_{xx}\) with \(u(0,\cdot)=u_0\). Hence the \(n\)-th Fourier coefficient of \(u(t,\cdot)\) is \(e^{4\cpi^2n^2t-\lvert n\rvert}\), which is unbounded in \(n\) for every \(t>0\). Since the Fourier coefficients of a smooth function are bounded, no such geodesic exists on an open interval containing \(0\). Similarly, a parallel vector field \((b,w)\) along the curve \(t\mapsto(t,0)\) with initial value \((0,u_0)\) satisfies \(w_t=-\tfrac12w_{xx}\), so it does not exist on any such interval.

For the pointwise spray \(\Sh\), the flow is obtained pointwise from the finite-dimensional flow of \(\spr\), and the exponential law gives its smoothness. Uniqueness follows because evaluation maps separate points (\cref{I:prop:main,II:lem:inj}).
\end{remark}

Let \(\aset{O}\subseteq\Tg \mN\) be the (open) domain of \(\exp^\spr\), and put \(\theta:=(\Pi_\mN,\exp^\spr)\colon\aset{O}\to \mN\times \mN\). For \(y\in\mN\), put \(\exp_y:=\exp^\spr|_{\Tg_y\mN\cap\aset{O}}\). We call \(v\in\Tg_y\mN\cap\aset{O}\) \emph{conjugate} if \(\Tg_v\exp_y\) is not invertible. The proof of the next proposition shows that this holds if and only if \(\theta\) is not a local diffeomorphism at \(v\).

\needspace{4\baselineskip}
\begin{proposition}[Exponential Map and Conjugate Vectors]\label[proposition]{II:prop:conj}
The following hold.
\begin{statements}[alpha]
\item\label{II:prop:conj:a} Let \(h\colon\mV\to \mW\) be a smooth map between manifolds of the same finite dimension and \(\zs\in \clC^\infty(\mX,\mV)\). Then \(h_*\colon\clC^\infty(\mX,\mV)\to \clC^\infty(\mX,\mW)\) is a local diffeomorphism at \(\zs\) if and only if \(h\) is a local diffeomorphism at \(\zs(x)\) for every \(x\in \mX\).
\item\label{II:prop:conj:b} Let \(\zs\in\Tg\Mp\) with \(\zs(\mX)\subseteq\aset{O}\), and put \(g:=\Pi_\Mp\zs\). The following are equivalent:
\begin{enumerate}[label=\textup{(\roman*)}, ref=\textup{(\roman*)}, leftmargin=2.2em]
	\item\label{II:prop:conj:b:i} \(\theta_*=(\Pi_\Mp,\exp^{\Sh})\) is a local diffeomorphism at \(\zs\);
	\item\label{II:prop:conj:b:ii} \(\exp^{\Sh}|_{\Tg_g\Mp}\) is a local diffeomorphism at \(\zs\);
	\item\label{II:prop:conj:b:iii} no \(\zs(x)\), \(x\in \mX\), is a conjugate vector.
\end{enumerate}
\end{statements}
\end{proposition}
\begin{proof}
	We first show that pointwise invertibility is necessary, then prove sufficiency by constructing a local inverse of \(h_*\) near \(\zs\). Finally, we apply the result to conjugate vectors.
	
	We begin with necessity. We have \(\Tg_\zs h_*(\zeta)=\Tg h\circ\zeta\). A local diffeomorphism has a bijective tangent map (chain rule for a local inverse), so \(\Tg_\zs h_*\colon\Gamma(\zs^*\Tg \mV)\to\Gamma((h\circ\zs)^*\Tg \mW)\) is onto. Given \(x\in \mX\) and \(w\in\Tg_{h(\zs(x))}\mW\), choose, with a bump function, a section \(\sigma\) of \((h\circ\zs)^*\Tg \mW\) with \(\sigma(x)=w\), and \(\zeta\) with \(\Tg h\circ\zeta=\sigma\); then \(\Tg h(\zeta(x))=w\). So \(\Tg_{\zs(x)}h\) is onto, hence bijective since the dimensions agree, and \(h\) is a local diffeomorphism at \(\zs(x)\) by the finite-dimensional inverse function theorem.
	
	Conversely, we prove sufficiency and construct the local inverse. Let \(K=\zs(\mX)\). The manifolds \(\mV,\mW\) are second countable, Hausdorff, and locally compact, hence regular; by Urysohn's metrization theorem they are metrizable. Fix metrics \(d_\mV,d_\mW\) inducing their topologies, and let \(\mathcal{B}_\mV,\mathcal{B}_\mW\) denote their open balls. Let \(\Omega\supseteq K\) be an open set on which \(h\) is a local diffeomorphism; then \(h|_\Omega\) is an open map. Choose \(\varepsilon>0\) such that \(\mathcal{B}_\mV(k,\varepsilon)\subseteq\Omega\) and \(h\) is injective on \(\mathcal{B}_\mV(k,\varepsilon)\) for every \(k\in K\). The first requirement can be met because \(K\) is compact. For the second, suppose otherwise; then there are \(k_n\in K\) and \(a_n\ne b_n\) in \(\mathcal{B}_\mV(k_n,1/n)\) with \(h(a_n)=h(b_n)\). After passing to a subsequence, \(k_n\to k\in K\), so \(a_n,b_n\to k\), which contradicts the injectivity of \(h\) near \(k\).
	
	Next, we show that the images of these balls contain balls of uniform size. We claim that there is \(\delta>0\) with \(\mathcal{B}_\mW(h(k),\delta)\subseteq h(\mathcal{B}_\mV(k,\varepsilon))\) for all \(k\in K\). If not, there are \(k_n\in K\) and \(w_n\notin h(\mathcal{B}_\mV(k_n,\varepsilon))\) with \(d_\mW(w_n,h(k_n))<1/n\). After passing to a subsequence, \(k_n\to k\in K\), hence \(w_n\to h(k)\). As \(h|_\Omega\) is open, \(h(\mathcal{B}_\mV(k,\varepsilon/2))\supseteq \mathcal{B}_\mW(h(k),\delta')\) for some \(\delta'>0\). For large \(n\) we have \(d_\mV(k_n,k)<\varepsilon/2\), so \(\mathcal{B}_\mV(k,\varepsilon/2)\subseteq \mathcal{B}_\mV(k_n,\varepsilon)\), and \(w_n\in \mathcal{B}_\mW(h(k),\delta')\); hence \(w_n\in h(\mathcal{B}_\mV(k_n,\varepsilon))\), a contradiction.
	
	We now define a map \(\ell\), which will be the local inverse of \(h_*\). Let \[\aset{W}_\delta=\{g\in \clC^\infty(\mX,\mW):d_\mW(g(x),h(\zs(x)))<\delta\ \forall x\},\] a \(\clC^0\)-open and therefore open subset of \(\clC^\infty(\mX,\mW)\) containing \(h_*\zs\). For \(g\in\aset{W}_\delta\) and \(x\in \mX\), the claim and the injectivity of \(h\) on \(\mathcal{B}_\mV(\zs(x),\varepsilon)\) give exactly one point \(\ell(g)(x)\in \mathcal{B}_\mV(\zs(x),\varepsilon)\) with \(h(\ell(g)(x))=g(x)\).
	
	We now show that \(\ell\) is smooth. Let \((g_0,x_0)\in\aset{W}_\delta\times \mX\) and \(a=\ell(g_0)(x_0)\), so \(d_\mV(a,\zs(x_0))<\varepsilon\), and let \(h_a\) be a local inverse of \(h\) at \(a\), defined on an open neighbourhood of \(h(a)=g_0(x_0)\). By continuity of \(\ev\colon\clC^\infty(\mX,\mW)\times \mX\to \mW\) and of \(h_a\), \(\zs\), for \((g,x)\) close to \((g_0,x_0)\) the point \(h_a(g(x))\) is defined and
	\[
		d_\mV(h_a(g(x)),\zs(x))
		\le d_\mV(h_a(g(x)),a)+d_\mV(a,\zs(x_0))+d_\mV(\zs(x_0),\zs(x))
		<\varepsilon .
\]
	Since \(h(h_a(g(x)))=g(x)\), uniqueness gives \(\ell(g)(x)=h_a(\ev(g,x))\) near \((g_0,x_0)\). Hence the adjoint \(\ell^\wedge\) is smooth, and \(\ell\colon\aset{W}_\delta\to \clC^\infty(\mX,\mV)\) is smooth by the exponential law.
	
	It remains to show that \(\ell\) is a local inverse of \(h_*\). By construction, \(h_*\circ\ell=\id _{\aset{W}_\delta}\). By uniform continuity of \(h\) on a compact neighbourhood of \(K\), with respect to \(d_\mV\) and \(d_\mW\), there is \(\rho\in(0,\varepsilon]\) such that \(\aset{U}_\rho=\{\eta\in\clC^\infty(\mX,\mV):d_\mV(\eta(x),\zs(x))<\rho\ \forall x\}\) satisfies \(h_*(\aset{U}_\rho)\subseteq\aset{W}_\delta\). For \(\eta\in\aset{U}_\rho\), the point \(\eta(x)\in \mathcal{B}_\mV(\zs(x),\varepsilon)\) is mapped to \(h(\eta(x))\), so \(\ell(h_*\eta)=\eta\) by uniqueness. Thus \(h_*(\aset{U}_\rho)=\{g\in\aset{W}_\delta:\ell(g)\in\aset{U}_\rho\}\) is open, and \(h_*\colon\aset{U}_\rho\to h_*(\aset{U}_\rho)\) is a diffeomorphism with inverse \(\ell\). This proves sufficiency.
	
	We now apply this to conjugate vectors. Write \(\theta_*\colon\clC^\infty(\mX,\aset{O})\to \clC^\infty(\mX,\mN\times \mN)=\Mp\times\Mp\); under \(\Tg\Mp=\clC^\infty(\mX,\Tg \mN)\) it is \(\zs\mapsto(\Pi_\Mp\zs,\exp^{\Sh}\zs)\) by \cref{II:prop:geod:d}, and \(\dim\aset{O}=\dim(\mN\times \mN)\). Let \(v_0\in\Tg_{y_0}\mN\cap\aset{O}\). In charts of \(\mN\) around \(y_0\) and
	around \(\exp_{y_0}(v_0)\), the map \(\theta\) has the form
	\((y,v)\mapsto(y,e(y,v))\) with a smooth map \(e\), and its derivative at
	\((y,v)\) is
	\[
	(\dot y,\dot v)\longmapsto
	\bigl(\dot y,\ \Df_1e(y,v)\dot y+\Df_2e(y,v)\dot v\bigr),
	\]
	where \(\Df_1e\) and \(\Df_2e\) are the partial derivatives of \(e\) with respect
	to \(y\) and \(v\). This linear map is invertible if and only if \(\Df_2e(y,v)\)
	is invertible, and \(\Df_2e(y,v)\) is the local representative of
	\(\Tg_v\exp_y\). By the inverse function theorem, \(\theta\) is a local
	diffeomorphism at \(v\) if and only if \(\Tg_v\exp_y\) is invertible. Consequently, \itemref{II:prop:conj:b:i} and \itemref{II:prop:conj:b:iii} are equivalent by \itemref{II:prop:conj:a} with \(h=\theta\). To complete the proof, it remains to relate \itemref{II:prop:conj:b:ii} to \itemref{II:prop:conj:b:i} and \itemref{II:prop:conj:b:iii}. First, we show that \itemref{II:prop:conj:b:i} implies \itemref{II:prop:conj:b:ii}. If \(\lambda\) is a local inverse of \(\theta_*\) near \((g,\exp^{\Sh}\zs)\), then \(\eta\mapsto\lambda(g,\eta)\in\Tg_g\Mp\) is a local inverse of \(\exp^{\Sh}|_{\Tg_g\Mp}\) near \(\zs\).	Finally, we show that \itemref{II:prop:conj:b:ii} implies \itemref{II:prop:conj:b:iii}, that is, that conjugate vectors must be excluded. For \(\zeta\in\Gamma(g^*\Tg \mN)\) we have
	\[
	\Tg_\zs(\exp^{\Sh}|_{\Tg_g\Mp})(\zeta)(x)=\bigl(\Tg_{\zs(x)}\exp_{g(x)}\bigr)\zeta(x).
	\]
	As in the necessity argument for \itemref{II:prop:conj:a}, a bijective tangent map forces each \(\Tg_{\zs(x)}\exp_{g(x)}\) to be onto, hence invertible. Together with the previous equivalence of \itemref{II:prop:conj:b:i} and \itemref{II:prop:conj:b:iii}, this shows that \itemref{II:prop:conj:b:i}, \itemref{II:prop:conj:b:ii}, and \itemref{II:prop:conj:b:iii} are equivalent.
	\end{proof}

\subsection{Parallel transport and holonomy}
 A map on a closed interval \([a,b]\), or on a product of a manifold with one or more closed intervals, is called \emph{smooth} if it extends to a smooth map on an open neighbourhood of its domain. A \emph{piecewise-smooth} curve is a continuous curve \(c\) on \([a,b]\) for which there is a partition \(a=t_0<\dots<t_m=b\) such that every restriction \(c|_{[t_{i-1},t_i]}\) is smooth. The one-sided derivatives at the partition points are determined by the curve, independently of the chosen extensions; at the partition points we compose the transports along the successive segments. The exponential law applies to each extension and then, by restriction, to each segment, so the adjoint of \(c|_{[t_{i-1},t_i]}\) is smooth on \([t_{i-1},t_i]\times\mX\). For a smooth curve \(\alpha\) in \(\mN\), \(P^\mN_{\alpha;s\to t}\colon\Tg_{\alpha(s)}\mN\to\Tg_{\alpha(t)}\mN\) denotes parallel transport along \(\alpha\).

\begin{definition}[Automorphism Bundle and Gauge Group]\label[definition]{II:def:gauge}
Let \(E\to\mX\) be a smooth vector bundle of finite rank, and let \(\operatorname{End}(E)\to\mX\) be the vector bundle whose fibre at \(x\) is \(\operatorname{End}(E_x)\). The \emph{automorphism bundle} of \(E\) is
\[
\operatorname{Aut}(E):=\bigsqcup_{x\in\mX}\GL(E_x)
=\{A\in\operatorname{End}(E):A\text{ is invertible on its fibre}\}.
\]
Here \(\GL\) denotes the general linear group. The total space of \(\operatorname{Aut}(E)\) is open in \(\operatorname{End}(E)\), and \(\operatorname{Aut}(E)\) is a bundle of Lie groups, with composition and inversion as smooth fibre bundle maps. Its group of smooth sections under pointwise composition,
\[
\Gaugegr(E):=\Gamma\bigl(\operatorname{Aut}(E)\bigr),
\qquad
(A\cdot C)(x):=A(x)\circ C(x),
\]
is called the \emph{gauge group} of \(E\). For \(E=g^*\Tg\mN\) we abbreviate \(\Gaugegr_g:=\Gaugegr(g^*\Tg\mN)\).
\end{definition}

\begin{lemma}[The Gauge Group and Its Action on Sections]\label[lemma]{II:lem:gauge}
The set \(\Gaugegr(E)\) is a group under pointwise composition, with identity \(x\mapsto\id_{E_x}\) and inverse \(A^{-1}(x):=A(x)^{-1}\). It acts on \(\Gamma(E)\) by
\[
(A\cdot\sigma)(x):=A(x)\sigma(x),
\]
and every \(A\in\Gaugegr(E)\) acts by a continuous linear automorphism of \(\Gamma(E)\). The resulting homomorphism \(\Gaugegr(E)\to\GL(\Gamma(E))\) is injective.
\end{lemma}
\begin{proof}
In a local bundle trivialization, \(\operatorname{Aut}(E)\) corresponds to the open set \(\GL(n,\R)\subseteq\operatorname{End}(\R^n)\); hence it is open in \(\operatorname{End}(E)\), and composition and inversion are smooth fibre bundle maps. Smoothness of a section and of these fibre maps shows that \(A\cdot C\) and \(A^{-1}\) are again smooth sections. Composition of linear maps is associative, \(x\mapsto\id_{E_x}\) is a smooth
section, and \(A(x)\circ A(x)^{-1}=\id_{E_x}=A(x)^{-1}\circ A(x)\) for every
\(x\in\mX\). Hence \(\Gaugegr(E)\) is a group under pointwise composition, with
identity \(x\mapsto\id_{E_x}\) and inverse \(A^{-1}(x)=A(x)^{-1}\). For \(A\in\Gaugegr(E)\), the map \(\sigma\mapsto A\cdot\sigma\) is the superposition operator associated with a smooth fibre-preserving map, so it is smooth, hence continuous, by \Cref{fact:superposition}. It is fibrewise linear and has continuous inverse \(\sigma\mapsto A^{-1}\cdot\sigma\). Finally, if \(A\cdot\sigma=\sigma\) for every smooth section \(\sigma\), multiplying local sections by bump functions shows that \(A(x)\) is the identity on every fibre. Thus the representation on \(\Gamma(E)\) is faithful.
\end{proof}

We use the notions of \cref{sec:sprays} for vector fields along smooth curves
\(c\colon I\to\Mp\). For
\(g\in\Mp\), we identify the gauge group \(\Gaugegr_g\) with its image in
\(\GL\bigl(\Gamma(g^*\Tg \mN)\bigr)\).

\begin{proposition}[Parallel Transport]\label[proposition]{II:prop:pt}
	Let \(c\colon I\to\Mp\) be a smooth curve, \(I\) an open interval,
	\([0,1]\subseteq I\). For \(\eta_0\in\Tg_{c(0)}\Mp\) there is a unique parallel
	vector field \(\eta\colon I\to\Tg\Mp\) along \(c\) with \(\eta(0)=\eta_0\); it is given
	pointwise by \(\eta(t)(x)=P^\mN_{c_x;0\to t}\bigl(\eta_0(x)\bigr)\). Thus
	parallel transport \(P_c\colon\Tg_{c(0)}\Mp\to\Tg_{c(1)}\Mp\) exists and is a
	continuous linear isomorphism.
	
	\medskip\noindent If \(c\) is a loop at \(g\in\Mp\), then
	\(x\mapsto P^\mN_{c_x;0\to1}\) is an element of the gauge group \(\Gaugegr_g\), and it induces \(P_c\).
\end{proposition}
\begin{proof}
	By \cref{I:prop:connection}, the connection map is \(\cK_\Mp=\eulK_\mN^{-1}\circ(\cK_\mN)_*\circ\eulZ\), so a vector field \(\eta\) along \(c\) is parallel if and only if \(\eta_x:=\Tg\ev_x\circ\eta\) is parallel along \(c_x\) for every \(x\in\mX\). Thus the condition of being parallel reduces to a pointwise equation. For each \(x\), this is a linear ODE on \(\mN\) along the smooth curve \(c_x\). It is solvable on all of \(I\), and its solution is smooth in \((t,x)\) and linear in \(\eta_0(x)\), by smooth dependence of linear ODEs on parameters.
	
	Consequently, the adjoint of \(\eta\) is smooth, so \(\eta\) is a smooth curve in \(\clC^\infty(\mX,\Tg \mN)=\Tg\Mp\). Uniqueness holds because it holds pointwise. Moreover, the family \(x\mapsto P^\mN_{c_x;0\to1}\in\Iso(\Tg_{c(0)(x)}\mN,\Tg_{c(1)(x)}\mN)\) is smooth, that is, a smooth vector bundle isomorphism \(c(0)^*\Tg \mN\to c(1)^*\Tg \mN\) over \(\mX\). A smooth bundle isomorphism induces a continuous linear isomorphism of the spaces of smooth sections, with inverse induced by the inverse bundle map, and this isomorphism is \(P_c\).
	
	It remains to treat the case of a loop. If \(c\) is a loop at \(g\), then \(x\mapsto\Phi_x:=P^\mN_{c_x;0\to1}\in\GL(\Tg_{g(x)}\mN)\) is a smooth section of \(\mathrm{Aut}(g^*\Tg \mN)\), that is, an element of \(\Gaugegr_g\). It is the unique section inducing \(P_c\), because a bundle map over \(\mX\) is determined by its action on sections.
\end{proof}
\begin{lemma}[The Holonomy Group]\label[lemma]{II:lem:holonomy-group}
Let \(g\in\Mp\). For a piecewise-smooth loop \(c\colon[0,1]\to\Mp\) at \(g\), let \(P_c\) be the composition of the parallel transports along its successive smooth segments. The set \(\mathrm{Hol}_g(\Mp,\Sh)\) of all \(P_c\) is a subgroup of \(\Gaugegr_g\), called the \emph{holonomy group} of \(\Sh\) at \(g\).
\end{lemma}
\begin{proof}
For each smooth segment \(c|_{[t_{i-1},t_i]}\), after an affine reparametrization, \cref{II:prop:pt} applies to a smooth extension of the segment. The resulting transport is independent of the extension: two extensions give solutions of the same linear parallel-transport ODE on the segment, with the same initial value. Put
\[
P_c:=P_{c;[t_{m-1},t_m]}\circ\cdots\circ P_{c;[0,t_1]}.
\]
Each factor is induced by a smooth bundle isomorphism, so \(P_c\) is induced by a smooth bundle automorphism of \(g^*\Tg\mN\), hence by an element of \(\Gaugegr_g\). Refining the partition does not change \(P_c\): uniqueness for the linear ODE gives the product along subsegments, and any two partitions have a common refinement. Parallel transport along the constant loop is the identity. After affine reparametrization, concatenation gives products and reversal gives inverses, and the resulting loops are again piecewise smooth. Hence the set is a subgroup of \(\Gaugegr_g\).
\end{proof}

\begin{remark}
For a general Fr\'echet space \(\spF\), the group \(\GL(\spF)\) need not be a Lie group. On \(\Mp\) the holonomy lies in the gauge group \(\Gaugegr_g\), a group of sections of a bundle of finite-dimensional Lie groups over a compact base. We use only the inclusion of subgroups \(\mathrm{Hol}_g\subseteq\Gaugegr_g\) and no Lie group structure on either group.
\end{remark}

\begin{definition}[Round Sphere and Its Geodesic Spray]\label[definition]{II:def:round}
The \emph{unit round sphere} is
\[
\Sph^n:=\{y\in\R^{n+1}:\lvert y\rvert=1\},
\]
equipped with the \emph{round metric} \(g^{\mathrm{round}}_y(v,w):=\langle v,w\rangle_{\R^{n+1}}\) for \(v,w\in\Tg_y\Sph^n\), that is, the Riemannian metric induced by the Euclidean metric on \(\R^{n+1}\). Its \emph{geodesic spray} is the spray associated with the Levi-Civita connection of this metric; in particular, parallel transport preserves the metric and the standard orientation of \(\Sph^n\) (as the boundary of the unit ball).
\end{definition}

Before stating the next lemma, we fix its setting. Let \(n\ge2\), and let
\(\Sph^n\subseteq\R^{n+1}\) be the unit sphere with its round metric and
Levi-Civita connection, as in \cref{II:def:round}. We fix a base point
\(o\in\Sph^n\), at which all loops below start and end. The tangent space
\(\Tg_o\Sph^n\) is the orthogonal complement \(o^\perp\subseteq\R^{n+1}\), and we
identify \(\SO(\Tg_o\Sph^n)\cong\SO(n)\) with the stabilizer of \(o\) in
\(\SO(n+1)\).

Let \(\gamma\colon\Sph^1\times[0,1]\to\Sph^n\) be a continuous map with
\(\gamma(x,0)=\gamma(x,1)=o\) for all \(x\in\Sph^1\). Then, for each
\(x\in\Sph^1\), the curve \(\gamma_x:=\gamma(x,\cdot)\) is a loop at \(o\). We
assume that there is a partition \(0=t_0<\dots<t_m=1\) such that the
restriction of \(\gamma\) to each strip \(\Sph^1\times[t_{i-1},t_i]\) is
smooth; thus it extends
smoothly to \(\Sph^1\times(t_{i-1}-\varepsilon_i,t_i+\varepsilon_i)\) for some
\(\varepsilon_i>0\). For \(x\in\Sph^1\), let \(h(x)\in\SO(\Tg_o\Sph^n)\) denote
the parallel transport along \(\gamma_x\) from \(t=0\) to \(t=1\).

\begin{lemma}[Holonomy along \texorpdfstring{\(\Sph^1\)}{S1}-Families of Loops in a Round Sphere]\phantomsection
	\label[lemma]{lem:sphere}
	In the setting above, \(h\colon\Sph^1\to\SO(\Tg_o\Sph^n)\cong\SO(n)\) is a
	continuous loop. Moreover, the following hold.
	\begin{statements}[alpha]
		\item\label{lem:sphere:a} The loop \(h\) is null-homotopic in \(\SO(n+1)\).
		\item\label{lem:sphere:b} If \(n=2\), the winding number of \(h\), that is,
		its class in \(\pi_1(\SO(2))\cong\Z\), is even.
		\item\label{lem:sphere:c} If \(n\ge3\), the loop \(h\) is null-homotopic in
		\(\SO(n)\).
	\end{statements}
\end{lemma}
\begin{proof}
	We first show that parallel transport along each curve \(\gamma_x\) is given by a family of rotations \(R_x(t)\in\SO(n+1)\). We then use this family to build a homotopy and prove \itemref{lem:sphere:a}. Finally, a fundamental-group computation gives \itemref{lem:sphere:b} and \itemref{lem:sphere:c}.
	
	Write \(\gamma_x(t)=\gamma(x,t)\) and let \(\gamma_x'\) be its derivative (it exists except at the finitely many \(t_i\), where we use the one-sided derivatives). For a hypersurface the Levi-Civita covariant derivative of a tangent vector field along a curve is the tangential component of its derivative in \(\R^{n+1}\). A tangent field \(V\) along \(\gamma_x\) is therefore parallel if and only if \(V'\) is normal, that is, \(V'=\lambda\gamma_x\); since \(\langle V,\gamma_x\rangle=0\) gives \(\langle V',\gamma_x\rangle=-\langle V,\gamma_x'\rangle\), this reads
	\[
	V'=-\langle V,\gamma_x'\rangle\,\gamma_x .
	\]
	
	Next, we construct the rotations. Let \(\Omega_x(t)=\gamma_x'\gamma_x\transp-\gamma_x\gamma_x'{}\transp\), a skew-symmetric \((n+1)\times(n+1)\) matrix (here \(A\transp\) denotes the transpose of a matrix \(A\)), piecewise continuous in \(t\) and continuous in \((x,t)\) on each piece. Let \(R_x(t)\) be the solution of the linear equation \(R'=\Omega_xR\), \(R(0)=\Imat_{n+1}\) (solved successively on \([t_{i-1},t_i]\); it is continuous in \(t\)). Because \(\Omega_x\) is skew-symmetric, \((R\transp R)'=R\transp (\Omega_x\transp+\Omega_x)R=0\), so \(R_x(t)\in\Ogr(n+1)\), and by continuity in \(t\) and \(R_x(0)=\Imat_{n+1}\), \(R_x(t)\in\SO(n+1)\). We now show that \(R_x(t)\) realizes parallel transport. Using \(|\gamma_x|=1\) and \(\langle\gamma_x',\gamma_x\rangle=0\) gives \(\Omega_x\gamma_x=\gamma_x'\). Thus \(\gamma_x\) and \(t\mapsto R_x(t)\gamma_x(0)\) solve \(y'=\Omega_xy\) with the same initial value, and \(R_x(t)\,o=\gamma_x(t)\). For \(V_0\perp o\), orthogonality of \(R_x(t)\) makes \(V(t)=R_x(t)V_0\) tangent along \(\gamma_x\), and
	\begin{align*}
		V'=\Omega_xV
		&=\gamma_x'\langle\gamma_x,V\rangle-\gamma_x\langle\gamma_x',V\rangle\\
		&=-\langle V,\gamma_x'\rangle\gamma_x .
	\end{align*}
	Hence \(V\) is parallel. Thus parallel transport along \(\gamma_x\) from \(\gamma_x(0)\) to \(\gamma_x(t)\) is \(R_x(t)|_{o^\perp}\). In particular, \(\rho(x):=R_x(1)\in\SO(n+1)\) fixes \(o\), and \(h(x)=\rho(x)|_{o^\perp}\).
	
	With this description of \(h\), we turn to the homotopy and prove \itemref{lem:sphere:a}. The map \((x,s)\mapsto R_x(s)\) is continuous on \(\Sph^1\times[0,1]\): on each strip \(\Sph^1\times[t_{i-1},t_i]\) the coefficient \(\Omega\) is continuous, and solutions of a linear equation depend continuously on the coefficient and on the initial value, which on the \(i\)th strip is the (continuous) terminal value on the preceding strip. Hence \(H(x,s)=R_x(s)\) is a free homotopy in \(\SO(n+1)\) from the constant loop \(x\mapsto\Imat_{n+1}\) (\(s=0\)) to \(\rho\) (\(s=1\)). In particular, \(\rho\), hence \(h\), is a continuous loop and null-homotopic in \(\SO(n+1)\). This proves \itemref{lem:sphere:a}.
	
	It remains to prove \itemref{lem:sphere:b} and \itemref{lem:sphere:c}. Let
	\(\iota\colon\SO(n)\to\SO(n+1)\) be the inclusion of the stabilizer of \(o\). By
	\itemref{lem:sphere:a}, the loop \(\iota\circ h\) is null-homotopic. In a
	connected topological group, a loop that is freely null-homotopic is also
	null-homotopic relative to its base point, because the free homotopy classes are
	the conjugacy classes of the fundamental group, which is abelian here. Hence
	\([h]\) lies in the kernel of the homomorphism
	\(\iota_*\colon\pi_1(\SO(n))\to\pi_1(\SO(n+1))\) induced by \(\iota\). We
	determine this kernel.
	
	The map \(\SO(n+1)\to\Sph^n\), \(A\mapsto Ao\), is a fibre bundle with fibre
	\(\SO(n)\). Its long exact homotopy sequence \cite[Theorem~4.41]{Hat02} contains
	\[
	\pi_2(\Sph^n)\to\pi_1(\SO(n))\xrightarrow{\ \iota_*\ }\pi_1(\SO(n+1))\to\pi_1(\Sph^n)=0 .
	\]
	If \(n\ge3\), then \(\pi_2(\Sph^n)=0\), so \(\iota_*\) is injective and
	\([h]=0\). This proves \itemref{lem:sphere:c}.
	
	If \(n=2\), then \(\iota_*\colon\pi_1(\SO(2))\cong\Z\to\pi_1(\SO(3))\) is
	surjective. The unit quaternions \(\Sph^3\) act by conjugation on the purely
	imaginary quaternions \(\R^3\). This action defines a two-fold covering
	\(\Sph^3\to\SO(3)\) with kernel \(\{\pm1\}\). Since \(\Sph^3\) is simply
	connected, \(\pi_1(\SO(3))\cong\Z/2\). Therefore the kernel of \(\iota_*\) is the
	subgroup \(2\Z\) of \(\Z\), and the winding number of \(h\) is even. This proves
	\itemref{lem:sphere:b}.
\end{proof}
\begin{example}\label[example]{II:ex:hol}
Take \(\mX=\Sph^1\) and \(\mN=\Sph^2\) with the round metric and its geodesic spray, and let \(g\) be constant with value \(o\). Let \(h\in\mathrm{Hol}_g(\Mp,\Sh)\). By the definition in \cref{II:lem:holonomy-group}, \(h=P_c\) for a loop \(c\colon[0,1]\to\Mp\) at \(g\) that is smooth on each segment \([t_{i-1},t_i]\) of a partition \(0=t_0<\dots<t_m=1\). Put \(\hat c(x,t):=c(t)(x)\) for \((x,t)\in\Sph^1\times[0,1]\) and \(\bund{E}:=g^*\Tg\mN\). Thus \(\bund{E}=\Sph^1\times\Tg_o\Sph^2\) and \(\hat c(x,0)=\hat c(x,1)=o\) for all \(x\). By \Cref{II:prop:pt}, applied on each segment as in the proof of \cref{II:lem:holonomy-group}, \(h(x)\) is the parallel transport of the round sphere along the loop \(t\mapsto\hat c(x,t)\); it preserves metric and orientation, so \(h\colon\Sph^1\to\SO(\Tg_o\Sph^2)\cong\SO(2)\). For this partition, the exponential law applies to an extension of every segment \(c|_{[t_{i-1},t_i]}\). Hence \(\hat c\) is continuous and smooth on each strip \(\Sph^1\times[t_{i-1},t_i]\), so \Cref{lem:sphere:b} applies: the winding number of \(h\) is even.

The loop \(x\mapsto\) (rotation by the angle \(2\cpi x\)) belongs to \(\clC^\infty(\Sph^1,\SO(\Tg_o\Sph^2))\) and has winding number \(1\), so it does not belong to \(\mathrm{Hol}_g\). This shows that \(\mathrm{Hol}_g\) is a proper subgroup of the loop group \(\clC^\infty(\Sph^1,\SO(2))\). It is also a proper subgroup of the gauge group \(\Gaugegr_g\): every \(h\in\mathrm{Hol}_g\) satisfies \(h(x)\in\SO(\Tg_o\Sph^2)\) for all \(x\in\Sph^1\), whereas the constant section \(x\mapsto2\id\) belongs to \(\Gaugegr_g\) and does not have this property. In particular,
\[
\Gaugegr_g=\clC^\infty(\Sph^1,\GL(\Tg_o\Sph^2))
\supseteq \clC^\infty(\Sph^1,\SO(\Tg_o\Sph^2))
\cong \clC^\infty(\Sph^1,\SO(2)),
\]
and every \(h\in\mathrm{Hol}_g(\Mp,\Sh)\) has even winding number (see \cref{lem:sphere}).
\end{example}

\begin{remark}\label[remark]{II:rem:hol}
(i) For \(\mN=\Sph^n\), \(n\ge3\), \(\mX=\Sph^1\), and constant \(g\) with value \(o\), every element \(h\) of the holonomy group \(\mathrm{Hol}_g\) is a null-homotopic loop in \(\SO(\Tg_o\Sph^n)\cong\SO(n)\), by \Cref{lem:sphere:c} (same identifications as in the example). Since \(\pi_1(\SO(3))\cong\Z/2\) and \(\pi_1(\SO(m))\to\pi_1(\SO(m+1))\) is an isomorphism for \(m\ge3\) (proof of \Cref{lem:sphere}), \(\pi_1(\SO(n))\cong\Z/2\), so there are smooth loops \(\Sph^1\to\SO(\Tg_o\Sph^n)\) that are not null-homotopic. Hence \(\mathrm{Hol}_g\) is a proper subgroup of \(\clC^\infty(\Sph^1,\SO(\Tg_o\Sph^n))\); it is also a proper subgroup of \(\Gaugegr_g\), because \(h(x)\in\SO(\Tg_o\Sph^n)\) for all \(h\in\mathrm{Hol}_g\) and \(x\in\Sph^1\), whereas \(x\mapsto2\id\) is an element of \(\Gaugegr_g\) without this property.

(ii) If \(c\) is a loop at \(g\) that is smoothly null-homotopic through loops based at \(g\), that is, there is a smooth map \(H\colon[0,1]\times[0,1]\times \mX\to \mN\) with \(H(0,t,x)=c(t)(x)\), \(H(1,t,x)=g(x)\), and \(H(s,0,x)=H(s,1,x)=g(x)\), then \(h_s:=P_{H(s,\cdot)}\) is a continuous path in \(\Gaugegr_g\) from \(P_c\) to \(\id\): the map \((s,x)\mapsto P^\mN_{H(s,\cdot,x);0\to1}\in\GL(\Tg_{g(x)}\mN)\) is smooth by smooth dependence of linear ODEs on parameters, so all its \(x\)-derivatives are uniformly continuous on the compact set \([0,1]\times \mX\), which implies that \(s\mapsto h_s\) is continuous for the \(\clC^\infty\)-topology of sections. So the holonomy along such a loop lies in the path component of the identity of \(\Gaugegr_g\).

(iii) The fact that the winding number in \Cref{lem:sphere:b} is even is classical; it also follows from the relation between holonomy and the Euler number, or from the Gauss--Bonnet theorem. In \Cref{II:ex:hol} we use this fact only to show that \(\mathrm{Hol}_g\) is a proper subgroup of the loop group \(\clC^\infty(\Sph^1,\SO(2))\).
\end{remark}

\section{Sprays on the universal covering group of \texorpdfstring{\(\Diff^+(\Sph^1)\)}{Diff+(S1)}}\label{sec:diff}
In this section, a prime on a function of \(x\) means the spatial derivative
\(\partial_x\), while subscripts \(t,x\) denote classical partial derivatives.

The group \(\Difl\) of lifts of orientation-preserving circle diffeomorphisms is a basic example of a Fr\'echet Lie group: it has a global chart \(f=\id+\psi\) on an open subset of \(\spE=\clC^\infty(\Sph^1)\). On \(\Difl\) we define a one-parameter family of sprays \(\spr_\lambda\) containing the flat spray (\(\lambda=0\)), the canonical spray of the Lie group \(\Difl\) (\(\lambda=1\)), and the geodesic spray of the right-invariant \(\clL^2\) metric (\(\lambda=-2\)), whose geodesics \(g\) have Eulerian velocities \(u=g_t\circ g^{-1}\) that solve the inviscid Burgers equation. We find a first integral, prove uniqueness, and determine the maximal existence intervals (\Cref{IV:prop:first}), and we determine which translations and evaluations are spray morphisms and when the inversion is one (\Cref{IV:prop:mor}). \Cref{lem:lift} records the lifting properties used to compare these constructions with mapping spaces on the circle. The proofs use the calculus of \Cref{sec:morph}, direct computation in the global chart, and the lifting properties of \Cref{lem:lift}.

\subsection{The chart and a family of sprays}\label{IV:sec:chart}
\noindent\textbf{Conventions.} We write \(\Sph^1=\R/\Z\). Let \(\spE=\clC^\infty(\Sph^1)\) (1-periodic functions) with the increasing seminorms \(\|\psi\|_n=\max_{j\le n}\sup|\psi^{(j)}|\), and
\[
U=\{\psi\in\spE:\ 1+\psi'>0\}\subseteq\spE\quad(\text{open}).
\]
The map \(\psi\mapsto\id +\psi\) identifies \(U\) with the group \(\Difl\) of all \emph{lifts} \(f\colon\R\to\R\), \(f(x+1)=f(x)+1\), \(f'>0\), of orientation-preserving circle diffeomorphisms. The group \(\Difl\) is the universal covering group of \(\Diff^+(\Sph^1)=\Difl/\Z\) (the kernel consists of the translations \(\id+m\), \(m\in\Z\)), so \(f\mapsto f-\id\) is a \emph{global chart of \(\Difl\)} with convex image \(U\), and \(\Difl\to\Diff^+(\Sph^1)\) is a covering homomorphism. For \(m\in\Z\) and \(f\in\Difl\), we have \((\id+m)\circ f=f+m=f\circ(\id+m)\). Hence, by \itemref{IV:prop:family:b} of \cref{IV:prop:family}, every spray \(\spr_\lambda\) defined below is invariant under the action \(f\mapsto f+m\) of the kernel \(\Z\) of the covering homomorphism \(\Difl\to\Diff^+(\Sph^1)\). It therefore induces a spray on \(\Diff^+(\Sph^1)\), and geodesics of the induced spray lift to geodesics of \(\Difl\). We work on \(\Difl\) and write \(f=\id +\psi\) for the point, \(f'=1+\psi'\), and \(\Tg\Difl=U\times\spE\). Right and left translations are \(R_hf=f\circ h\), \(L_\vartheta f=\vartheta\circ f\). In this chart a spray is a map \((f,v)\mapsto(f,v;v,\B(f;v,v))\) with \((f,v,w)\mapsto \B(f;v,w)\) smooth and symmetric bilinear in \((v,w)\) (\cite[(2.2)]{E}, \cite[(1.7)]{E2}); geodesics solve \(g_{tt}=\B(g;g_t,g_t)\).

\begin{definition}[The Family \(\spr_\lambda\)]\label[definition]{IV:def:family}
For \(\lambda\in\R\), put
\[
\B_\lambda(f;v,w):=\frac{\lambda\,(vw'+v'w)}{2f'}
\qquad\text{and}\qquad
\spr_\lambda(f,v):=\Bigl(f,v;\,v,\ \frac{\lambda\,vv'}{f'}\Bigr).
\]
\end{definition}

\begin{definition}[Geodesic Spray of a Field of Bilinear Forms]\label[definition]{IV:def:geodspray}
Let \(G\) be a smooth field of symmetric bilinear forms on \(\Difl\), that is, a symmetric bilinear form \(G_f\) on \(\Tg_f\Difl=\spE\) for each \(f\in U\), such that \((f,v,w)\mapsto G_f(v,w)\) is smooth. For \(f\in U\) and \(u,v,w\in\spE\) put
\[
\Df_uG_f(v,w):=\frac{\dd}{\dd s}\Big|_{s=0}G_{f+su}(v,w).
\]
A spray on \(\Difl\) with associated symmetric bilinear map \(\B\) in the global chart is called the \emph{geodesic spray} of \(G\) if
\begin{equation}\label{IV:eq:metric}
G_f\bigl(\B(f;v,v),w\bigr)
=\frac12 \Df_wG_f(v,v)-\Df_vG_f(v,w)
\qquad(f\in U,\ v,w\in\spE).
\end{equation}
\end{definition}
When \(G_f\) is nondegenerate for every \(f\), \cref{IV:eq:metric} determines \(\B\) uniquely if it exists: it gives \(\B(f;v,v)\), and polarization in \(v\) gives \(\B(f;v,w)\). For a strong Riemannian metric, \cref{IV:eq:metric} is the Koszul formula for the geodesic spray of the Levi-Civita connection; for a weak metric we take \cref{IV:eq:metric} as the definition.

\begin{proposition}[Properties of \(\spr_\lambda\)]\label[proposition]{IV:prop:family}
	The family \(\spr_\lambda\) has the following properties.
	\begin{statements}[alpha]
		\item\label{IV:prop:family:a} For every \(\lambda\), \(\spr_\lambda\) is a
		smooth spray on \(\Difl\).
		\item\label{IV:prop:family:b} For every \(\lambda\) and every \(h\in\Difl\),
		the right translation \(R_h\) is an automorphism of \(\spr_\lambda\).
		\item\label{IV:prop:family:c} The spray \(\spr_0(f,v)=(f,v;v,0)\) is the flat
		spray in the global chart of \(\Difl\). Let \(\Sh\) be the pointwise spray
		\cref{I:eq:defS} on \(\clC^\infty(\Sph^1,\R/\Z)\) associated with the flat
		spray of the circle. Then \(\spr_0\) is the lift to \(\Difl\) of the
		restriction of \(\Sh\) to \(\Diff^+(\Sph^1)\).
		\item\label{IV:prop:family:d} If \(g\) is a geodesic of \(\spr_\lambda\) and
		\(u(t,\cdot)\) is defined by \(u(t,g(t,y))=g_t(t,y)\), then
		\(u_t+(1-\lambda)\,uu_x=0\).
		\item\label{IV:prop:family:e} Let \(\lambda=1\). For \((f,v)\in\Tg\Difl\), put
		\(X:=v\circ f^{-1}\) and let \(\phi_t\) be the flow of \(X\partial_x\). Then
		\(t\mapsto\phi_t\circ f\) is a geodesic of \(\spr_1\) with initial velocity
		\((f,v)\). We call \(\spr_1\) the \emph{canonical spray} of the Lie group
		\(\Difl\).
		\item\label{IV:prop:family:f} Let \(\lambda=-2\). Then \(\spr_{-2}\) is the
		geodesic spray of the right-invariant \(\clL^2\) metric
		\[
		G_f(v,w)=\int_0^1 vw\,f'\dd x=\int_0^1(v\circ f^{-1})(w\circ f^{-1})\dd x
		\]
		in the sense of \cref{IV:eq:metric}, and \itemref{IV:prop:family:d} becomes
		the inviscid Burgers equation \(u_t+3uu_x=0\). We call \(\spr_{-2}\) the
		\emph{Burgers spray}.
	\end{statements}
\end{proposition}
\begin{proof}
	Parts \itemref{IV:prop:family:c} and \itemref{IV:prop:family:e} use \cref{lem:lift} and \cref{IV:prop:first:b} below; the proofs of these results do not use \itemref{IV:prop:family:c} or \itemref{IV:prop:family:e}.
	
	We begin with \itemref{IV:prop:family:a}. The map \(\psi\mapsto1/(1+\psi')\), \(U\to\spE\), is smooth by the exponential law \cite[Theorem~2.12]{Sch}: its adjoint \((\psi,x)\mapsto1/(1+\psi'(x))\) is smooth on \(U\times \Sph^1\), because \((\psi,x)\mapsto\psi'(x)=\mathrm{ev}(\partial_x\psi,x)\) is. Pointwise multiplication \(\spE\times\spE\to\spE\) and \(\partial_x\colon\spE\to\spE\) are continuous (bi)linear, hence smooth, so \(\B_\lambda\colon U\times\spE\times\spE\to\spE\) is smooth. It is symmetric and bilinear in \((v,w)\), so \(\spr_\lambda\) is a symmetric second-order vector field with \(\B_\lambda(f;sv,sv)=s^2\B_\lambda(f;v,v)\), that is, a spray. This proves \itemref{IV:prop:family:a}.
	
	Next, we prove \itemref{IV:prop:family:b}. In the chart, \(R_h\) is \(\pmor(\psi)=\psi\circ h+(h-\id )\), which is affine, with \(\pmor'v=v\circ h\) and \(\pmor''=0\). By the chart criterion \itemref{II:thm:crit:e} of \cref{II:thm:crit}, it is a spray morphism if and only if \(\B_\lambda(f;v,w)\circ h=\B_\lambda(f\circ h;v\circ h,w\circ h)\). The right-hand side is
	\begin{align*}
		&\frac{\lambda\bigl[(v\circ h)(w'\circ h)h'+(v'\circ h)h'(w\circ h)\bigr]}{2f'(h)h'}\\
		&\qquad=\Bigl(\frac{\lambda(vw'+v'w)}{2f'}\Bigr)\circ h .
	\end{align*}
	Since \(R_h^{-1}=R_{h^{-1}}\) is also a right translation, it is a spray morphism as well, and \(R_h\) is an automorphism of \(\spr_\lambda\). This proves \itemref{IV:prop:family:b}.
	
	We now turn to the flat case \itemref{IV:prop:family:c}. The first assertion is immediate in the global chart. For the flat circle, \cref{I:eq:defS,I:lem:spray} define the spray pointwise and prove that it is a spray, whose associated symmetric bilinear map vanishes in the charts of \Cref{fact:charts} given by the local addition of the circle. Parts \itemref{lem:lift:a} and \itemref{lem:lift:c} of \cref{lem:lift} below identify these charts with the global chart used here, so the restriction of the pointwise spray to \(\Diff^+(\Sph^1)\) lifts to \(\spr_0\). This uses only the periodic displacement \(\psi=f-\id\), since \(f\) itself is not \(1\)-periodic. This proves \itemref{IV:prop:family:c}.
	
	Before specializing \(\lambda\), we derive the Eulerian form of the geodesic equation, that is, the equation for the Eulerian velocity \(u\). From \(g_t=u(t,g)\) we get \(g_{tt}=(u_t+uu_x)\circ g\), and \(g_{tx}=(u_x\circ g)\,g_x\) gives \(g_tg_{tx}/g_x=(uu_x)\circ g\). Hence \(g_{tt}=\lambda g_tg_{tx}/g_x\) if and only if \(u_t+uu_x=\lambda uu_x\). This proves \itemref{IV:prop:family:d}.
	
	Now we consider \(\lambda=1\), which is \itemref{IV:prop:family:e}. With \(g=\phi_t\circ f\) we have \(g_t=X(g)\) and \(g_{tx}=X'(g)g_x\), so \(g_tg_{tx}/g_x=XX'(g)=g_{tt}\). Moreover, \(g(0)=f\), \(g_t(0)=X\circ f=v\), and \(g(t)\in\Difl\). The spray vector \(\spr_1(f,v)\) equals \((f,v;v,g_{tt}(0))\) for any geodesic \(g\) with initial velocity \((f,v)\), so \(\spr_1\) is the spray whose geodesics through \((f,v)\) include \(\phi_t\circ f\). Uniqueness in \Cref{IV:prop:first:b} shows independently that these are all the geodesics with the given initial velocity, so the geodesics of \(\spr_1\) are precisely the translates of one-parameter subgroups. This proves \itemref{IV:prop:family:e}.
	
Finally, we consider \(\lambda=-2\), which is \itemref{IV:prop:family:f}. For the right-invariant \(\clL^2\) metric \(G_f(v,w)=\int_0^1vw\,f'\dd x\) we have \(\Df_uG_f(v,w)=\int_0^1vwu'\dd x\); moreover \(G_f(v,v)=\int_0^1v^2f'\dd x>0\) for \(v\ne0\), so \(G_f\) is nondegenerate. Since \(\B_{-2}(f;v,v)=-2vv'/f'\), and integration by parts on \(\Sph^1\) gives \(\int_0^1v^2w'\dd x=-2\int_0^1vv'w\dd x\), we obtain
	\begin{align*}
		G_f\bigl(\B_{-2}(f;v,v),w\bigr)
		&=-2\int_0^1vv'w\dd x
		=\frac12\int_0^1v^2w'\dd x-\int_0^1vv'w\dd x\\
		&=\frac12\Df_wG_f(v,v)-\Df_vG_f(v,w).
	\end{align*}
	Thus \(\spr_{-2}\) satisfies \cref{IV:eq:metric} and is the geodesic spray of \(G\). For completeness, varying the energy \(\tfrac12\iint g_t^2g_x\dd x\dd t\) of a curve \(g\) in a direction \(h\) that is \(1\)-periodic in \(x\) and compactly supported in \(t\) gives
	\[
		\delta\Bigl(\tfrac12\iint g_t^2g_x\dd x\dd t\Bigr)(h)
		=\iint\Bigl(g_tg_xh_t+\tfrac12g_t^2h_x\Bigr)\dd x\dd t
		=\iint h\Bigl(-\partial_t(g_tg_x)-\partial_x\bigl(\tfrac12g_t^2\bigr)\Bigr)\dd x\dd t,
	\]
	so the Euler--Lagrange equation is \(\partial_t(g_tg_x)+\partial_x(\tfrac12g_t^2)=0\), that is, \(g_{tt}g_x+2g_tg_{tx}=0\), or equivalently \(g_{tt}=-2g_tg_{tx}/g_x\), which is the geodesic equation of \(\spr_{-2}\). So the geodesics of \(\spr_{-2}\) are the critical curves of the energy of \(G\), and \itemref{IV:prop:family:d} gives \(u_t+3uu_x=0\).
\end{proof}
The canonical spray \(\spr_1\) of \cref{IV:prop:family:e} is the geodesic
	spray of the torsion-free Cartan--Schouten \((0)\)-connection, which was
	introduced for finite-dimensional Lie groups in \cite{CS26}. That connection
	has precisely the translates of one-parameter subgroups as geodesics, and these
	geodesics determine a spray through \(\spr(v)=c''(0)\).

\begin{remark}
The framework of right-invariant symmetric linear connections is that of Escher and Kolev \cite[Sections~2 and~4]{EK11}. Their \(B(u,w)\) uses \(A=1-\partial_x^2\); formal substitution \(A=\id\) gives \(u_t+(1+b)uu_x=0\), so \(b=-\lambda\). Because they fix \(A=1-\partial_x^2\), the case \(A=\id\) of the present family is outside their results, so the two papers share the framework but not the results.
\end{remark}

\begin{remark}\label[remark]{IV:rem:notproj}
For \(\lambda\ne\mu\) the sprays \(\spr_\lambda,\spr_\mu\) are \emph{not} projectively equivalent in the sense of \cite[Definition~1.2]{E2}: the difference of the second components is \((\lambda-\mu)\,vv'/f'\), which would have to equal \(P(f,v)v\) for one real scalar \(P(f,v)\). To exclude this, take \(f=\id\) and \(v=\sin(2\cpi x)\): wherever \(v(x)\ne0\), projectivity would force \(P(f,v)=(\lambda-\mu)2\cpi\cos(2\cpi x)\), which varies with \(x\) since \(\lambda\ne\mu\). Hence no such scalar \(P(f,v)\) exists.
\end{remark}

\begin{remark}\label[remark]{IV:rem:bg}
The general Euler--Arnold framework for geodesics of right-invariant metrics is in \cite[Sections~3--5 and 9--10]{Ar}. For the right-invariant \(\clL^2\) metric on \(\Diff(\Sph^1)\), \cite[Section~3.3]{Ko04} gives the inviscid Burgers equation \(u_t+3uu_x=0\); the Lagrangian form \(g_{tt}=-2g_tg_{tx}/g_x\) is derived in the proof of \Cref{IV:prop:family:f}. What is used below is only the formula \(\B_\lambda=\lambda \B_1\) in the global chart, which puts the pointwise spray, the canonical spray of the Lie group, and the Burgers spray into one family.
\end{remark}

\medskip\noindent\textbf{Circle lifts.}
Write \(q\colon\R\to\Sph^1\) for the quotient map, and put
\(\|\psi\|_\infty:=\sup_x|\psi(x)|\) for \(\psi\in\spE\). For \(\psi\in\spE\),
let \(\eta_\psi:=\id+\psi\), and let \(\Phi(\psi)\in\clC^\infty(\Sph^1,\Sph^1)\)
be the unique map satisfying \(\Phi(\psi)\circ q=q\circ\eta_\psi\). We write
\(\pi:=\Phi|_U\), and under the identification \(f=\id+\psi\) of \(U\) with
\(\Difl\) we regard \(\pi\) as a map \(\pi\colon\Difl\to\Diff(\Sph^1)\), so that
\(\Diff^+(\Sph^1)=\pi(\Difl)\). The following lemma records the lifting
properties used in this section.

\begin{lemma}[Lifts of Maps of the Circle]\phantomsection
	\label[lemma]{lem:lift}
	The following hold.
	\begin{statements}[alpha]
		\item\label{lem:lift:a} For \(\psi_1,\psi_2\in\spE\), \(\Phi(\psi_1)=\Phi(\psi_2)\)
		if and only if \(\psi_1-\psi_2\) is a constant integer. For every
		\(\psi_0\in\spE\), \(\Phi\) maps the open set
		\(\{\psi:\|\psi-\psi_0\|_\infty<\tfrac12\}\) diffeomorphically onto an open
		subset of \(\clC^\infty(\Sph^1,\Sph^1)\). In particular, \(\Phi\) is smooth and
		open.
		\item\label{lem:lift:b} For \(\psi\in\spE\), the map \(\eta_\psi\) is a
		diffeomorphism of \(\R\) if and only if \(\Phi(\psi)\) is a diffeomorphism of
		\(\Sph^1\). Consequently, \(U=\Phi^{-1}(\Diff(\Sph^1))\), the set \(U\) is open
		in \(\spE\), and \(\Phi|_U\) is a smooth local diffeomorphism with open image.
		\item\label{lem:lift:c} The map \(\pi\colon\Difl\to\Diff(\Sph^1)\) is a group
		homomorphism and a local diffeomorphism with kernel \(\{\id+m:m\in\Z\}\), and
		\(\Diff^+(\Sph^1)\) is an open subgroup of \(\Diff(\Sph^1)\). If \(v\in\spE\)
		and \(\phi_t\) is the flow of \(v\,\partial_x\) on \(\R\), then \(\pi(\phi_1)\)
		is the time-one map of the vector field \(v\,\partial_x\) on \(\Sph^1\), that
		is, the value at \(t=1\) of its flow.
		Consequently, if the set of time-one maps of vector fields on \(\Sph^1\)
		contains no neighbourhood of \(\id\) in \(\Diff(\Sph^1)\), then
		\(\{\phi_1^{v\partial_x}:v\in\spE\}\) contains no neighbourhood of \(\id\) in
		\(\Difl\).
	\end{statements}
\end{lemma}
\begin{proof}
The map \(\Phi(\psi)\) exists and is unique because \(\eta_\psi(x+1)=\eta_\psi(x)+1\), and it is smooth because \(q\) is a local diffeomorphism.

\itemref{lem:lift:a} If \(\Phi(\psi_1)=\Phi(\psi_2)\), then \(q\circ\eta_{\psi_1}=q\circ\eta_{\psi_2}\), so \(\psi_1-\psi_2\) is a continuous \(\Z\)-valued function on the connected space \(\R\), hence a constant integer; the converse is immediate. Identify \(\Tg\Sph^1=\Sph^1\times\R\) and put \(V=\Sph^1\times(-\tfrac12,\tfrac12)\), \(\Sigma(p,w)=p+q(w)\). Then \((V,\Sigma)\) is a local addition on \(\Sph^1\) (\Cref{sec:mapfacts}). Fix \(\psi_0\) and put \(f=\Phi(\psi_0)\). In the notation of \Cref{fact:charts}, \(\spF_f=\spE\), \(O_f=\{w:\|w\|_\infty<\tfrac12\}\), and \(\phi_f(w)=f+q\circ w\). Since \(q\circ(\eta_{\psi_0}+w)=q\circ\eta_{\psi_0}+q\circ w\), we have \(\Phi(\psi_0+w)=\phi_f(w)\). Thus on \(\psi_0+O_f\), \(\Phi\) is \(\phi_f\) composed with translation by \(-\psi_0\), and \(\phi_f\) is a diffeomorphism onto the open set \(O'_f\) (\Cref{fact:charts}).

\itemref{lem:lift:b} Let \(\eta=\eta_\psi\) and \(\bar\eta=\Phi(\psi)\). If \(\eta\) is a diffeomorphism, then \(\eta^{-1}(y+1)=\eta^{-1}(y)+1\), so \(\eta^{-1}\) induces a smooth map \(\bar\zeta\) of \(\Sph^1\) with \(\bar\zeta\circ q=q\circ\eta^{-1}\), inverse to \(\bar\eta\). Conversely, if \(\bar\eta\) is a diffeomorphism, choose a smooth lift \(\zeta\colon\R\to\R\) of \(\bar\eta^{-1}\circ q\) with \(\zeta(\eta(0))=0\). The maps \(\alpha_1:=\eta\circ\zeta\) and \(\alpha_2:=\zeta\circ\eta\) satisfy \(q\circ\alpha_i=q\), so each \(\alpha_i-\id\) is an integer constant, which vanishes by the normalization. Thus \(\eta\circ\zeta=\id=\zeta\circ\eta\). Moreover, \(\eta\) is increasing, so \(\eta'>0\); conversely \(1+\psi'>0\) makes \(\eta\) a strictly increasing bijection with smooth inverse. Hence \(\eta\) is a diffeomorphism exactly when \(1+\psi'>0\), which proves that \(U=\Phi^{-1}(\Diff(\Sph^1))\). Since \(\Diff(\Sph^1)\) is open in \(\clC^\infty(\Sph^1,\Sph^1)\) \cite[Corollary~2.8]{Sch} and \(\Phi\) is continuous, \(U\) is open. By \itemref{lem:lift:a}, \(\Phi|_U\) is a smooth local diffeomorphism, and local diffeomorphisms are open maps.

\itemref{lem:lift:c} From
\[
q\circ\eta_{\psi_1}\circ\eta_{\psi_2}
=\Phi(\psi_1)\circ q\circ\eta_{\psi_2}
=\Phi(\psi_1)\circ\Phi(\psi_2)\circ q
\]
we get \(\pi(f\circ g)=\pi(f)\circ\pi(g)\) for \(f=\eta_{\psi_1}\) and \(g=\eta_{\psi_2}\) in \(\Difl\). The kernel is \(\{\id+m\}\) by \itemref{lem:lift:a}, and \(\pi\) is a local diffeomorphism with open image by \itemref{lem:lift:b}. The flow \(\phi_t\) of the periodic field \(v\partial_x\) commutes with \(x\mapsto x+1\), so \(\phi_t\in\Difl\), and \(q\circ\phi_t\) is the flow of the \(q\)-related field \(v\partial_x\) on \(\Sph^1\) composed with \(q\); thus \(\pi(\phi_1)\) is its time-one map. If \(W\subseteq\Difl\) is a neighbourhood of \(\id\) with \(W\subseteq\{\phi_1^{v\partial_x}\}\), then \(\pi(W)\) is a neighbourhood of \(\id\) in \(\Diff^+(\Sph^1)\), hence in \(\Diff(\Sph^1)\), and each of its elements is the time-one map of a vector field on \(\Sph^1\).
\end{proof}
\subsection{First integral, uniqueness, maximal existence intervals, and morphisms}\label{IV:sec:first}
\noindent A \emph{geodesic} of \(\spr_\lambda\) is a \(\clC^2\)-curve \(g\colon I\to\Difl\) (\(I\ni0\) an open interval) with \(g_{tt}=\B_\lambda(g;g_t,g_t)=\lambda\,g_tg_{tx}/g_x\); such a curve is automatically smooth (if \(g\) is \(\clC^k\), the right-hand side is \(\clC^{k-1}\), so \(g\) is \(\clC^{k+1}\)). Subscripts are partial derivatives of the function \(g(t,x)\): a map \(I\to\spE=\clC^\infty(\Sph^1)\) is smooth if and only if its adjoint \(I\times \Sph^1\to\R\) is smooth \cite[Theorem~2.12]{Sch}, and evaluation at \(x\) is continuous and linear, so all derivatives below are the classical pointwise ones.

For \((f_0,v_0)\in\Tg\Difl\), put \(u_0:=v_0\circ f_0^{-1}\), a smooth
\(1\)-periodic function, and \(a:=1-\lambda\). We further put
\[
I^*:=\{t\in\R:\ 1+a\,t\,u_0'(x)>0 \text{ for every } x\in\R\}.
\]
Since \(u_0'\) is continuous and \(1\)-periodic, \(I^*\) is an open interval
containing \(0\). If \(a=0\) or \(v_0\) is constant, then \(a\,u_0'=0\) and
\(I^*=\R\). Suppose that \(a\ne0\) and that \(v_0\) is not constant. Then
\(u_0\) is not constant, and \(\int_0^1u_0'\dd x=0\) shows that \(u_0'\) takes
both signs. Hence
\[
m_\pm:=\max_x\,(\mp a\,u_0')>0
\qquad\text{and}\qquad
I^*=(-1/m_-,\,1/m_+).
\]
For a smooth \(1\)-periodic function \(c\), we write \(\phi^c_t\) for the flow
of \(c\,\partial_x\) on \(\R\).

\begin{proposition}[Geodesics of \(\spr_\lambda\)]\label[proposition]{IV:prop:first}
	Let \(\lambda\in\R\) and \((f_0,v_0)\in\Tg\Difl\). Then the following hold.
	\begin{statements}[alpha]
		\item\label{IV:prop:first:a} A smooth curve \(g\colon I\to\Difl\) is a
		geodesic if and only if \(g_t\,g_x^{-\lambda}\) is independent of \(t\), that
		is, if and only if \(g_t=c(x)\,g_x^{\lambda}\) for some function \(c\). If
		moreover \((g(0),g_t(0))=(f_0,v_0)\), then \(c=v_0f_0'^{-\lambda}\).
		\item\label{IV:prop:first:b} Two geodesics with the same initial velocity
		coincide on their common interval. Hence \(\spr_\lambda\) has property
		\textup{(U)} of \Cref{sec:sprays}.
		\item\label{IV:prop:first:c} If \(\lambda=1\), then \(g(t)=f_0\circ\phi^{c}_t\) with
		\(c=v_0/f_0'\) is the geodesic with initial velocity \((f_0,v_0)\), and it is
		defined for all \(t\in\R\). In particular, \(\spr_1\) is geodesically complete.
		\item\label{IV:prop:first:d} If \(\lambda\ne1\), then there is a geodesic with
		initial velocity \((f_0,v_0)\) on \(I^*\), and every geodesic with this initial
		velocity is defined on a subinterval of \(I^*\). If \(v_0\) is not constant,
		then \(I^*\) is bounded. In particular, \(\spr_\lambda\) is geodesically
		incomplete for every \(\lambda\ne1\).
		\item\label{IV:prop:first:e} If \(\lambda=0\), then the geodesic with initial
		velocity \((f_0,v_0)\) is \(g=f_0+tv_0\). If \(\lambda=-2\) and \(v_0\) is not
		constant, then the right endpoint of \(I^*\) is
		\(1/\bigl(3\max_x(-u_0')\bigr)\), and this is the maximal existence time of the
		smooth \(1\)-periodic solution of \(u_t+3uu_x=0\) with \(u(0,\cdot)=u_0\).
	\end{statements}
\end{proposition}
\begin{proof}
	We first show that the function \(g_t\,g_x^{-\lambda}\) is independent of \(t\)
	along every geodesic \(g\), that is, that it is a first integral of the geodesic
	equation; this proves \itemref{IV:prop:first:a}. We then prove
	\itemref{IV:prop:first:b} by the method of characteristics and
	\itemref{IV:prop:first:c} by an explicit formula. For \itemref{IV:prop:first:d},
	we first show that the interval of definition of every such geodesic is contained
	in \(I^*\), and then we prove existence on \(I^*\). The special cases
	\itemref{IV:prop:first:e} follow at the end.
	
	We begin with \itemref{IV:prop:first:a}. Since \(g_x>0\), the geodesic equation gives
	\[
	\partial_t\bigl(g_tg_x^{-\lambda}\bigr)
	=g_x^{-\lambda}\Bigl(g_{tt}-\lambda\,\frac{g_tg_{tx}}{g_x}\Bigr)=0 .
	\]
	Conversely, vanishing of this derivative is the geodesic equation. Hence \(g_tg_x^{-\lambda}\) is independent of \(t\), say equal to \(c(x)\), and evaluation at \(t=0\) gives \(c=v_0f_0'^{-\lambda}\). This proves \itemref{IV:prop:first:a}.
	
	Next, we prove \itemref{IV:prop:first:b} by the method of characteristics. Let \(g,h\) be geodesics on \(I\) with the same initial velocity. By \itemref{IV:prop:first:a}, their common first integral \(c\) gives \(g_t=c\,g_x^\lambda\) and \(h_t=c\,h_x^\lambda\). For \(d:=g-h\), the fundamental theorem of calculus yields
	\[
	d_t=c\,(g_x^\lambda-h_x^\lambda)=b\,d_x,
	\qquad
	b(t,x):=c(x)\int_0^1\lambda\bigl((1-r)h_x+r\,g_x\bigr)^{\lambda-1}\dd r .
	\]
	Because \(g_x,h_x>0\), \(b\) is smooth and \(1\)-periodic in \(x\), hence bounded on compact time intervals. Given \((t_1,x_1)\), let \(\zs\) solve the characteristic equation
	\[
	\zs'(s)=-b(s,\zs(s)),
	\qquad \zs(t_1)=x_1 .
	\]
	Since \(b\) is bounded, this solution exists on the whole interval between \(0\) and \(t_1\). Since
	\[
	\frac{\dd}{\dd s}d(s,\zs(s))=d_t-b\,d_x=0,
	\]
	we obtain \(d(t_1,x_1)=d(0,\zs(0))=0\). As \((t_1,x_1)\) is arbitrary, \(g=h\). This proves \itemref{IV:prop:first:b}.
	
	We now turn to \(\lambda=1\) and prove \itemref{IV:prop:first:c}. The smooth \(1\)-periodic field \(c\,\partial_x\) is complete and commutes with \(x\mapsto x+1\). Thus \(g(t)=f_0\circ\phi_t^c\) belongs to \(\Difl\) for every \(t\in\R\). The flow identity
	\[
	\partial_x\phi_t^c(x)\,c(x)=c\bigl(\phi_t^c(x)\bigr)
	\]
	gives
	\[
	g_t=f_0'(\phi_t^c)\,c(\phi_t^c)
	=c(x)\,f_0'(\phi_t^c)\,\partial_x\phi_t^c
	=c(x)\,g_x .
	\]
	This is the first-integral equation with \(\lambda=1\), and \(g(0)=f_0\), \(g_t(0)=f_0'c=v_0\). This proves \itemref{IV:prop:first:c}.
	
	For \itemref{IV:prop:first:d}, we first show that the interval of definition is
	contained in \(I^*\). Let \(g\colon I\to\Difl\) be a geodesic with initial
	velocity \((f_0,v_0)\). The map \((t,x)\mapsto(t,g(t,x))\) of \(I\times\R\) onto
	itself is smooth and bijective, and its derivative is invertible at every point,
	because \(g_x>0\). By the classical inverse function theorem in \(\R^2\), its inverse
	\((t,y)\mapsto(t,g(t,\cdot)^{-1}(y))\) is smooth. By \itemref{IV:prop:family:d} of \cref{IV:prop:family}, it
	satisfies \(u_t+a\,uu_x=0\).
	
	For \(t\in I\), let \(\Xi_t\colon\R\to\R\) be the flow map of the time-dependent
	vector field \(a\,u(t,x)\,\partial_x\), that is, the map defined by
	\[
	\frac{\dd}{\dd t}\Xi_t(x_0)=a\,u(t,\Xi_t(x_0)),\qquad \Xi_0(x_0)=x_0 .
	\]
	It is defined for all \(t\in I\), because \(a\,u\) is bounded on \(J\times\R\)
	for every compact interval \(J\subseteq I\). Along an integral curve,
	\[
	\frac{\dd}{\dd t}u(t,\Xi_t(x_0))=(u_t+a\,uu_x)(t,\Xi_t(x_0))=0 .
	\]
	Hence \(u(t,\Xi_t(x_0))=u_0(x_0)\), and therefore
	\(\Xi_t(x_0)=x_0+a\,t\,u_0(x_0)\). Differentiating the equation for \(\Xi_t\)
	with respect to \(x_0\), we obtain a linear differential equation for
	\(\Xi_t'(x_0)\) with initial value \(1\), whose solution is
	\[
	0<\exp\Bigl(\int_0^t a\,u_x(s,\Xi_s(x_0))\dd s\Bigr)
	=\Xi_t'(x_0)=1+a\,t\,u_0'(x_0)
	\]
	for all \(t\in I\) and \(x_0\in\R\). Hence \(I\subseteq I^*\).
	
	It remains to show existence on \(I^*\). For \(t\in I^*\), the map \(\Xi_t:=\id+a\,t\,u_0\) is a strictly increasing bijection of \(\R\) commuting with \(x\mapsto x+1\). Define \(u(t,\cdot):=u_0\circ\Xi_t^{-1}\), which is smooth and \(1\)-periodic. Differentiating \(u(t,\Xi_t(x_0))=u_0(x_0)\) in \(t\) gives \(u_t+a\,uu_x=0\).
	
	Now let \(g\) solve
	\[
	g_t=u(t,g),
	\qquad g(0)=f_0 .
	\]
	The smooth right-hand side is \(1\)-periodic and bounded on compact time intervals, so \(g\) exists on \(I^*\) and satisfies \(g(t,x+1)=g(t,x)+1\). Moreover,
	\[
	\partial_tg_x=u_x(t,g)\,g_x,
	\qquad g_x(0)=f_0'>0,
	\]
	so \(g_x>0\) and \(g(t)\in\Difl\), while \(g_t(0)=u_0\circ f_0=v_0\). Finally,
	\[
	g_{tt}=(u_t+uu_x)\circ g
	=\lambda\,(uu_x)\circ g
	=\lambda\,\frac{g_tg_{tx}}{g_x},
	\]
	where \(g_{tx}=(u_x\circ g)g_x\). Thus \(g\) is the required geodesic. If \(v_0\) is not constant, then \(I^*=(-1/m_-,1/m_+)\) is bounded, and hence no
	geodesic with initial velocity \((f_0,v_0)\) is defined on \(\R\). This proves
	\itemref{IV:prop:first:d}.
	
	Finally, we consider the special cases. For \(\lambda=0\), the geodesic equation
	is \(g_{tt}=0\), so \(g=f_0+tv_0\). For \(\lambda=-2\), we have \(a=3\) and
	\(m_+=3\max_x(-u_0')\), which gives the right endpoint of \(I^*\). The proof of
	\itemref{IV:prop:first:d} also shows that a smooth \(1\)-periodic solution of
	\(u_t+3uu_x=0\) with \(u(0,\cdot)=u_0\) on \([0,T)\) satisfies \(T\le1/m_+\) and
	that such a solution exists on \([0,1/m_+)\). This proves
	\itemref{IV:prop:first:e}.
\end{proof}
\begin{remark}\label[remark]{IV:rem:exit}
For \(\lambda=-2\), the first integral in \Cref{IV:prop:first:a} is the classical conservation of momentum for the right-invariant \(\clL^2\) metric \cite[Section~3.4]{Ko04}. For \(\lambda=0\) the geodesic \(f_0+tv_0\) leaves \(\Difl\) at the first time at which \(g_x=f_0'+tv_0'\) vanishes. For \(\lambda\notin\{0,1\}\), \Cref{IV:prop:first:d} says only that no smooth geodesic with these initial data can be extended beyond \(I^*\); it does not say whether \(g_x\) tends to \(0\) at some point or some derivative of \(g\) becomes unbounded as \(t\) tends to an endpoint of \(I^*\).
\end{remark}

\begin{remark}\label[remark]{IV:rem:expmap}
For \(\lambda=1\) the exponential map at \(\id \) is \(v\mapsto\phi_1^{v\partial_x}\) (take \(f_0=\id \), \(c=v\) in \Cref{IV:prop:first:c}), the Lie group exponential, defined on all of \(\spE\). For \(\lambda=0\) one has \(\exp_{\id }(v)=\id +v\), a diffeomorphism of \(\{v:1+v'>0\}\) onto \(\Difl\). For \(\lambda=1\) a geodesic from \(f_1\) to \(f_2\) exists if and only if \(f_1^{-1}\circ f_2\in\exp(\spE)\) (\Cref{IV:prop:first:c}), equivalently if and only if \(f_2\circ f_1^{-1}\in\exp(\spE)\), because \(\exp(\spE)\) is invariant under conjugation by elements of \(\Difl\). The exponential map \(\exp\colon\spE\to\Difl\) of \(\spr_1\) is not locally surjective at \(\id \). For \(\Diff(\Sph^1)\) this is \cite[Example~3.42]{Sch}, where a proof is given (one step is left there to Exercise~3.3.6); it passes to \(\Difl\) by \Cref{lem:lift:c} above. Hence there are points of \(\Difl\) arbitrarily close to each other that are joined by no geodesic of \(\spr_1\), although geodesics with a prescribed initial velocity are unique and defined on all of \(\R\); in particular, the hypothesis of a unique geodesic between any two points in \cite[Corollary~2.1]{E2} fails for \(\spr_1\) because existence fails. For \(\lambda=-2\), Constantin and Kolev state that the exponential map of the right-invariant \(\clL^2\) metric is not a \(\clC^1\) local diffeomorphism \cite{CK02}. This assertion is also stated in \cite[Section~3.6]{Ko04}, in a paragraph on the \(\clH^k\) metrics with \(k\ge0\), together with smoothness of \(\exp_{\id }\) and derivative \(\id \) at \(0\). The assertion for \(\lambda=-2\) transfers from \(\Diff^+(\Sph^1)\) to \(\Difl\) by the local diffeomorphism and homomorphism \(\pi\colon\Difl\to\Diff^+(\Sph^1)\) of \Cref{lem:lift:c}: \(\pi\) maps \(\spr_{-2}\)-geodesics to geodesics of the induced spray on \(\Diff^+(\Sph^1)\), so \(\pi\circ\exp_{\id}=\exp_{\pi(\id)}\circ\Tg_{\id}\pi\), where the exponential maps are those of \(\spr_{-2}\) and of the induced spray, and \(\Tg_{\id}\pi=\id\). This parallels the argument given above for \(\lambda=1\).
\end{remark}

\begin{remark}\label[remark]{lem:curves}
Let \(\spF_1,\spF_2\) be Fr\'echet spaces, \(W\subseteq \spF_1\) open, and \(f\colon W\to \spF_2\) a map such that \(f\circ c\colon\R\to \spF_2\) is smooth for every smooth curve \(c\colon\R\to \spF_1\) with \(c(\R)\subseteq W\). Then \(f\) is smooth in the sense of Michal--Bastiani: all iterated directional derivatives \(\Df^kf(x;v_1,\dots,v_k)\) of \cref{I:eq:bastiani} exist, and the maps \(\Df^kf\colon W\times \spF_1^k\to \spF_2\) are continuous. This is the Fr\'echet-space equivalence of convenient and Michal--Bastiani smoothness \cite[A.40--A.41]{Sch}.
\end{remark}

In the next proposition, \(\Hess(\pmor)\) denotes the Hessian of a map
\(\pmor\) between manifolds with sprays, computed in charts as in
\Cref{II:lem:hess}; by \Cref{II:thm:crit:b}, \(\pmor\) is a spray morphism if
and only if \(\Hess(\pmor)=0\). When the sprays need to be specified, we write
\(\Hess(\pmor\colon\spr_\lambda\to\spr_\mu)\). For \(x\in\R\), let
\(\mathrm{ev}_x\colon\Difl\to\R\), \(f\mapsto f(x)\), be the evaluation at
\(x\), and let \(\iota\colon\Difl\to\Difl\), \(\iota(f)=f^{-1}\), be the
inversion. The left translations \(L_{\id+\beta}\), \(\beta\in\R\), are called
rotations.

\begin{proposition}[Translations, Evaluations, and Inversion]\label[proposition]{IV:prop:mor}
	Let \(\lambda,\mu\in\R\). Then the following hold.
	\begin{statements}[alpha]
		\item\label{IV:prop:mor:a} For every \(h\in\Difl\), the right translation
		\(R_h\colon(\Difl,\spr_\lambda)\to(\Difl,\spr_\lambda)\) is an automorphism.
		\item\label{IV:prop:mor:b} For every \(\vartheta\in\Difl\),
		\[
		\Hess(L_\vartheta\colon\spr_\lambda\to\spr_\lambda)(f)(v,v)
		=(1-\lambda)\,\vartheta''(f)\,v^2 .
		\]
		Hence, if \(\lambda=1\), every left translation \(L_\vartheta\) is an
		automorphism of \(\spr_\lambda\), whereas if \(\lambda\ne1\), the automorphisms
		among the left translations are exactly the rotations.
		\item\label{IV:prop:mor:c} Let \(x\in\R\). There exists a spray on \(\R\) making
		\(\mathrm{ev}_x\colon(\Difl,\spr_\lambda)\to\R\) a spray morphism if and only
		if \(\lambda=0\); this spray is then the flat one.
		\item\label{IV:prop:mor:d} The inversion \(\iota\) is smooth, and
		\[
		\Hess(\iota\colon\spr_\lambda\to\spr_\mu)(f)(v,v)
		=\Bigl[(2-\lambda-\mu)\,\frac{vv'}{f'^2}-(1-\mu)\,\frac{v^2f''}{f'^3}\Bigr]\circ f^{-1}.
		\]
		Consequently, \(\iota\) is a morphism \(\spr_\lambda\to\spr_\mu\) if and only
		if \(\lambda=\mu=1\).
	\end{statements}
\end{proposition}
\begin{proof}
	All Hessians below are computed from \cref{II:eq:Hess}. Since they are symmetric bilinear, they are determined by their values on the diagonal, by polarization. It therefore suffices to compute \(\Hess(\pmor)(f)(v,v)\) for \(v\in\spE\).
	
	We begin with \itemref{IV:prop:mor:a}. The assertion is the right invariance established in \cref{IV:prop:family:b}. Next, we prove \itemref{IV:prop:mor:b}. Write \(\chi=\vartheta-\id\). In the global chart, \(L_\vartheta\) has local representative
	\[
	\pmor(\psi)=\psi+\chi\circ(\id+\psi),
	\qquad
	\pmor'(f)v=\vartheta'(f)v,
	\qquad
	\pmor''(f)(v,v)=\vartheta''(f)v^2 .
	\]
	The second term in \cref{II:eq:Hess} is therefore
	\[
	\pmor'\B_\lambda(f;v,v)=\lambda\vartheta'(f)\,\frac{vv'}{f'} .
	\]
	For the third term, put \(z:=\vartheta'(f)v\). Then
	\[
	z'=\vartheta''(f)f'v+\vartheta'(f)v',
	\qquad
	(\vartheta\circ f)'=\vartheta'(f)f',
	\]
	and hence
	\begin{align*}
		\B_\lambda\bigl(\vartheta\circ f;z,z\bigr)
		=\lambda\,\frac{zz'}{(\vartheta\circ f)'}
		=\lambda\vartheta''(f)v^2
		+\lambda\vartheta'(f)\,\frac{vv'}{f'} .
	\end{align*}
	Substitution into \cref{II:eq:Hess} proves
	\[
	\Hess(L_\vartheta)(f)(v,v)=(1-\lambda)\vartheta''(f)v^2 .
	\]
	This vanishes for every \((f,v)\) if either \(\lambda=1\) or \(\vartheta''=0\). Conversely, taking \(v=1\) and using surjectivity of every \(f\in\Difl\) gives \((1-\lambda)\vartheta''=0\) on \(\R\). If \(\lambda\ne1\), then \(\vartheta(x)=\alpha x+\beta\), and the equivariance \(\vartheta(x+1)=\vartheta(x)+1\) forces \(\alpha=1\). Finally, \((L_\vartheta)^{-1}=L_{\vartheta^{-1}}\) is another translation, so precisely these maps are automorphisms. This proves \itemref{IV:prop:mor:b}.
	
	We now turn to evaluation and prove \itemref{IV:prop:mor:c}. The local representative \(\pmor(\psi)=x+\psi(x)\) of \(\mathrm{ev}_x\) is affine, with \(\pmor'v=v(x)\) and \(\pmor''=0\). For a spray on \(\R\), the associated symmetric bilinear map is \(\B_{\R}(y;r,s)=b(y)rs\) for some smooth function \(b\). Thus
	\[
	\Hess(\mathrm{ev}_x)(f)(v,v)
	=\lambda\,\frac{v(x)v'(x)}{f'(x)}-b(f(x))v(x)^2 .
	\]
	Let \(v(y):=1+(s/2\cpi)\sin(2\cpi(y-x))\) with \(s\in\R\). Then \(v\in\spE\), \(v(x)=1\), and \(v'(x)=s\). Vanishing for every such \(s\) forces \(\lambda=0\) and \(b(f(x))=0\). Since \(f(x)\) ranges over all of \(\R\) as \(f\) ranges over \(\Difl\), \(b\equiv0\). Conversely, when \(\lambda=0\) and \(b=0\), this Hessian vanishes. This proves \itemref{IV:prop:mor:c}.
	
	It remains to treat inversion, \itemref{IV:prop:mor:d}. We first show that \(\iota\) is smooth and compute its first two derivatives. If \(s\mapsto f_s\) is a smooth curve in \(\Difl\), its adjoint \(f(s,x)\) is smooth. The map \((s,x)\mapsto(s,f_s(x))\) of \(\R^2\) onto itself is smooth and bijective, and its derivative is invertible at every point, because \(f_s'>0\). By the classical inverse function theorem in \(\R^2\), its inverse is smooth. Hence \(k(s,y)=f_s^{-1}(y)\) is smooth in \((s,y)\), so inversion maps smooth curves to smooth curves. \Cref{lem:curves} therefore shows that \(\iota\) is Michal--Bastiani smooth.
	
	For the derivative computations, take \(f_s=f+sv\), put \(k_s=f_s^{-1}\), and define \(F_s:=(\partial_sf_s)/f_s'\). Differentiating \(f_s(k_s(y))=y\) gives
	\[
	\partial_sk_s=-F_s\circ k_s .
	\]
	Differentiating once more yields
	\begin{align*}
		\partial_s^2k_s
		=-(\partial_sF_s)\circ k_s-(F_s'\circ k_s)\,\partial_sk_s
		=\bigl(-\partial_sF_s+F_sF_s'\bigr)\circ k_s .
	\end{align*}
	At \(s=0\), write \(k=k_0=f^{-1}\). Since \(F=v/f'\),
	\[
	F'=\frac{v'}{f'}-\frac{vf''}{f'^2},
	\qquad
	\left.\partial_sF_s\right|_{s=0}=-\frac{vv'}{f'^2} .
	\]
	Consequently,
	\[
	\pmor'(f)v=-F\circ k,
	\qquad
	\pmor''(f)(v,v)
	=\left[\frac{2vv'}{f'^2}-\frac{v^2f''}{f'^3}\right]\circ k .
	\]
	
	With these derivatives, we compute the Hessian of inversion and decide when it vanishes. The second term in \cref{II:eq:Hess} is
	\[
	\pmor'\B_\lambda(f;v,v)
	=-\left(\lambda\,\frac{vv'}{f'^2}\right)\circ k .
	\]
	For the third term, set \(z=\pmor'v=-F\circ k\). Then \(z'=-(F'\circ k)k'\), so
	\[
	\B_\mu(k;z,z)
	=\mu\,\frac{zz'}{k'}
	=\mu\,(FF')\circ k
	=\mu\left[\frac{vv'}{f'^2}-\frac{v^2f''}{f'^3}\right]\circ k .
	\]
	Adding \(\pmor''+\pmor'\B_\lambda-\B_\mu\) gives
	\[
	\Hess(\iota)(f)(v,v)
	=\left[(2-\lambda-\mu)\frac{vv'}{f'^2}
	-(1-\mu)\frac{v^2f''}{f'^3}\right]\circ f^{-1}.
	\]
	If \(\lambda=\mu=1\), this expression is zero. Conversely, taking \(v=1\) eliminates the first term. Choosing \(f\) with \(f''\not\equiv0\) then forces \(\mu=1\); choosing nonconstant \(v\) subsequently forces \(\lambda=1\). This proves \itemref{IV:prop:mor:d}.
\end{proof}
For \(f,g\in\Difl\), we also write \(fg:=f\circ g\). To describe the symmetries of \(\spr_1\), let \(\Difl^{\mathrm{op}}\) be
\(\Difl\) with the opposite multiplication \(h_1*h_2:=h_2h_1\), and put
\(\tau(\vartheta,h):=(h^{-1},\vartheta^{-1})\) for
\((\vartheta,h)\in\Difl\times\Difl^{\mathrm{op}}\). We write
\(\Z/2=\{0,1\}\) and
\[
H:=\bigl(\Difl\times\Difl^{\mathrm{op}}\bigr)\rtimes_\tau\Z/2,
\]
with product
\[
(\vartheta_1,h_1,j_1)(\vartheta_2,h_2,j_2)
=\bigl((\vartheta_1,h_1)\tau^{j_1}(\vartheta_2,h_2),\,j_1+j_2\bigr),
\]
where \(j_1+j_2\) is taken in \(\Z/2\). We consider the action
of \(H\) on \(\Difl\) given by
\[
(\vartheta,h,j)\cdot f=
\begin{cases}
	\vartheta\circ f\circ h,&j=0,\\
	\vartheta\circ f^{-1}\circ h,&j=1.
\end{cases}
\]
Finally, put \(T_m:=\id+m\) for \(m\in\Z\), and
\[
N:=\bigl\{(T_m,T_{-m},0):m\in\Z\bigr\}\cong\Z .
\]

\begin{corollary}[Automorphisms of \(\spr_\lambda\)]\label[corollary]{IV:cor:aut}
	For every \(\lambda\), the group \(\mathrm{Aut}(\spr_\lambda)\) contains the
	right translations \(\{R_h:h\in\Difl\}\), which form a group isomorphic to
	\(\Difl\) via \(h\mapsto R_{h^{-1}}\), and the rotations
	\(\{L_{\id+\beta}:\beta\in\R\}\cong\R\). It contains, in addition, all left
	translations and the inversion \(\iota\) if and only if \(\lambda=1\). Thus
	\(\spr_1\) is invariant under the action of \(H\) on \(\Difl\). This action is
	not faithful, and the group of transformations generated by these
	automorphisms is isomorphic to \(H/N\).
\end{corollary}
\begin{proof}
That \(\mathrm{Aut}(\spr_\lambda)\) contains the right translations and the
rotations follows from \itemref{IV:prop:mor:a} and \itemref{IV:prop:mor:b} of
\Cref{IV:prop:mor}. Since \(R_hR_k=R_{k\circ h}\), the map \(h\mapsto R_h\) is
an anti-homomorphism, and hence \(h\mapsto R_{h^{-1}}\) is an isomorphism of
\(\Difl\) onto \(\{R_h:h\in\Difl\}\). Moreover, \itemref{IV:prop:mor:b} shows
that every left translation preserves \(\spr_\lambda\) if and only if
\(\lambda=1\); for \(\lambda\ne1\), only the rotations do. Similarly,
\Cref{IV:prop:mor:d} with \(\mu=\lambda\) shows that the inversion \(\iota\) is
an automorphism of \(\spr_\lambda\) if and only if \(\lambda=1\).

Right and left translations commute, and inversion conjugates them by
\[
\iota R_h\iota=L_{h^{-1}},\qquad \iota L_\vartheta\iota=R_{\vartheta^{-1}}\qquad(\vartheta,h\in\Difl).
\]
Consequently, with \(L_\vartheta R_h\) identified with \((\vartheta,h)\in\Difl\times\Difl^{\mathrm{op}}\),
\[
(L_{\vartheta_1}R_{h_1})(L_{\vartheta_2}R_{h_2})
=L_{\vartheta_1\vartheta_2}R_{h_2h_1},
\qquad
\iota(L_\vartheta R_h)\iota=L_{h^{-1}}R_{\vartheta^{-1}},
\]
so the transformations described in the statement form the action of \(H\) by
\((\vartheta,h,j)\cdot f=L_\vartheta R_h\iota^j(f)\).

We first show that \(N\) acts trivially. For \(m\in\Z\) and \(f\in\Difl\),
\[
(T_m,T_{-m},0)\cdot f=T_m\circ f\circ T_{-m}=f,
\]
because \(f(x-m)=f(x)-m\) for every integer \(m\). Moreover, \(N\) is a normal
subgroup of \(H\). Indeed, the integer translations \(T_m\) are central in
\(\Difl\), and hence in both factors \(\Difl\) and \(\Difl^{\mathrm{op}}\), and
\(\tau\) maps \((T_m,T_{-m})\) to \((T_{-m}^{-1},T_m^{-1})=(T_m,T_{-m})\).

It remains to show that no element outside \(N\) acts trivially. First, let \((\vartheta,h,0)\) act trivially. Then \(\vartheta\circ f\circ h=f\) for every \(f\in\Difl\); taking \(f=\id\) gives \(\vartheta=h^{-1}\), so \(h\) commutes with every \(f\in\Difl\). We claim that the centre of \(\Difl\) is \(\{T_m:m\in\Z\}\). Indeed, the translations \(T_a\) belong to \(\Difl\) for all \(a\in\R\), and commuting with every \(T_a\) gives \(h(x+a)=h(x)+a\); taking \(x=0\) shows \(h=T_c\) with \(c:=h(0)\). Commuting with \(f(x)=x+\varepsilon\sin(2\cpi x)\) (which lies in \(\Difl\) for \(0<\varepsilon<1/(2\cpi)\)) then gives \(\sin(2\cpi(x+c))=\sin(2\cpi x)\) for all \(x\); taking \(x=0\) and \(x=1/4\) yields \(c\in\Z\). Conversely every \(T_m\) is central because \(f(x+m)=f(x)+m\). Thus \(h=T_{-m}\) and \(\vartheta=T_m\) for some \(m\in\Z\), so \((\vartheta,h,0)\in N\).

Finally, let \((\vartheta,h,1)\) act trivially. Then \(\vartheta\circ f^{-1}\circ h=f\) for every \(f\in\Difl\); taking \(f=\id\) gives \(\vartheta=h^{-1}\); therefore
\[
h^{-1}\circ f^{-1}\circ h=f,
\qquad\text{equivalently}\qquad
h^{-1}\circ f\circ h=f^{-1},
\]
for every \(f\in\Difl\). Applying the last identity to \(fg\) and comparing with the identities for \(f\) and \(g\) yields \(f^{-1}g^{-1}=g^{-1}f^{-1}\) for all \(f,g\in\Difl\), which would force \(\Difl\) to be abelian. This is false: \(T_{1/2}\) and \(x\mapsto x+\varepsilon\sin(2\cpi x)\), \(0<\varepsilon<1/(2\cpi)\), belong to \(\Difl\) and do not commute. Hence no element with \(j=1\) acts trivially. Therefore the kernel of the action is exactly \(N\), and the group generated by the automorphisms above is isomorphic to \(H/N\).
\end{proof}

\bibliographystyle{abbrvnat}
\bibliography{refs}

\authorinfo{Kaveh Eftekharinasab}
{Department of Higher Mathematics, National University ``Kyiv Aviation Institute'', Kyiv, Ukraine}
{kavekh.eftekharinasab@npp.kai.edu.ua}

\end{document}